\documentclass[11pt,letterpaper]{amsart}

\usepackage{mathtools, thm-restate}
\usepackage{amsmath}
\usepackage{amsthm}
\usepackage[inline]{enumitem}
\usepackage{amssymb}
\usepackage{bm}
\usepackage{mathrsfs}
\usepackage[margin=1.3in]{geometry}
\usepackage{tikz-cd}
\usepackage{import}
\usepackage{transparent}
\usepackage{xcolor}
\usepackage{cleveref}
\usepackage{comment}
\usepackage{subcaption}
\usepackage{float}
\usepackage{pinlabel}

\newtheorem{thm}{Theorem}
\numberwithin{thm}{section}
\newtheorem*{thm*}{Theorem}

\numberwithin{lem}{section}
\newtheorem{prop}[thm]{Proposition}
\numberwithin{prop}{section}
\newtheorem{cor}[thm]{Corollary}
\numberwithin{cor}{section}
\newtheorem{conj}[thm]{Conjecture}
\numberwithin{conj}{section}
\newtheorem{ques}[thm]{Question}
\numberwithin{ques}{section}
\theoremstyle{definition}
\newtheorem{dfn}[thm]{Definition}
\numberwithin{dfn}{section}

\numberwithin{rmk}{section}
\newtheorem{ex}[thm]{Example}
\numberwithin{ex}{section}
\crefname{ex}{example}{examples}

\newcommand{\Z}{\mathbb{Z}}

\newcommand{\C}{\mathbb{C}}

\renewcommand{\P}{\mathbb{P}}

\newcommand{\upth}{^{\text{th}}}

\newcommand{\ol}[1]{\overline{#1}}

\title{Zero Surgeries on Links}
\author{Miriam Kuzbary and Ryan Stees}
\date{}

\begin{document}


\begin{abstract}
We show that every closed, orientable 3-manifold can be obtained by $\mathbf 0$-framed surgery on a link in $S^3$.
Motivated by the role $\mathbf 0$-surgery 3-manifolds play in connecting isotopy and concordance properties of knots and links to open questions in 3- and 4-manifold topology, we use this result as a lens through which we study both manifolds and links.
In particular, we discuss multiple constructions of non-isotopic (and even non-concordant) links with homeomorphic $\mathbf 0$-surgeries, and we apply our methods to show that the Whitehead link is weakly $\mathbf 0$-shake slice but not weakly slice.
\end{abstract}

\maketitle

\begin{center}
  \vspace{-1em}
  \emph{In memory of Rouwaida Hakim Kuzbary, who loved mathematics.}
\end{center}
\vspace{1em}

\section{Introduction} \label{sec:intro}

A fundamental theorem of Lickorish and Wallace \cite{lickorish,wallace} states that every closed, orientable 3-manifold may be obtained via integer surgery on a link in $S^3$. 
It is therefore natural to ask how restricting either the links along which we perform surgery or the slopes of the surgeries we perform restricts the collection of resulting 3-manifolds.

Recall that Dehn surgeries on an oriented, ordered, $m$-component link in $S^3$ are pa\-rametrized by vectors $\mathbf{r} \in (\mathbb{Q} \cup \{\frac{\pm1}{0} \})^m$, where each component of $\mathbf r$ is the surgery coefficient for the corresponding link component.
We denote $\mathbf r$-surgery on a link $L\subset S^3$ by $S^3_\mathbf r(L)$.
In recent years, there has been much interest in knots and links with homeomorphic $\mathbf 0$-surgeries \cite{abe2013annulus,abetange,millerpicci,cavallostipsicz,manopicci,nakamura,abe,baldwinsivek0surg,baldwinsivek,dunfieldgongII,qin}, where $\mathbf 0=(0,0,\dots,0)$, particularly since the resolution of the revised Akbulut--Kirby conjecture in 2015 \cite{yasui}.
Following \cite{qin}, we will call two $m$-component links \emph{$\mathbf{0}$-friends} if they have homeomorphic $\mathbf{0}$-surgeries.
Constructions of $\mathbf 0$-friends are motivated by connections to several major open questions in the study of $4$-manifolds, which we detail in Section~\ref{sec:major}.

It is a straightforward exercise to show there are $3$-manifolds which cannot be realized as $0$-surgery on a knot, as any such 3-manifold is an integral homology $S^1\times S^2$. However, given the current interest in $\mathbf 0$-surgeries on knots and links, it is natural to investigate which $3$-manifolds can be obtained by $\mathbf{0}$-surgery on some link. 


\begin{restatable}{thm}{zerosurgery} \label{thm:0surgery}
Every closed, orientable 3-manifold $M$ can be obtained by $\mathbf{0}$-surgery on some link $L\subset S^3$.
\end{restatable}

After proving Theorem~\ref{thm:0surgery} in Section~\ref{sec:kaplan}, we develop two new methods of producing $\mathbf{0}$-friends, analyzing each in the context of link concordance.
First, the proof of Theorem~\ref{thm:0surgery} motivates a method of producing $\mathbf 0$-friends based on Kaplan's algorithm \cite{kaplan}.
In Section~\ref{sec:twist}, we study the simplest case of this method, which reduces to twisting on an unknotted link component.
Our analysis of the behavior of concordance properties of links under twisting leads to Theorem~\ref{thm:shakeslice}, stated below.

Recall that a knot $K\subset S^3$ is (topologically or smoothly) \emph{$0$-shake slice} if the \emph{$0$-trace} $X_0(K)$, the 4-manifold obtained by attaching a 0-framed 2-handle to $B^4$ along $K$, contains a (locally flatly or smoothly) embedded 2-sphere generating its second homology.
If $K$ is slice, then it is $0$-shake slice.
The existence of a 0-shake slice knot which is not slice remains a major open question in both categories \cite[Problem 1.57(a)]{K3}.

We provide an example in the analogous setting of weakly slice links.
An $m$-component link $L\subset S^3$ is (topologically or smoothly) \emph{weakly slice} if it bounds a (locally flat or smooth) genus 0 surface embedded in $B^4$.
Let $X_\mathbf 0(L)$ denote the $\mathbf{0}$-trace of $L$, the 4-manifold obtained by attaching $m$ $0$-framed $2$-handles to $B^4$ along $L$.
There is a canonical isomorphism $H_2(X_\mathbf 0(L);\Z)\cong\Z^m$.

\begin{dfn}
An $m$-component link $L\subset S^3$ is (topologically or smoothly) \emph{weakly $\mathbf 0$-shake slice} if $X_\mathbf{0}(L)$ contains a (locally flatly or smoothly) embedded 2-sphere representing the homology class $(1,1,\dots,1)\in H_2(X_\mathbf 0(L);\Z)$.
\end{dfn}

\begin{restatable}{thm}{shakeslice}
\label{thm:shakeslice}
The positive-clasped Whitehead link is smoothly weakly $\mathbf 0$-shake slice but not topologically weakly slice. 
\end{restatable}

Second, in Section~\ref{sec:roygbiv}, we extend \emph{RBG links} \cite{manopicci}, 3-component links which produce pairs of 0-friend knots, to \emph{ROYGBIV links}, which for each $m$ produce pairs of $m$-component $\mathbf 0$-friend links.

\begin{restatable}{dfn}{roygbivdef}\label{def:roygbiv} A \emph{ROYGBIV link} is a $k$-component rationally framed link \[L=R \ \cup \ B \ \cup \  G \ \cup \ S\] with $k\geq 3$, $|R|=|B|=|G|=n\geq 1$, and $|S|=s\geq 0$, where the sublinks $R$, $B$, $G$, and $S$ have framings $\mathbf{r}$, $\mathbf{b}$, $\mathbf{g}$, and $ \mathbf{s}$, respectively, and satisfy the following surgery conditions: 
\begin{enumerate}[label=(\arabic*)]
\item $H_1(S^3_{\mathbf{r}, \mathbf{b}, \mathbf{g}, \mathbf{s}}(L)) \cong \mathbb{Z}^{n +s}$, and
\item there are associated homeomorphisms \[\psi_B: S^3_{\mathbf{r},  \mathbf{g}}(R  \ \cup \  G) \xrightarrow\cong S^3 \hspace{1em} \text{ and } \hspace{1em} \psi_G: S^3_{\mathbf{r},  \mathbf{b}}(R  \ \cup \  B) \xrightarrow\cong S^3.\]
\end{enumerate}
\end{restatable}

Moreover, we show that every homeomorphism between $\mathbf 0$-surgeries on links with vanishing linking numbers arises in this way.

\begin{restatable}{thm}{roygbivthm} \label{thm:everythingisroygbiv} Any $k$-component ROYGBIV link L has a pair of associated $(n+s)$-component pairwise linking number 0 links $L_B$ and $L_G$ and a homeomorphism \[\phi_L:S^3_{\mathbf{0}}(L_B) \rightarrow S^3_{\mathbf{0}}(L_G).\]
Conversely, for any homeomorphism of $3$-manifolds $\phi: M \rightarrow M'$ where $M = S^3_{\mathbf{0}}(L)$ and $M' = S^3_{\mathbf{0}}(L^{\prime})$ for $m$-component links $L$ and $L^{\prime}$ with vanishing pairwise linking numbers, there is an associated $(3m)$-component ROYGBIV link $L_{\phi}$ such that $L_B = L$, $L_G = L'$, and $\phi_{L_\phi}=\phi$.
\end{restatable}

\subsection*{Outline}
Before turning to the results above, we survey the connections between the study of $\mathbf 0$-friends and several major open questions in low-dimensional topology in Section~\ref{sec:major}.
In Section~\ref{sec:kaplan}, we prove Theorem~\ref{thm:0surgery} and further study the key ingredient of its proof, Kaplan's algorithm \cite{kaplan}, showing how it can be used to construct $\mathbf{0}$-friends. 
The simplest possible case of distinct $\mathbf{0}$-friends arising from this construction are pairs differing by a twist on an unknotted component, and we investigate this case in Section~\ref{sec:twist}. 
We analyze the effects twists have on the concordance class of a link, prove Theorem~\ref{thm:shakeslice}, and discuss connections with Milnor's $\overline{\mu}$-invariants \cite{Milnor57}.
Section~\ref{sec:roygbiv} extends the notion of RBG links \cite{manopicci} to the higher-component \emph{ROYGBIV links}, and we construct and study several examples.
Example \ref{ex:Kaplan} presents a pair of $\mathbf{0}$-friends constructed following the proof of Theorem \ref{thm:0surgery}, and the $\mathbf 0$-surgery homeomorphism is realized by a sequence of equivalent surgery diagrams that is quite complicated.
Therefore, we exhibit this pair in the main document and relegate the intermediate surgery diagrams to an appendix. 

\subsection*{Conventions}
In this work, all 3-manifolds are closed and orientable. All links are oriented, and $\mathbf{r}$-framed surgery (where $\mathbf r \in (\mathbb{Q} \cup \{\frac{\pm 1}{0} \})^m$) on an ordered $m$-component link $L$ in a $3$-manifold $M$ (when well-defined) will be denoted $M_{\mathbf{r}}(L)$. We will simplify notation in the case that we are performing surgery on multiple links at once; for example, surgery on $L_1 \cup L_2$ with framings $\mathbf{r}_1$ and $\mathbf{r}_2$ will be denoted $M_{\mathbf{r}_1, \mathbf{r}_2}(L_1 \cup L_2)$.
We will use the term ``slice link" to mean strongly slice link (i.e. one which bounds $m$ disjoint disks in $B^4$).
We denote the tubular neighborhood of a link $L\subset M$ by $\nu L$ and the exterior of $L$ by $E_L$.

\subsection*{Acknowledgments:} MK was partially supported by NSF Award No. DMS-2103142. RS was partially supported by a Packard Fellowship for Science and Engineering. The authors are deeply grateful to Allison Miller, Maggie Miller, and Lisa Piccirillo, both for helpful conversations and insights and also for giving so many excellent talks over the years we have known each other that it has felt very natural to think about the ideas in this paper.

Special thanks to Tom Mark for helpful discussions on Kirby calculus, and additional thanks to Shelly Harvey, Slava Krushkal, Tye Lidman, and Kent Orr. The authors would further like to thank Ken Baker, \.{I}nan\c{c} Baykur, Marc Kegel, Charles Livingston, Ciprian Manolescu, Brendan Owens, and Mark Powell.
The authors benefited greatly from the ICERM conference on Links in Dimensions 3 and 4.

\subsection*{Declaration of AI Use:} The authors did not use AI in this work in any capacity. All figures were drawn by MK in Adobe Illustrator.

\section{Connections with major open questions} \label{sec:major}

In light of Theorem~\ref{thm:0surgery}, one might ask if it is possible to determine for a fixed $M$ all links with $\mathbf{0}$-surgery homeomorphic to $M$.
This realization question is quite difficult, so the remainder of this work focuses on two more tractable, yet still challenging, questions.


\begin{ques}\label{ques:whenfriends} When are links $L$ and $L'$ $\mathbf 0$-friends?\end{ques}

\begin{ques}\label{ques:iffriends} If $L$ and $L'$ are $\mathbf 0$-friends, what can we say about how they are related? \end{ques}


In this work, we often view Question~\ref{ques:iffriends} through the lens of link invariants.
Many classical knot invariants can be obtained from $0$-surgery on the knot, such as the Alexander module and Alexander polynomials (including twisted polynomials) and the various knot signatures (including Levine--Tristram signatures, Casson--Gordon signatures, and $\rho$-invariants). In fact, many common invariants of knots are actually invariants of their $0$-surgeries (see \cite{millerpicci} for an overview of this perspective). The filtrations in \cite{cochranorrteichner,cochranharveyhorn} are even defined explicitly using $0$-surgeries. Therefore, knots with homeomorphic $0$-surgeries can be difficult to tell apart, particularly modulo concordance.

In the $3$-manifold setting, a presentation of a $3$-manifold $M$ as $\mathbf{0}$-surgery on some $m$-component link $L$ is useful in its own right, allowing one to compute various 3-manifold invariants.
For example, such a surgery diagram yields a presentation matrix for $H_1(M)$ with all diagonal entries $0$. When $L$ has all pairwise linking numbers equal to $0$, the surgery presentation immediately yields the Milnor degree $\mu_M$ of M defined in \cite{cochranmelvin} and the Milnor invariant $\theta_{\mu_M}(M)$ of $M$ relative to $\#^m (S^1 \times S^2)$ as defined in \cite{chaorr}, both computed from the Milnor invariants of $L$ \cite{Milnor57}.

In contrast with the case of knots above, for general links $L\subset S^3$ the relationship between link invariants and $\mathbf 0$-surgery 3-manifolds is muddier.
For example, for links with 2 or more components the relationship between the Alexander module of the link and its $\mathbf{0}$-surgery is more complicated than the setting of single-component knots (see \cite{seger} for an overview).
One can also readily produce non-concordant links which are $\mathbf 0$-friends; see Section~\ref{sec:twist}.

\subsection{Conjectures in 4-dimensional topology} \label{subsec:conjectures}

While Questions~\ref{ques:whenfriends} and~\ref{ques:iffriends} are reasonable to ask in the context of this work, their connections with some of the most enticing conjectures in low-dimensional topology illustrate how arduous they are to answer. 
Our work does not claim progress on any of these conjectures. However, any attempt at Questions~\ref{ques:whenfriends} and~\ref{ques:iffriends} proceeds with these conjectures lurking close in the background. 
We list and describe such connections below after recalling some definitions.

Recall that $m$-component (ordered, oriented) links $L,L'\subset S^3$ are topologically (or smoothly) \emph{concordant} if there is a proper, locally flat (resp. smooth) embedding \[f: \sqcup_{i=1}^m(S^1 \times [0,1]) \hookrightarrow S^3 \times [0,1]\] with $f(\sqcup_{i=1}^m(S^1 \times \{0\}))=-L$ and $f(\sqcup_{i=1}^m (S^1 \times \{1\}))=L'$.
Similarly, an $m$-component link $L \subset S^3$ is topologically (resp. smoothly) \emph{strongly slice} if it bounds $m$ pairwise disjoint, properly embedded, locally flat (resp. smooth) disks in $B^4$. 
A link $L$ is topologically (resp. smoothly) strongly slice if and only if it is topologically (resp. smoothly) concordant to the $m$-component unlink.
The term ``strongly slice" is meant to delineate between links which satisfy the above definition and \emph{weakly slice} links, which merely bound a connected genus 0 surface in $B^4$.
In this paper, we will typically refer to strongly slice links as ``slice" unless a distinction is necessary.

Let $L\subset S^3$ be an $m$-component link. Recall that the \emph{$\mathbf{0}$-trace} of $L$ is the manifold obtained from $B^4$ by attaching $m$ $0$-framed $2$-handles along the components of $L$ and is denoted $X_\mathbf{0}(L)$. Observe that $\partial X_\mathbf{0}(L)=S^3_\mathbf{0}(L)$. The \emph{trace embedding lemma} (\cite{foxmilnor,kirbymelvin,millerpicci}, generalized in \cite{cavallostipsicz,manopicci,haydenpicci}) states that a link $L$ is topologically (resp. smoothly) slice if and only if $X_\mathbf{0}(L^*)$ embeds locally flatly (resp. smoothly) in $S^4$, where $L^*$ is the mirror image of $L$. In \cite{piccirillo_conwayknot}, Piccirillo used this lemma to prove the Conway knot is not slice by constructing a knot whose 0-trace is diffeomorphic to the 0-trace of the Conway knot and then showing this new knot cannot be smoothly slice.
We will use the terms \emph{topological trace embedding lemma} and \emph{smooth trace embedding lemma} in the settings of the respective categories of embeddings.

\subsubsection*{The Poincar\'{e} conjecture}\label{subsec:poincare}
As detailed in \cite{freedman_manandmachine,manopicci,cavallostipsicz}, suppose there was a pair of $\mathbf{0}$-friends $L$ and $L'$ such that $L$ was smoothly slice and $L'$ was not.
Then one could use the aforementioned homeomorphism of $\mathbf{0}$-surgeries to glue the exterior of the slice disks for $L$ to the $\mathbf{0}$-trace of $L'$ to obtain a closed 4-manifold which, by a result of Whitehead, is homotopy equivalent to $S^4$. By Freedman's proof of the 4-dimensional Poincar\'{e} conjecture in the topological category \cite{freedman_PC}, this manifold would be homeomorphic to $S^4$. Further, the topological trace embedding lemma implies $L'$ is topologically slice. On the other hand, the smooth trace embedding lemma would imply that this $S^4$ cannot be diffeomorphic to the standard $S^4$ (and is therefore an \textit{exotic} $S^4$). Thus, such an $L$ and $L'$ would produce a counterexample to the still-open smooth 4-dimensional Poincar\'{e} conjecture. For further discussion about using slice knots and links to study 4-manifolds, see \cite{mansurvey}.


Examples of non-concordant $\mathbf{0}$-friends with 2 or more components have existed in the literature for decades as detailed in Section~\ref{sec:twist}. However, the existence of a pair of non-concordant $0$-friend \emph{knots} (up to orientation reversal) is only recently proven in \cite{yasui}, and the existence of non-concordant $0$-friends with diffeomorphic traces is shown in \cite{millerpicci}. Observe that these are slightly different statements from the existence of $0$-friends with non-diffeomorphic traces proven in \cite{akbulut1991exotic}. So far, none of these examples has provided a path to building an exotic $S^4$. 

We prove in Section~\ref{sec:twist} that there exist $\mathbf{0}$-friends with different \emph{weak slice} statuses, leading to Theorem~\ref{thm:shakeslice}.
This does not provide a path to applying the trace embedding lemma, as the boundary of the exterior in $B^4$ of a (connected) weak slice surface for a link with $m>1$ components is no longer $\mathbf{0}$-surgery on the link.

\begin{restatable}{thm}{weaklyslice}
\label{thm:wkslice}
There exists a pair of $2$-component $\mathbf{0}$-friends $L$ and $L'$ such that $L$ is smoothly weakly slice and $L'$ is not topologically weakly slice. 
\end{restatable}

The literature concerning this $0$-friend strategy of producing counterexamples to the Poincar\'{e} conjecture suggests the Rasmussen $s$-invariant \cite{rasmussen2010khovanov} might be capable of detecting $0$-friends with different slice statuses, since it is not known whether $s$ vanishes when a knot is slice in some homotopy $4$-ball \cite{freedman_manandmachine}. 
It is reasonable to hope to use the same strategy with the extension of the $s$-invariant to links in \cite{beliakovawehrli}, particularly due the KnotJob implementation by Dirk Sch\"{u}tz of \cite{schuetz2025efficient} to allow for calculations.
These $s$-invariants give bounds on weak slice genus; however, the $s$-invariants of the links in Lemma~\ref{thm:wkslice} are equal, as they differ by a twist \cite[Proposition 3.3]{ren2024lee}.




\subsubsection*{Topological surgery in dimension 4} The 4-dimensional topological surgery conjecture is equivalent to the statement that every good boundary link is freely slice (see \cite{chakimpowell} for context). 
A \emph{boundary link} is an $m$-component link $L\subset S^3$ whose components bound pairwise disjoint Seifert surfaces.
We call $L$ a \emph{good boundary link} if it admits a homomorphism $\varphi: \pi_1(E_L) \twoheadrightarrow F(m)$, where $F(m)$ is the free group on $m$ generators, sending meridians to generators, such that the kernel of $\varphi$ is \emph{perfect} (i.e. $\ker \varphi = [\ker \varphi, \ker \varphi]$).
A transversality argument readily shows that good boundary links are boundary links.
An $m$-component topologically slice link $L$ is \emph{freely} slice if the complement of its slice disks in $B^4$ has free fundamental group generated by the meridians of $L$.
    
If there exists an $m$-component link $L$ sharing a $\mathbf{0}$-surgery with a good boundary link such that $L$ is not topologically slice, then the topological surgery conjecture is false by the topological trace embedding lemma and \cite{freedman_PC}.
We discuss in Section~\ref{subsec:twistmilnor} the extent to which specific $\mathbf 0$-surgery homeomorphisms preserve Milnor's $\ol\mu$-invariants.
In particular, Example~\ref{ex:twistMilnor} and Proposition~\ref{prop:realizemilnortwist} show that Milnor invariants beyond the first non-vanishing are not necessarily trace diffeomorphism invariants.
For good boundary links and their $\mathbf 0$-friends, these invariants must all vanish (see Proposition~\ref{prop:milnorinvtpreserved}), but one might hope that other topological sliceness obstructions could be useful.
 
The (untwisted, all-positive) Whitehead double of the Borromean rings (see Example~\ref{ex:whBRroygbiv}) is one of the simplest examples of a good boundary link, and it is not smoothly slice by \cite{levine2012slicing}.
To the authors' knowledge, its topological (and free) sliceness status remains open, despite the recent OpenAI preprint \cite{openaimathpreprint2026} stating that the free group on two generators is not \emph{good} in the sense of \cite{KOPR}.
On the other hand, any Whitehead double of a pairwise linking number zero link is a good boundary link; some of these links are known to be freely slice (see \cite{freedman1985newlinkslice} for boundary links and \cite{freedmanwhitehead3} for 2-component links). 
See \cite{krushkalABslice} for further discussion of the topological surgery conjecture from this perspective and for other constructions of relevant links.

\subsubsection*{Generalized Property R} While the unknot is the only knot whose $0$-surgery is $S^1 \times S^2$, by the resolution of the Property R conjecture in \cite{gabai}, many non-trivial $m$-component links have $\mathbf{0}$-surgery $\#^m S^1 \times S^2$ \cite{GST}. If there exists an $m$-component link $L$, $m>1$, whose $\mathbf{0}$-surgery is $\#^m S^1 \times S^2$ such that $L$ is not handle slide equivalent to the $m$-component unlink, then the \emph{generalized Property R conjecture} is false; see \cite{GST} for details and context and \cite{lidman2026homological} for recent progress. If this conjecture is true, then every smooth homotopy $S^4$ with no 1-handles (called a \emph{geometrically simply connected} manifold, see below) must be diffeomorphic to the standard $S^4$. This would imply that any counterexample to the smooth 4-dimensional Poincar\'{e} conjecture must have 1-handles in each of its handle decompositions. Recall that in dimensions $n\geq 5$, every compact, simply connected, smooth $n$-manifold is geometrically simply connected \cite{milnorhcobord}. There are modified versions of the generalized Property R conjecture which are either equivalent to the smooth 4-dimensional Poincar\'{e} conjecture outright \cite[Conjecture~3.3]{freedman_manandmachine} or equivalent to the smooth 4-dimensional Poincar\'{e} conjecture for homotopy spheres that admit handle decompositions without 1-handles \cite[Conjecture~4]{GST}. 


\subsubsection*{Exotic geometrically simply connected manifolds} In \cite{cavallostipsicz}, Cavallo--Stipsicz prove that for every geometrically simply connected homotopy $4$-sphere $S$ there is an $m$-component link $L$ with $S_{\mathbf{0}}^3(L) \cong \#^m (S^1 \times S^2)$ such that $S \cong X_{\mathbf{0}}(L) \cup_\partial \natural^m (S^1 \times D^3)$. Moreover, they show $S$ is exotic if and only if $X_{\mathbf{0}}(L)$ is not diffeomorphic to $\natural^m (S^1 \times D^3)$ \cite[Theorem~1.5]{cavallostipsicz}. They also show there is a one-to-one correspondence between smooth structures on $S^4$ and smooth structures on $D^2 \times S^2$ using a handle decomposition argument, and they prove that a possibly exotic $D^2 \times S^2$ is geometrically simply connected if and only if it is stably diffeomorphic to $X_{\mathbf{0}}(L)$ for some link $L \subset S^3$. Note that no exotic $D^2 \times S^2$ can be diffeomorphic to the $0$-trace of a knot by Property R. 

\subsubsection*{The slice-ribbon conjecture}A knot is \emph{ribbon} if it bounds a smooth slice disk which can be isotoped smoothly to have no maxima with respect to the radial function on $B^4$. Similarly, an $m$-component link is \emph{(strongly) ribbon} if it is smoothly slice via a set of $m$ disks which can be isotoped smoothly to have no maxima with respect to the radial function on $B^4$. The slice-ribbon conjecture \cite{fox1962some} asserts that every smoothly slice knot is actually ribbon, and the link version is analogous. This conjecture relates to all of the above conjectures in the smooth category, such as in the following observations:
\begin{itemize}[leftmargin=*]
\item In \cite{GST}, the proposed potential counterexamples to the generalized property R conjecture are all slice links which are not known to be ribbon. While the generalized Property R conjecture makes no mention of slice links, any link whose $\mathbf{0}$-surgery is $\#^m S^1 \times S^2$ must be topologically slice; see the discussion after \cite[Proposition~2.3]{GST}.
\item The various computer searches for knot $0$-friends \cite{manopicci,abe,dunfieldgongII,kegel2026search} follow the strategy to construct a pair of knots $K$ and $K'$ where either $K$ is ribbon by construction and $K'$ is not ``obviously" slice, or $K$ is not slice by construction (obstructed by the $s$-invariant as suggested in \cite{freedman_manandmachine}) and known slice invariants vanish for $K'$. Many of these pairs have been found to yield the standard $S^4$ (see \cite{akbulut_cappellshaneson,nakamura} and discussions in \cite{manopicci,dunfieldgongII}). However, one of the pairs found in \cite{dunfieldgongII} has $K$ ribbon and $K'$ slice but not ``obviously" ribbon; see \cite{oliveira2026dunfield}. 
\end{itemize}

\section{$\mathbf{0}$-friends from Kaplan's algorithm}
\label{sec:kaplan}

We begin by recalling and proving Theorem~\ref{thm:0surgery}.

\zerosurgery*

\begin{proof}
The theorem follows from work of Kaplan \cite{kaplan}. 
Let $M$ be a closed orientable 3-manifold. 
By the Lickorish--Wallace theorem \cite{lickorish,wallace}, $M$ may be represented as integer surgery on some link $L''\subset S^3$. Consider the surgery diagram for $M$ consisting of $L''$ together with its framings, and instead interpret this as a Kirby diagram consisting of the 4-ball with 2-handles attached. 

Recall that there is a bijective correspondence between spin structures on $M$ and characteristic sublinks of $L''$ (see \cite[Section 5.7]{gompfstipsicz} for details). 
Fix some spin structure on $M$, i.e. some characteristic sublink of $L''$, and apply Kaplan's algorithm\footnote{While Kaplan's method is frequently called an algorithm (a convention we maintain in this work), it involves several choices, a fact we discuss following this proof.} \cite{kaplan} to produce a Kirby diagram of a spin, geometrically simply-connected 4-manifold $W$ whose spin boundary is $M$ with the chosen spin structure.
Kaplan's algorithm yields a framed link $L'\subset S^3$ which is also an integer surgery presentation of $M$ such that the spin structure on $B^4$ extends over the 2-handles attached along $L'$ with the prescribed framings (i.e. over the trace of the surgery). Note that such an extension is possible if and only if all of the framings on the components of $L'$ are even \cite[Corollaries 5.7.2 and 5.7.6]{gompfstipsicz}. 

We modify the framed link $L'$ until we have a $\mathbf{0}$-framed link $L$, without changing the boundary 3-manifold $M$, in the following way:
\begin{enumerate}
\item If a component $C$ of $L'$ is already 0-framed, do not modify it.
\item If a component $C$ of $L'$ has nonzero even framing $f$, take the disjoint union of $L'$ with a split $\mathbf{0}$-framed Hopf link (which adds an $S^2\times S^2$ summand to $W$ and does not change the boundary 3-manifold $M$) and handle slide until the framing of this component becomes $0$. More explicitly, slide $C$ over one $0$-framed Hopf link component, and then slide it over the other 0-framed Hopf link component as many times as necessary to make the framing equal to 0.
Each slide over this second component changes $f$ by $\pm 2$.
\end{enumerate}
\noindent If needed, take the disjoint union with additional split $\mathbf{0}$-framed Hopf links to change the framings of different components of $L'$. After performing this procedure with every component of $L'$, the resulting link $L$, which includes the $\mathbf{0}$-framed Hopf links, is a $\mathbf{0}$-surgery presentation of $M$.
\end{proof}

The proof of Theorem~\ref{thm:0surgery} suggests two methods of producing $\mathbf 0$-friends: First, given a surgery presentation for some 3-manifold $M$ which admits more than one spin structure, choose characteristic sublinks corresponding to different spin structures, apply Kaplan's algorithm \cite{kaplan} to obtain surgery presentations with even framings, and introduce split Hopf links and slide to produce (possibly distinct) $\mathbf 0$-surgery presentations of $M$.
The choice of characteristic sublink can drastically change the resulting $\mathbf 0$-surgery link, including the number of components it has.
For 3-manifolds with many spin structures, we obtain large collections of (possibly distinct) $\mathbf 0$-surgery presentations, some of which may have the same number of components.
For instance, if the starting surgery diagram for $M$ is $\mathbf 0$-surgery on some $m$-component link $L$ with vanishing pairwise linking numbers, then \emph{every} sublink of $L$ is characteristic, and each of the $2^m$ distinct spin structures on $M$ is realized by one of these sublinks, to which we can apply Kaplan's algorithm.

Second, even if $M$ does not admit more than one spin structure, apply Kaplan's algorithm in two different ways, beginning with the same characteristic sublink and taking advantage of the choices made over the course of the algorithm.
Again, after obtaining surgery presentations with even framings, introduce split Hopf links and slide to arrive at $\mathbf 0$-surgery presentations.

The links one obtains by applying Kaplan's algorithm often have far more components than the initial surgery link, so starting with a $\mathbf 0$-surgery presentation $L$ may not yield a link $L'$ which is $\mathbf 0$-friends with $L$, simply based on the number of components.
On the other hand, one may hope to produce $\mathbf 0$-friends which each have more components than $L$ using the methods above. One case where one can guarantee that $L$ and $L'$ have the same number of components is when $L$ has vanishing pairwise linking numbers and the characteristic sublink in question is an unlink, which is addressed in Proposition~\ref{prop:Kaplanunlink}.

When the chosen characteristic sublink $L_c$ of $L$ is nontrivial, the problem of producing $\mathbf 0$-friends becomes much more difficult.
In order to explain various facets of this difficulty, we briefly review Kaplan's method \cite{kaplan}, which begins with an integer surgery diagram and produces a surgery diagram with even coefficients; see also \cite[Theorem 5.7.14]{gompfstipsicz}.

\begin{enumerate}
\item We may assume the characteristic sublink $L_c$ is nonempty, for otherwise the algorithm does nothing. Slide one component of $L_c$ over all other components of $L_c$.
The characteristic sublink now consists of only this component, which we call $L_0$.
\item Unknot $L_0$ by blowing up $\pm 1$-framed unknots $U_i$, $1\leq i\leq k$, which are added to the characteristic sublink.
Denote the now-unknotted $L_0$ by $U_0$.
\item Viewing each $U_i$, $1\leq i\leq k$, as bounding two meridional disks of $U_0$ with a band attached, perform band-pass moves with $U_0$ so that the characteristic sublink has a particular simple form; see \cite[Figure 5.50]{gompfstipsicz}.
Each such move introduces a new unknotted component with framing $\pm 1$ to the link, while the characteristic sublink remains $\sqcup_{i=0}^kU_i$.
\item Perform clasp-change moves enough times so that the characteristic sublink is now an unlink $U_c$.
Again, each such move introduces a new unknotted component with framing $\pm 1$, and the framings of $U_0$ and $U_i$ change by at least $\pm1$, in some order.
\item Blow up enough $\pm 1$-framed meridians of $U_c$ so that each component of $U_c$ has framing $\pm 1$.
\item Blow down the characteristic sublink.
\end{enumerate}
Note that to find a $\mathbf 0$-surgery presentation as in Theorem~\ref{thm:0surgery}, one must futher introduce sufficiently many split $\mathbf 0$-framed Hopf links to the diagram and slide.

In general, this process will increase the number of components of $L$ quite rapidly; see steps (2)-(5) above. 
The simplest possible case is when $L$ has vanishing pairwise linking numbers and $L_c$ is already an unlink. 
In Proposition~\ref{prop:Kaplanunlink}, we show that in this instance the algorithm produces $\mathbf 0$-friends with diffeomorphic traces. From the perspective of the trace embedding lemma, we want pairs of $\mathbf 0$-friends which have non-diffeomorphic traces, so Proposition~\ref{prop:Kaplanunlink} implies one cannot begin with a \emph{Brunnian link}, a link whose proper sublinks are trivial, along with a characteristic proper sublink in order to produce such examples.

Kaplan's procedure is quite involved even when $L_c=L_0$ is a nontrivial \emph{knot}.
Producing large collections of $\mathbf 0$-friends via Kaplan's algorithm is therefore a topic of ongoing and future study. 
For now, we provide Example~\ref{ex:Kaplan}, which displays the amount of complexity this algorithm can introduce when the characteristic sublink is not the unlink, even if the initial link is relatively simple (i.e. components can be unknotted or the link can be unlinked with one or two crossing changes or band moves).
We then examine Kaplan's algorithm in the specific setting where the characteristic sublink is an unlink.

\begin{ex} \label{ex:Kaplan}

\begin{figure}[t]
    \centering
    \includegraphics[width=0.5\linewidth]{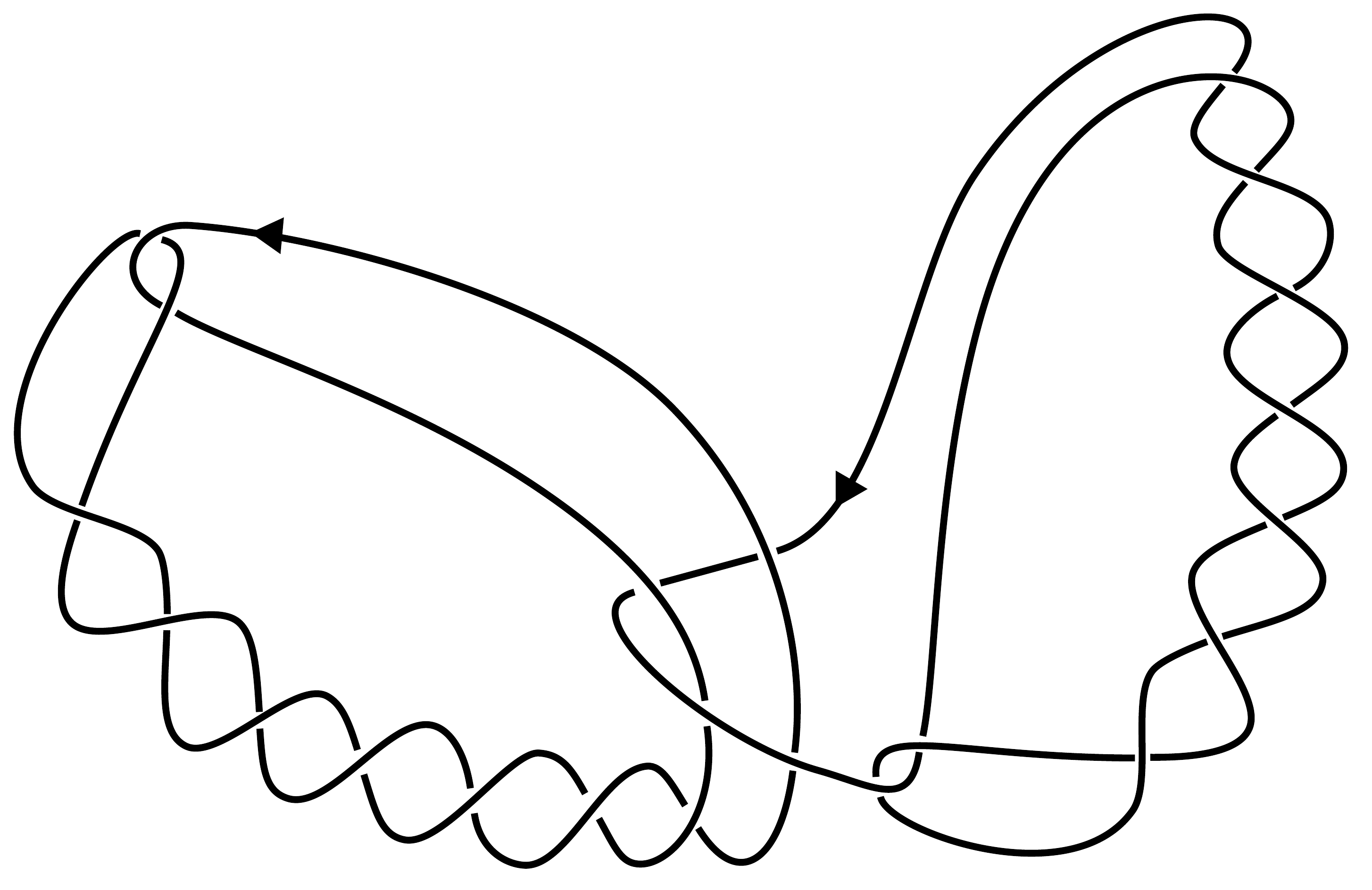}
    \caption{The starting link $L$ in Example~\ref{ex:Kaplan}.}
    \label{fig:kaplanexstart}
\end{figure} 

Consider $\mathbf{0}$-surgery on the 2-component link $L$ in Figure~\ref{fig:kaplanexstart}.
We consider the two cases where the characteristic sublink has one component.

Each component of $L$ is a copy of the (mirror of) $9_2$ \cite{knotinfo}, and therefore Kaplan's algorithm proceeds by first unknotting $9_2$ (introducing a new component to the characteristic sublink) and then using two oriented band-pass moves to turn the characteristic sublink into a $2$-component unlink (shown in Appendix~\ref{app:kaplanex}).
The knot $9_2$ was chosen to construct this example because Kaplan's algorithm proceeds using two band-pass moves (which leave the framing of one component alone and change the other by $\pm1$). While one could build a similar example with any unknotting number one knot (and not just $9_2$), experimenting with these examples has yielded a heuristic that clasp-change moves will be required, which will increase the numbers of components of the resulting links more rapidly than band-passes (for framing reasons).

We proceed with method described in the proof of Theorem~\ref{thm:0surgery}, separately using the left and right components of $L$ as characteristic sublinks and following the surgery moves in Appendix~\ref{app:kaplanex} and the remainder of the proof to obtain the 6-component links $L_1'$ and $L_2'$, respectively, shown in Figure~\ref{fig:kaplanfriends}.

Observe that $L$ is not $\mathbf{0}$-friends with either $L_1'$ or $L_2'$ as they do not have the same number of components, but $L_1'$ and $L_2'$ are $\mathbf{0}$-friends by construction.

Using KLO to simplify these links (and check the Kirby calculus) yields links that are still quite complicated.
The link $L_2'$ has orange component isotopic to $-9_2 \# -T_{2,3}$, while no component of $L_1'$ is isotopic to a knot with signature $4$, and therefore $L_1'$ and $L_2'$ are not concordant to each other. It is not clear if these links have diffeomorphic $\mathbf{0}$-traces, though there is a sequence of Kirby moves from one $\mathbf{0}$-trace to the other involving equal numbers of blow ups and blow downs.

\begin{figure}[p]
    \centering
    \begin{subfigure}[t]{\textwidth}
    \centering
    \includegraphics[width=0.85\textwidth]{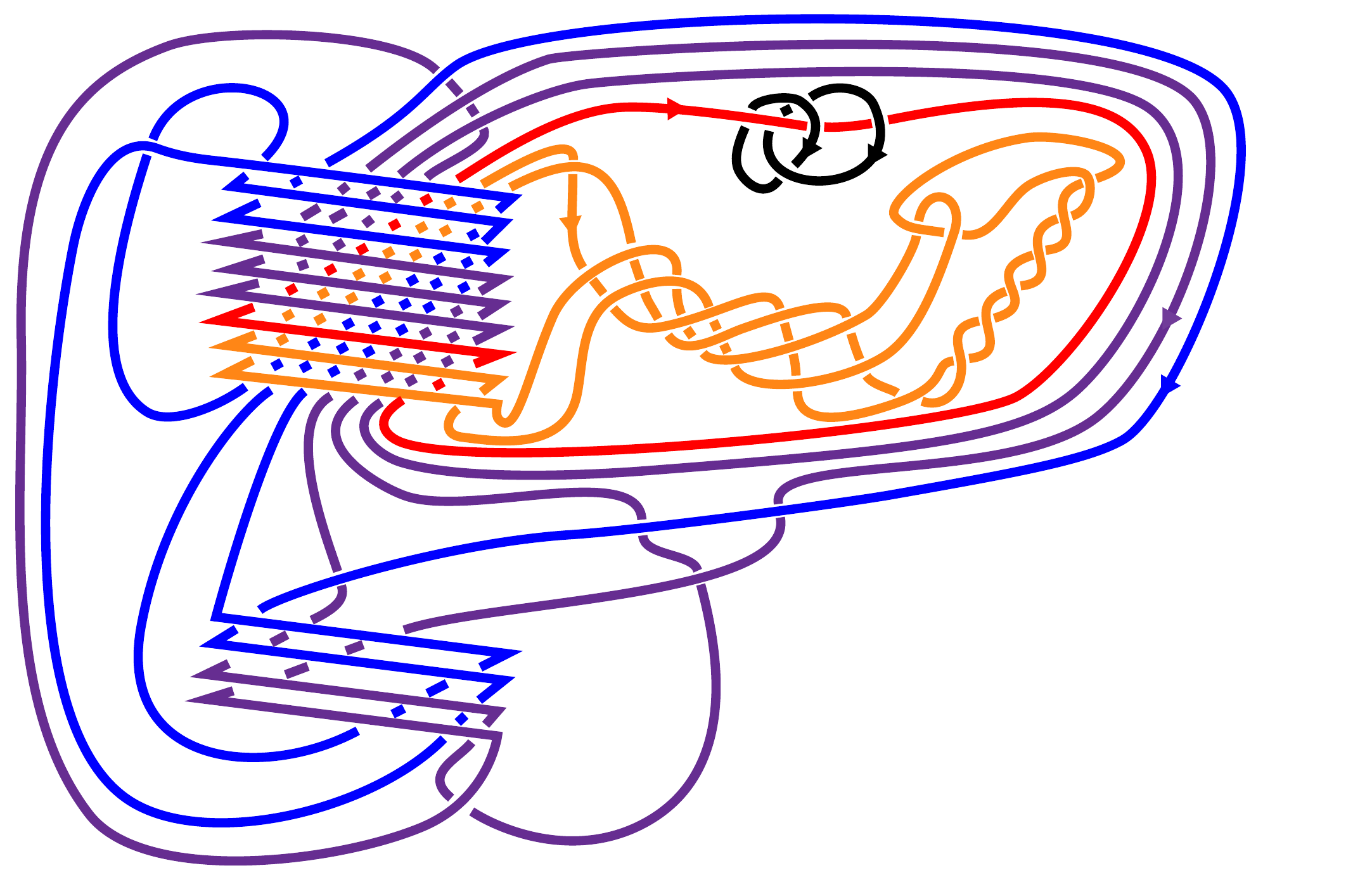}
    \caption{The link $L_1'$.}
    \label{fig:kaplanfriendschar1}
    \end{subfigure}
    \begin{subfigure}[t]{\textwidth}
    \centering
    \includegraphics[width=0.85\textwidth]{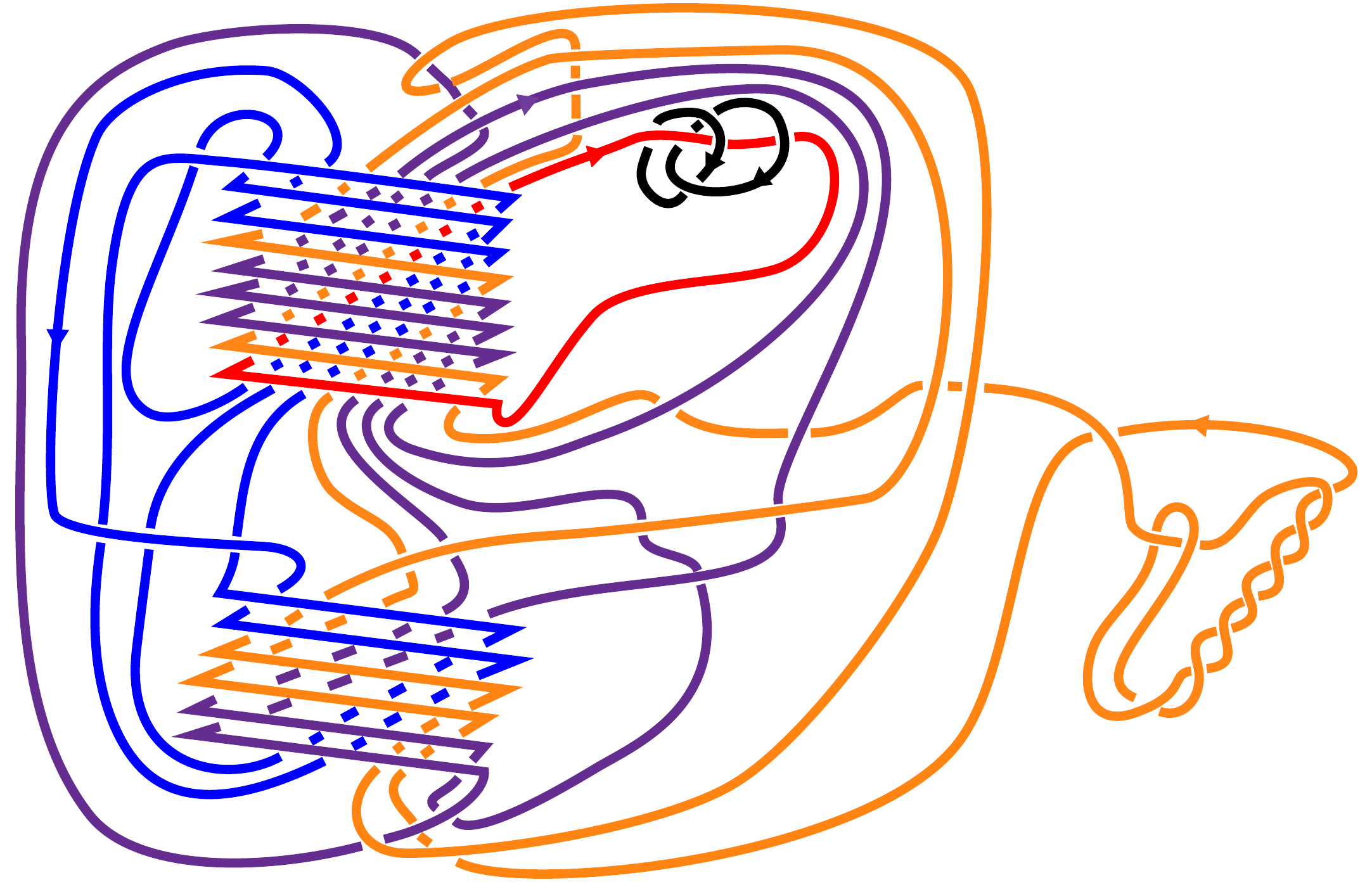}
    \caption{The link $L_2'$.}
    \label{fig:kaplanfriendschar2}
    \end{subfigure}
    \caption{The links $L_1'$ (\ref{fig:kaplanfriendschar1})
    and $L_2'$ (\ref{fig:kaplanfriendschar2}) whose $\mathbf{0}$-surgeries are obtained from the link $L$ of Figure~\ref{fig:kaplanexstart} by following Kaplan's algorithm, performing the surgery moves in Appendix~\ref{app:kaplanex} on the left and right component of $L$, respectively, and then sliding along a disjoint Hopf link. }
    \label{fig:kaplanfriends}
\end{figure}

\end{ex}

It was essential that our initial characteristic sublink in Example~\ref{ex:Kaplan} was not an unlink. 

\begin{prop} \label{prop:Kaplanunlink}
Let $L\subset S^3$ be an $m$-component link with vanishing pairwise linking numbers, and let $M=S^3_\mathbf{0}(L)$.
Fix a spin structure on $M$.
If the corresponding characteristic sublink $U\subset L$ is an unlink, then Kaplan's algorithm produces a (possibly new) $\mathbf 0$-surgery presentation $M=S^3_\mathbf{0}(L')$, where the links $L$ and $L'$ have diffeomorphic traces.
\end{prop}

\begin{proof}

If the characteristic sublink $L_c$ is an unlink $U$, then the description of Kaplan's algorithm above reduces to the following.
\begin{enumerate}
\item Slide one component of $U$ over all other components. The resulting characteristic knot is an unknot $U_0$.
\setcounter{enumi}{4}
\item Blow up a meridian of $U_0$.
\item Blow down $U_0$ (which now has framing $\pm 1$).
\end{enumerate}
In this case, the link $L'$ which is the result of performing Kaplan's algorithm is also $\mathbf 0$-framed, so we do not need to insert Hopf links and slide as in the proof of Theorem~\ref{thm:0surgery} in order to obtain a $\mathbf 0$-surgery presentation.
As $L$ has vanishing pairwise linking numbers, every component of the link obtained by sliding one component of $U$ over the others has linking number with $U_0$ equal to 0.
Thus, blowing down $U_0$ does not change the framings of the other link components (except the meridian to $U_0$).

The first step of the algorithm in this setting corresponds to handle slides on the trace $X_\mathbf{0}(L)$.
On the level of Kirby diagrams, the last two steps combined perform a \emph{twist} along $U_0$ (see Section~\ref{sec:twist}).
Instead of performing steps (5) and (6) above, which add and remove a summand of $\C\P^2$ or $\ol{\C\P^2}$ to $X_{\mathbf 0}(L)$, we may obtain the final surgery diagram from the one at the end of step (1) by handle slides on $X_{\mathbf 0}(L)$.
(We observe in Proposition~\ref{prop:twisttracediffeo} that a twist has this effect.)
We thus obtain a trace diffeomorphism $X_\mathbf{0}(L)\cong X_\mathbf{0}(L')$.
\end{proof}

If the link $L$ in the above proposition does not have vanishing pairwise linking numbers, then Kaplan's algorithm reduces to the same steps as listed in the proof; however, as characteristic sublinks are defined in terms of mod 2 linking numbers, we may need to insert split Hopf links and handleslide to obtain another $\mathbf 0$-surgery presentation.
Each Hopf link adds an $S^2\times S^2$ summand.

If the characteristic sublink $U$ in Proposition~\ref{prop:Kaplanunlink} is an unknot, then Kaplan's algorithm reduces further to simply performing a \emph{twist} along $U$.
This motivates our study of twists in the next section.


\section{Twisting along unknotted components} \label{sec:twist}

\begin{figure}[t]
    \centering
    \begin{subfigure}{0.45\textwidth} 
       \labellist
\small\hair 2pt
\pinlabel {$U$} at 123 123
\pinlabel {$K$} at 205 123
\endlabellist
    \centering
        \includegraphics[width=\linewidth]{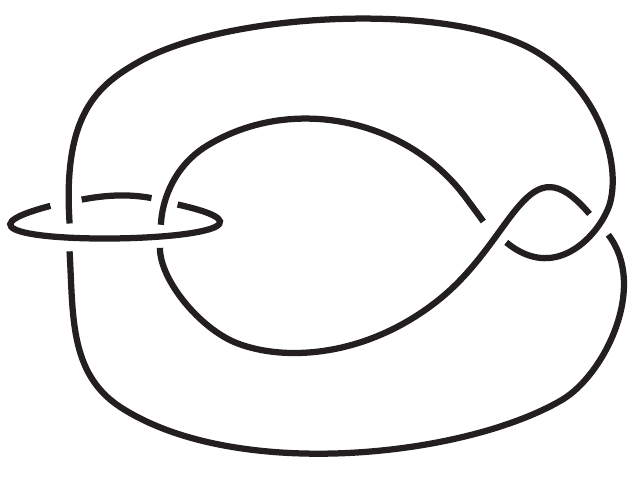}
               \caption{The link $L$.}
        \label{fig:whiteheadlinktwist1}
    \end{subfigure}
    \begin{subfigure}{0.45\textwidth}
       \centering
             \labellist
\small\hair 2pt
\pinlabel {$\mathcal{T}_U(U)$} at 133 123
\pinlabel {$\mathcal{T}_U(K)$} at 200 123
\endlabellist
        \includegraphics[width=\linewidth]{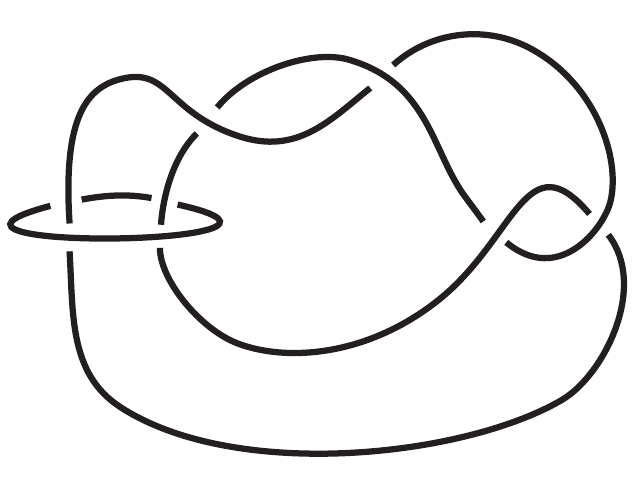}
        \caption{The link $\mathcal{T}_U(L)$.}
        \label{fig:whiteheadlinktwist2}
    \end{subfigure}      
    \caption{(A): The (positive-clasped) Whitehead link $L$. (B): The link $\mathcal{T}_U(L)$ is obtained from $L$ by performing a right-handed twist along $U$. 
    } 
    \label{fig:whiteheadlinktwist}
\end{figure}

Question~\ref{ques:whenfriends} has a very different history for links compared with knots, particularly when studied through the lens of concordance.
While \cite{yasui} contains the first example of 0-friend knots which are distinct in concordance (up to orientation reversal), the first examples of non-concordant links (even up to orientation reversal) sharing a $\mathbf{0}$-surgery is classical.
As observed in \cite[Theorem 1]{whitehead1937doubled} (see also \cite{gordon_linksandtheircomplements}), a ``twist" along an unknotted component of a link yields a pair of links whose complements in $S^3$ are homeomorphic.
One can readily use this operation to produce non-concordant links, as in Figure~\ref{fig:whiteheadlinktwist}; see the end of \cite[Section 1]{CFHH}, also discussed in \cite[Section 1.2]{ChaPowell}.

In this section, we examine twisting in the context of link concordance.
We introduce the notion of a twist in Section~\ref{subsec:twist}.
In Section~\ref{subsec:twistconcordance}, we prove Theorem~\ref{thm:shakeslice}, which exhibits a weakly $\mathbf 0$-shake slice but not weakly slice link.
We show in Proposition~\ref{prop:twistssliceinsame4mfd} that twisting preserves (strong) sliceness, but the example in Figure~\ref{fig:whiteheadlinktwist} shows it need not preserve weak sliceness.
In Section~\ref{subsec:twistmilnor}, we study the effects twisting has on Milnor's $\ol\mu$-invariants \cite{Milnor57}.

\subsection{Twists} \label{subsec:twist}
Let $L$ be a link in the oriented 3-manifold $M$ with an unknotted component $U$. Since $U$ is an unknot, it bounds a disk $D$ with a bicollar $D \times [-1,1] \subset M$. 
Let $\lambda$ be the $0$-framed longitude of $U$ \[\lambda=\lambda\times\{0\}:=(D \times \{0\}) \cap \partial(\nu U)\] which bounds the disk $D_\lambda\subset D$.
We may assume the other components of $L$ meet $D$ transversely away from $\nu U$, so that the intersection $(L\setminus U)\cap(D\times[-1,1])$ is a disjoint union of arcs $\{p_i\}\times[-1,1]$, $p_i\in D_\lambda$.
Let $T_\lambda$ denote the right-handed Dehn twist \[T_{\lambda}: \lambda \times [-1,1] \xrightarrow{\cong} \lambda \times [-1,1]\] along $\lambda\times\{0\}$, and extend $T_\lambda$ by the identity on $D_\lambda\times\{-1,1\}$ to a homeomorphism $\ol T_\lambda$ of $\partial(D_\lambda\times[-1,1])$.

\begin{dfn}\label{def:twist} 
The \emph{right-handed twist of $L$ along $D$} is the link $\mathcal{T}_D(L)\subset M$ obtained by removing $D_\lambda \times [-1,1]$ from $M$ and regluing it by $\ol T_\lambda$.
In the case where the disk $D$ is unique up to isotopy rel $U$, we will refer to this as the \emph{right-handed twist of $L$ along $U$}, denoted $\mathcal{T}_U(L)$.
If we replace $T_\lambda$ with the left-handed Dehn twist $T_\lambda^{-1}$, we call the resulting link the \emph{left-handed twist of $L$} and write $\mathcal{T}^{-1}_D(L)$ or $\mathcal{T}^{-1}_U(L)$.
\end{dfn}

For a sublink $L'\subset L$, we will use the notation $\mathcal{T}_D(L')$ to mean the sublink of $\mathcal{T}_D(L)$ which is the image of $L'$ under the twist operation.
As a convention, we write $\mathcal{T}_D(U)$ to mean the component $U$ viewed as a component of $\mathcal{T}_D(L)$.
We can continue twisting along $D$ (by right- or left-handed twists) as many times as we would like.
For $n\in\Z$, we will use $\mathcal{T}_D^n(L)$ to refer to the result of twisting $L$ along the same disk $n$ times (where $n<0$ refers to a number of left-handed twists).

Observe that $\lambda \times [0,1]$ can be thickened to a neighborhood of $U$ and from that perspective the above twist is a homeomorphism of $E_U$. This homeomorphism need not extend to all of $M$, despite the fact that the resulting $3$-manifold is homeomorphic to $M$ (as the mapping class group of $\partial(D_{\lambda} \times [0,1])$ is trivial).
When $L\subset S^3$, the operation of Definition~\ref{def:twist} is often called a \emph{Rolfsen twist} and sometimes refers to a move on surgery diagrams in $S^3$; however, as Definition~\ref{def:twist} concerns an operation on links, as opposed to surgery diagrams, we will use the terminology ``twist'' instead of ``Rolfsen twist'' to avoid confusion with the related surgery move.

Recall that we can change a crossing of a knot in $S^3$ by introducing a $\pm 1$-framed unknot into the diagram as in \cite[Figure 5.19]{gompfstipsicz} and then performing $\pm 1$-framed surgery on that unknot.
We can perform a ``generalized crossing change" (coined in \cite{Livingston02}) in a similar way; see the detailed discussion in \cite[page 140]{Ince}. 
As a twist is an example of a generalized crossing change, we can also achieve the (right- or left-handed) twist on $U$ by blowing down a new $\mp 1$-framed unknot parallel to $U$. 
Note that not every generalized crossing change can be obtained by a twist on an existing component in this way.

\subsection{Twists, concordance, and sliceness}\label{subsec:twistconcordance}
In many cases, iterated twisting will yield infinite families of distinct links, even modulo concordance.
For example, the links $L$ and $\mathcal{T}_U(L)$ of Figure~\ref{fig:whiteheadlinktwist} have homeomorphic complements, yet $L$ and $\mathcal{T}_U(L)$ cannot be concordant as $K \subset L$ is unknotted and $\mathcal{T}_U(K) \subset \mathcal{T}_U(L)$ is the figure-eight knot.
Iterated twisting along $U\subset L$ in Figure~\ref{fig:whiteheadlinktwist1} yields an infinite family of $2$-component links in $S^3$ with homeomorphic complements which are pairwise non-concordant, distinguished by the Levine-Tristram signatures of $\mathcal{T}_U^n(K)$.
These examples are mentioned in \cite[Section 1]{CFHH} and \cite[Section 1.2]{ChaPowell}; see also \cite{Cochran85,CochranOrr}.
From Whitehead's example, we also immediately obtain the following. Recall that a link is \emph{Brunnian} if all of its proper sublinks are trivial. 

\begin{prop}\label{prop:notbrunnianfriends}
    Brunnian links can be $\mathbf{0}$-friends with links that are not Brunnian. 
\end{prop}

In contrast to the above, if $L$ is strongly slice, one cannot change its concordance class by twisting, as we show in the folklore theorem Proposition~\ref{prop:twistssliceinsame4mfd} below.
Thus, from the perspective of the trace embedding lemma (see Section~\ref{sec:intro}), twists do not produce interesting pairs of $\mathbf 0$-friends.

\begin{dfn}
    A knot $K \subset M$ is (topologically or smoothly) \emph{slice} in a 4-manifold $W$ with boundary $M$ if it bounds a (locally flat or smooth) properly embedded disk in $W$. Moreover, $K$ is \emph{H-slice} if it is slice by way of a nullhomologous disk. Similarly, an $m$-component link is \emph{slice} in $W$ if it bounds $m$ disjoint, properly embedded disks in $M$, and $L$ is \emph{H-slice} if it is slice by way of $m$ disjoint nullhomologous disks.
\end{dfn}

\begin{prop}\label{prop:twistssliceinsame4mfd}
Suppose $L\subset M$ is an $m$-component link with unknotted component $U$. If $L$ is H-slice in the 4-manifold $W$, then $\mathcal{T}_D(L)$ is also H-slice, where $D\subset M$ is any embedded disk with boundary $U$. This statement holds in both the locally flat and smooth categories.
\end{prop}
\begin{proof}
Let $L$ be the ordered link $L=U\sqcup(\sqcup_{i=1}^{m-1}L_i)$, and consider the pairwise disjoint H-slice disks $\Delta=\Delta_U \sqcup \Delta_1 \sqcup \dots \sqcup \Delta_{m-1}\subset W$ for $L$. 
Let $D\subset M$ be an embedded disk with boundary $U$, let $L'=\mathcal{T}_D(L)$, and let $n$ be the geometric intersection number of $D$ with $L \setminus U$. 
Note that \[n=j_1+\dots + j_i + \dots + j_{m-1}\] where $j_i$ is the geometric intersection number of $D$ with $L_i$.

Since $\Delta_U$ is bicollared, we can take $n$ parallel copies of $\Delta_U$ in order to obtain a set of $m+n$ disjoint disks \[\Delta''=\Delta_U \sqcup(\sqcup_{k=1}^n \Delta_{U_k} )\sqcup \Delta_1 \dots \sqcup \Delta_{m-1}\] where each copy of $\Delta_U$ is denoted $\Delta_{U_k}$ for some k. 
The boundary of $\Delta''$ is the slice link $L''$ consisting of $L$ along with $n$ $0$-framed parallel copies $U_k$ of $U$, $1\leq k\leq n$; see Figure~\ref{fig:twistasbandsum1}.

Reversing the orientation of any disk $\Delta_{U_k}$ also reverses the orientation of $U_k$.

\begin{figure}[t]
    \centering
    \begin{subfigure}{0.45\textwidth} 
       \labellist
\small\hair 2pt
\pinlabel {$L_i$} at 210 22
\pinlabel {$U$} at 250 40
\endlabellist
    \centering
        \includegraphics[width=\linewidth]{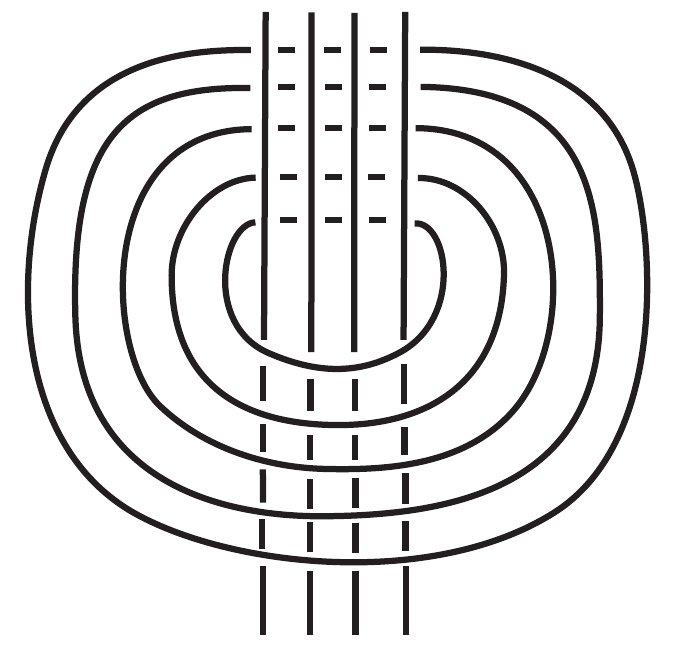}
               \caption{The link $L''$.}
        \label{fig:twistasbandsum1}
    \end{subfigure}
    \begin{subfigure}{0.45\textwidth}
       \centering
             \labellist
 \small\hair 2pt
\pinlabel {$L_i^{'}$} at 210 22
\pinlabel {$U'$} at 250 40
 \endlabellist
        \includegraphics[width=\linewidth]{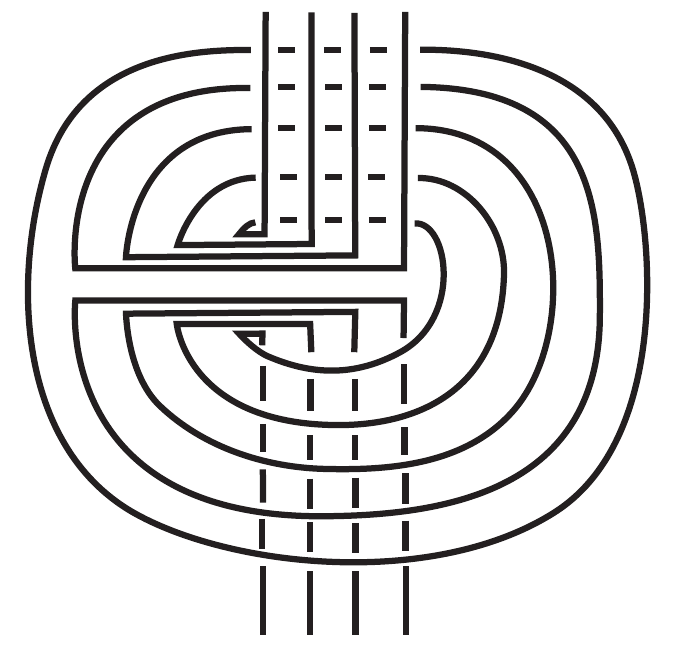}
        \caption{The link $L'$.}
        \label{fig:twistasbandsum2}
    \end{subfigure}      
    \caption{(A): The link $L''$ in the case that only $L_i$ intersects $D$. In this example, $j_i=4$. (B): Performing band moves on $L''$ to obtain $L'$.}

    \label{fig:twistasbandsum}
\end{figure}

We make the argument in the case that only one component $L_i$ of $L$ intersects $D$, so $n=j_i$. The generalization of this argument is straightforward.
Note that $L'$ is the result of taking the band sum of $L_i$ with $j_i$ parallel copies of $U$ or its orientation reverse, depending on the sign of each intersection of $L_i$ with $D$, guided by the disk $D$ as in Figure~\ref{fig:twistasbandsum2}.

Now we modify $\Delta''$ in order to construct a set of disjoint slice disks for $L'$. We use the parallel copies of $D$ (and its orientation reverse) bounded by the parallel copies of $U$ (and its orientation reverse) in $L''$ to guide $n$ boundary connected sums of $\Delta_i$ with the disks $\sqcup_{k=1}^n \Delta_{U_k}$ as in Figure~\ref{fig:slicedisksoftwist}. 
The interiors of the bands used in the boundary connected sums may be pushed into $W$ to obtain a properly embedded disk.

\begin{figure}[t]
        \labellist
\small\hair 2pt
\pinlabel {$L_i'$} at 210 22
\pinlabel {$U$} at 250 40
\endlabellist
    \centering
    \includegraphics[width=0.45\linewidth]{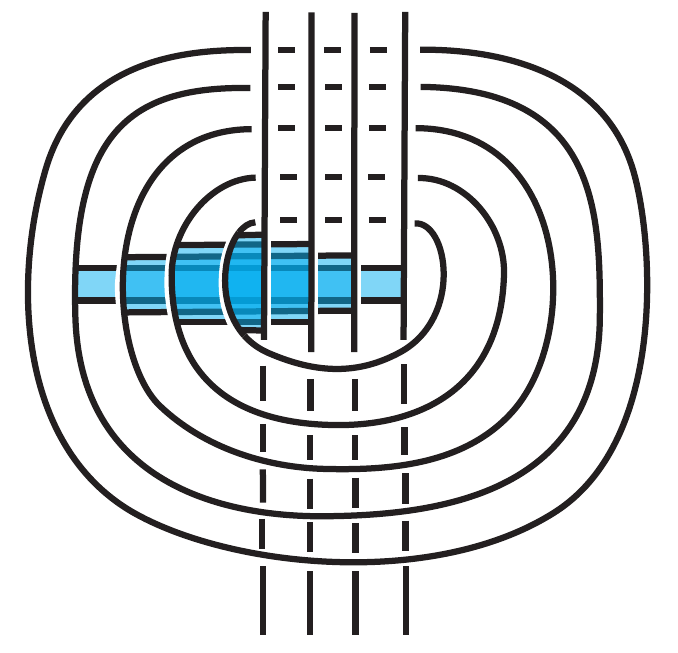}
    \caption{The bands used in the boundary connected sums of $\Delta_i$ with the disks $\Delta_{U_k}$ which are parallel to $\Delta_U$.
    We see $L'$ from Figure~\ref{fig:twistasbandsum2} as the boundary of the resulting disk.}

    \label{fig:slicedisksoftwist}
\end{figure}

Thus, we have constructed a set of $m$ properly embedded, disjoint slice disks for $L'$ \[\Delta'=\Delta_U \sqcup \Delta_1 \sqcup \dots \sqcup (\Delta_{i}\natural_{k=1}^{j_i} \Delta_{U_k}) \sqcup \dots \sqcup \Delta_{m-1}.\] In the general case, we perform these band sums (in order from innermost copy of $U$ to outermost) on each component of $L$ intersecting $D$ until we obtain the slice disks \[\Delta'=\Delta_U \sqcup (\Delta_1 \natural_{k=1}^{j_1} \Delta_{U_k}) \sqcup \dots \sqcup (\Delta_{m-1}\natural_{k=n-(\sum_{\ell=1}^{m-2}j_\ell)+1}^{n} \Delta_{U_k})\] with boundary $L'$. 
The resulting slice disks for $L'$ are nullhomologous in $W$ as they are boundary connected sums of nullhomologous disks.
Thus, $L'$ is H-slice in $W$.
This argument holds in both the locally flat and smooth categories.

\end{proof}

Note that in the case $W=B^4$, so that we are in the classical setting of slice links in $M=S^3$, the argument above also shows that if $L$ is ribbon, then so is $\mathcal{T}_D(L)$.
Proposition~\ref{prop:twistssliceinsame4mfd} sheds interesting light on the examples of Figure~\ref{fig:whiteheadlinktwist} and, more generally, on non-concordant links which are related by twists:
The collection of 4-manifolds with boundary $M$ in which a given link $L\subset M$ is H-slice is invariant under twisting, even though twisting may not preserve the concordance class of the link.

While twists preserve (strong) sliceness, the examples in Figure~\ref{fig:whiteheadlinktwist} show they need not preserve weak sliceness.

\begin{figure}[t]
    \centering
    \includegraphics[width=0.45\linewidth]{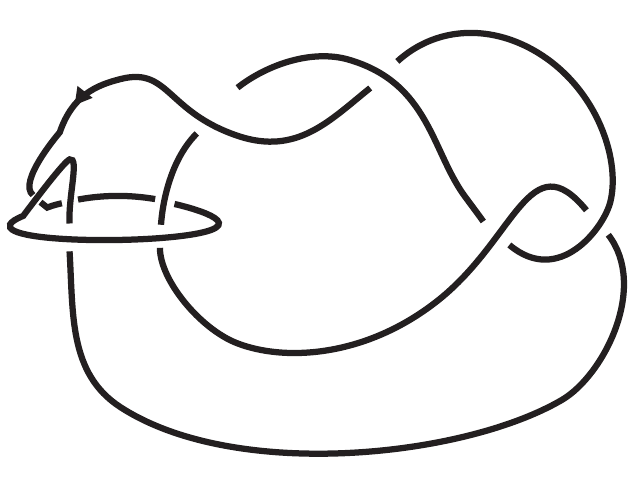}
    \caption{A band move representing a genus $0$ cobordism to $6_1$, a slice knot. }

     \label{fig:bandmovewkslice}
   
\end{figure}

\weaklyslice*
\begin{proof}
    Observe that the link in Figure~\ref{fig:whiteheadlinktwist2} is $L8n2$. 
    A weak slice surface for this link can be obtained in several ways, for example, as in Figure~\ref{fig:bandmovewkslice}.
    Note that it is not strongly slice as it has $\ol{\mu}(1122)\neq 0$ by Proposition~\ref{prop:milnorinvtpreserved}, which we prove in Section~\ref{subsec:twistmilnor}.
    (Alternatively, its multivariable Alexander polynomial is nonzero \cite[Pg 152]{kawauchi}.)
    
    On the other hand, we show the Whitehead link $L5a1$ in Figure~\ref{fig:whiteheadlinktwist1} is not weakly slice. 

    Recall that a link $L$ is  \textit{proper} if $\text{lk}(L_i,L\setminus L_i) \equiv 0 \mod 2$ for all components $L_i$ of $L$. 
   The classical Arf invariant is defined for proper links, and we can apply \cite[Pg 45]{hillman2002algebraic} to deduce that the Arf invariant obstructs weak sliceness when defined. By \cite[Theorem 3.2]{murakami} or alternatively \cite[Theorem 1]{sturm1990arf}, the Whitehead link has Arf invariant $1$.
\end{proof}

\noindent Notice that the pair in Figure~\ref{fig:whiteheadlinktwist} have equal nullities, multivariable Alexander polynomials, Conway polynomials, $s$-invariants, and determinants \cite{knotinfo}.  
However, their Arf invariants and signatures\footnotemark~are distinct. 
 In the context of Section~\ref{subsec:poincare}, observe this theorem relies on a topological weak slice obstruction for two component links with even pairwise linking number namely, the Arf invariant, and not a smooth obstruction. 

 \footnotetext{As an aside, $\sigma(L8n2)=-1$ and $\sigma(L5a1)=1$, by the KnotInfo convention that the signature of an alternating knot has the opposite sign as the $\tau$- and $s$-invariants of the knots. 
 The Knot Atlas uses the opposite sign convention. (Thanks to Charles Livingston and Dirk Sch\"{u}tz for clarifying this point.)} 

An alternate proof of Proposition~\ref{prop:twistssliceinsame4mfd} in the case where $M=S^3$ applies the trace embedding lemma to the following proposition which is well-known to practitioners of Kirby calculus.

\begin{prop} \label{prop:twisttracediffeo}
Suppose $L\subset S^3$ is a link with vanishing  pairwise linking numbers and unknotted component $U$, and suppose $L' := \mathcal{T}_U(L)$ is obtained from $L$ by twisting along $U$. Then $L$ and $L'$ have diffeomorphic $\mathbf{0}$-traces. 
\end{prop}
\begin{proof}
    The $\mathbf{0}$-traces $X_\mathbf{0}(L)$ and $X_\mathbf{0}(L')$ are related by sliding $2$-handles attached along $L\setminus U$ over the $2$-handle attached along $U$ in the same way band sums were performed in the proof of Proposition \ref{prop:twistssliceinsame4mfd}.
\end{proof}

We now combine Theorem~\ref{thm:wkslice} and Proposition~\ref{prop:twisttracediffeo}.
Recall that $L$ is \emph{weakly $\mathbf 0$-shake slice} if $X_\mathbf 0(L)$ contains an embedded 2-sphere representing the $(1,1,\dots,1)$ homology class.

\shakeslice*

\begin{proof}
By the proof of Theorem~\ref{thm:wkslice}, the Whitehead link is not topologically weakly slice.
On the other hand, its $\mathbf 0$-trace is diffeomorphic to that of the smoothly weakly slice link $L8n2$ by Proposition~\ref{prop:twisttracediffeo}.
In this case, the trace diffeomorphism is obtained by sliding one 2-handle algebraically 0 times over the other.
Thus, the induced isomorphism on $H_2(-;\Z)$ yields the identity homomorphism on $\Z^2$ after composing with the canonical identifications induced by $L$ and $L'$.
A weakly slice link is weakly $\mathbf 0$-shake slice, where the 2-sphere in question is obtained from the weak slice surface by capping each boundary component with the core of the corresponding 2-handle.
The image of the smoothly embedded 2-sphere we obtain from the weak slice surface for $L8n2$ under the $\mathbf 0$-trace diffeomorphism yields the desired smooth 2-sphere, as the $(1,1)$ homology class is preserved.
\end{proof}

Observe from \cite[Theorem 1.2]{bosman2022obstructions} and the proof of Theorem~\ref{thm:wkslice} that the Whitehead link is only weakly $\mathbf 0$-shake slice and cannot be $\mathbf 0$-shake slice, since its Arf invariant is $1$, and its friend $L8n2$ is weakly slice and cannot be shake slice, as it has $4_1$ as one of its components, which has Arf invariant $1$.

We conclude this section with several further applications of Proposition~\ref{prop:twistssliceinsame4mfd}.

\subsubsection*{Generalized crossing changes}
Recall from the beginning of this section that a twist on an unknotted component can be viewed as a special case of a generalized crossing change. Proposition~\ref{prop:twistssliceinsame4mfd} has a nice application when viewed in this context.

\begin{cor}\label{cor:twistgencrossing}
    Let $L \subset S^3$ be an $m$-component link, and let $U$ be an $n$-component unlink in $S^3 \setminus L$. If the $n+m$ component link $L \sqcup U$ is slice (or ribbon or H-slice in a $4$-manifold $W$), then the result $L'$ of performing $n$ generalized crossing changes on $L$ using $\pm1$-framed surgery on $U$ must also be slice (resp. ribbon or H-slice in $W$). \end{cor}
\begin{proof}
This result directly follows from Proposition~\ref{prop:twistssliceinsame4mfd}, as any sublink of a slice link (resp. ribbon or H-slice link) must also be slice (resp. ribbon or H-slice).
\end{proof}

\subsubsection*{Monotonic invariants}

Recent years have seen results about the monotonicity of certain concordance invariants under twists as surveyed in \cite[Section 2]{donatone2026conwayinfinite}. Corollary~\ref{cor:twistgencrossing} gives a way to easily construct examples of knots and links for which these monotonic concordance invariants stay the same after specific generalized crossing changes. For example, take a slice knot $K$, and find a slice link consisting of $K$ together with an $n$-component unlink $U$. Performing generalized crossing changes on $K$ using surgery on any of the components of $U$ will not change these invariants.

Such examples are very special. Taking an arbitrary knot and an arbitrary generalized crossing change will not necessarily preserve these invariants. For instance, any knot or link in $S^3$ can be unknotted or unlinked by a sequence of generalized crossing changes. 

\subsubsection*{Bing and Whitehead doubling}

Corollary~\ref{cor:twistgencrossing} also gives context to a well-known connection between Bing and Whitehead doubling.
For $\mathbf N\in\Z^m$, let $Wh^{\mathbf{N}}(L)$ denote the Whitehead $\mathbf N$-double of the $m$-component ordered link $L$, where each coordinate $n_i$ of $\mathbf{N}$ refers to taking the Whitehead $n_i$-double as in \cite[Figure 1.1]{meilhanyasuhara}\footnote{This is \textbf{not} the same operation as what is generally referred to as an $N$-twisted Whitehead double.}. We interpret $n_i=0$ to mean no Whitehead double has been performed on component $i$, rather than to imply we have taken a ``Whitehead $0$-double".

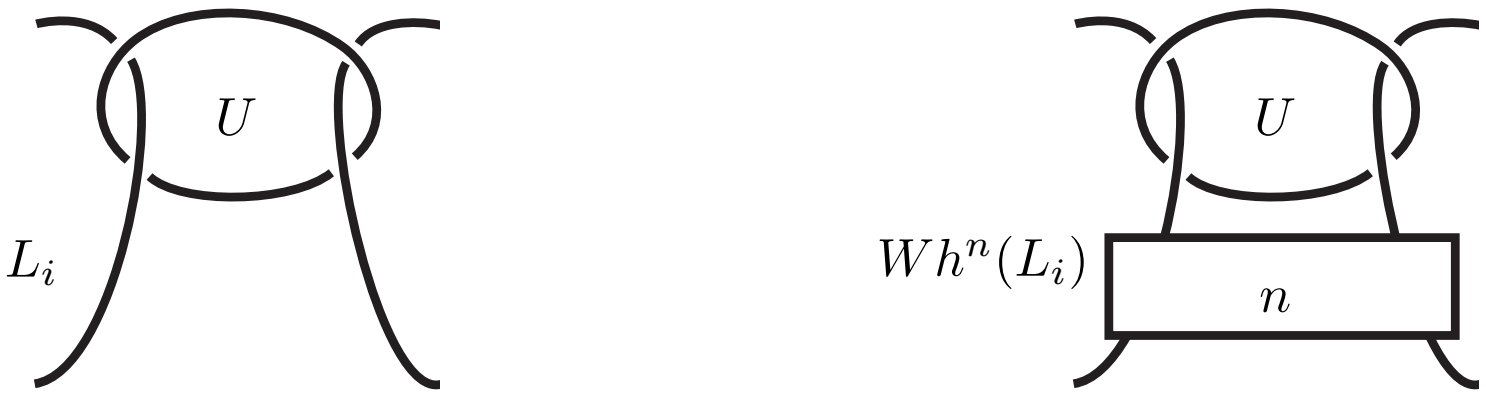
\begin{figure}[t]
    \centering
    \begin{subfigure}{0.45\textwidth} 
       \labellist
\small\hair 2pt
\pinlabel {$U$} at 70 100
\pinlabel {$L_i$} at 0 50
\endlabellist
    \centering
        \includegraphics[width=.4\linewidth]{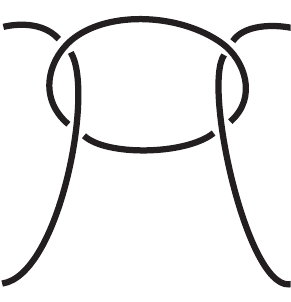}
               \caption{$BD(L_i)$}
    \end{subfigure}
    \begin{subfigure}{0.45\textwidth}
       \centering
             \labellist
 \small\hair 2pt
\pinlabel {$U$} at 70 100
\pinlabel {$n$} at 70 37
\pinlabel {$Wh^n(L_i)$} at -30 50
 \endlabellist
     \includegraphics[width=.4\linewidth]{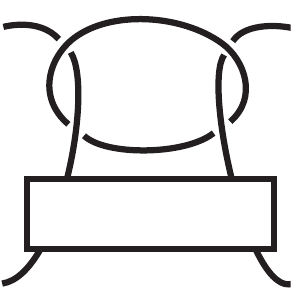}
        \caption{$Wh^{n}(L_i)$ as a sublink of $\mathcal{T}^n_U(BD(L_{i}))$.}
    \end{subfigure}      
    \caption{(A): The Bing double of the component $L_i$, with unknotted component $U$.
    (B): A local picture of twisting $BD(L)$ $n$ times along one of the components of $BD(L_i)$. We obtain $Wh^{\mathbf{N}}(L)$, where $\mathbf{N}$ has $i^{th}$ coordinate equal to $n$ and all others $0$.} 
    \label{fig:localBDWH}
\end{figure}

\begin{cor}[also implied by \protect{\cite[Figure 5]{cimasoni}}]
    If the Bing double $BD(L)$ of a link $L$ is slice (topologically or smoothly), then any Whitehead double $Wh^{\mathbf{N}}(L)$ is slice (topologically resp. smoothly). The same is true if $BD(L)$ is ribbon.
\end{cor}
\begin{proof}
    We obtain $Wh^{\mathbf N}(L)$ as a sublink of a slice link by twisting the slice link $BD(L)$ along unknotted components as in the local picture in Figure~\ref{fig:localBDWH}. We then apply Corollary~\ref{cor:twistgencrossing}. 
\end{proof}

Note that Bing doubles of links often preserve linking information; see \cite[Section~7]{cochran1990derivatives}.
On the other hand, the question of what linking information the Whitehead double carries is at the heart of the A-B slice and relative slice approaches to the 4-dimensional topological surgery conjecture \cite{FreedmanABslice,FreedmanABslice2,FreedmanLin}.

For example, the Bing double of the Borromean rings is not topologically slice by Milnor's invariants, yet the slice status of the Whitehead double of the Borromean rings is unknown, despite the recent OpenAI work \cite{openaimathpreprint2026} related to 4-dimensional surgery.
In the knot setting, $Wh^{N}(K)$ is always topologically slice (since it has Alexander polynomial 1), but $BD(K)$ may not b; see \cite{cimasoni}. Moreover, there seem to be no examples in the literature of a knot (or link) whose Bing double is not smoothly slice, but whose Whitehead double is smoothly slice.

\subsection{Twists and Milnor's invariants}
\label{subsec:twistmilnor}

Though a twist on an unknotted component cannot turn a non-slice link into a slice link (or vice versa) as shown in Proposition~\ref{prop:twistssliceinsame4mfd}, it can change the concordance class of a non-slice link as observed in Figure~\ref{fig:whiteheadlinktwist}. 
As surveyed in the introduction, many knot concordance invariants are in fact invariants of the homology cobordism class of the $0$-surgery 3-manifold, so obstructing concordance of 0-friend knots can be a difficult task.
\cite{CFHH} provides the first examples of non-concordant knots with homology cobordant 0-surgeries \emph{rel meridians}, that is, preserving the homology class of the meridian.

In contrast, if links $L$ and $L'$ differ by a twist, then their $\mathbf{0}$-surgeries are homeomorphic through a homeomorphism preserving the \emph{homotopy classes} of the meridians.
In particular, the $\mathbf 0$-surgeries are homology cobordant via a cobordism preserving these homotopy classes.
This is observed in \cite[Section 1.2]{ChaPowell} for the family of links $\mathcal{T}^n_U(L)$ obtained from twisting the Whitehead link as in Figure~\ref{fig:whiteheadlinktwist}.
For a discussion of the induced homomorphism on $\pi_1$, see the proof of Proposition~\ref{prop:milnorinvtpreserved} and note that the longitudes become trivial in the $\mathbf 0$-surgery manifolds.


In the discussion surrounding Figure~\ref{fig:whiteheadlinktwist}, we detect the difference between the Whitehead link and infinitely many of its $\mathbf{0}$-friends by using knot concordance invariants. In this section, we discuss further how to obstruct concordance of $\mathbf{0}$-friends, even when all components are unknotted (and therefore knot invariants are not useful), using Milnor's $\ol\mu$-invariants \cite{Milnor57}. 
This contrasts previous work of Cha--Powell \cite[Theorem 1.2]{ChaPowell}, who produce $\mathbf{0}$-friends with unknotted components and identical $\ol\mu$-invariants.

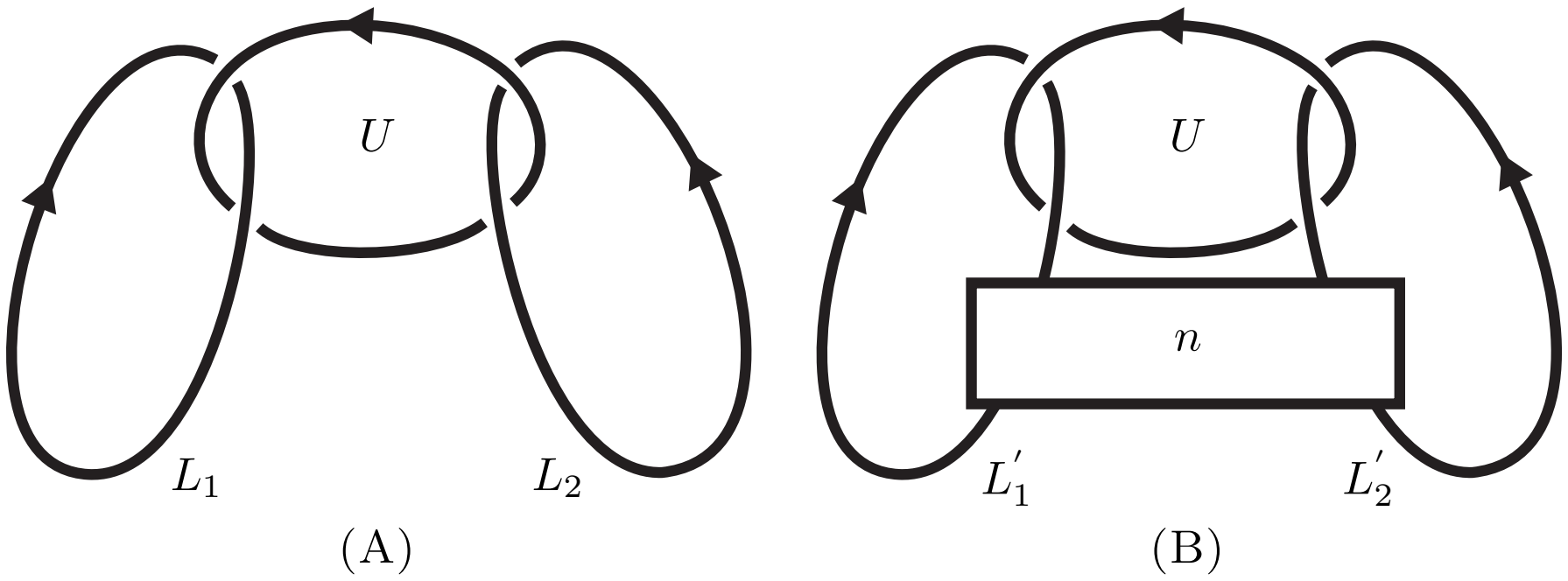
\begin{figure}[t]
    \centering
    \begin{subfigure}{0.4\textwidth} 
       \labellist
\small\hair 2pt
\pinlabel {$U$} at 110 100
\pinlabel {$L_1$} at 60 5
\pinlabel {$L_2$} at 160 5
\endlabellist
    \centering
        \includegraphics[width=\linewidth]{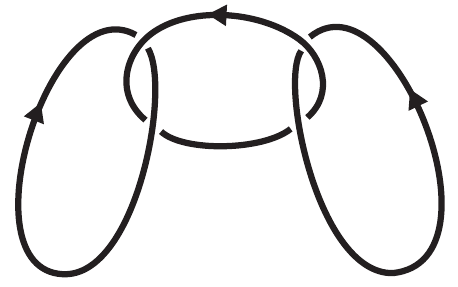}
               \caption{}
               \label{fig:changelinkingnumber1}
    \end{subfigure}
    \begin{subfigure}{0.4\textwidth}
       \centering
             \labellist
 \small\hair 2pt
\pinlabel {$U$} at 110 100
\pinlabel {$n$} at 110 43
\pinlabel {$L_1^{'}$} at 60 5
\pinlabel {$L_2^{'}$} at 160 5
 \endlabellist
        \includegraphics[width=\linewidth]{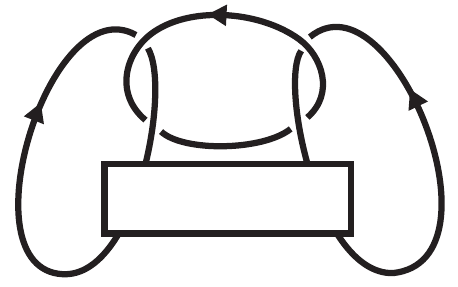}
        \caption{}
        \label{fig:changelinkingnumber2}
    \end{subfigure}      
    \caption{(A): A 3-component link with $lk(L_1, U) = 1$, $lk(L_2, U) = 1$, and $lk(L_1, L_2) = 0$. (B): After twisting $n$ times along $U$, the resulting link has $lk(L_1', U) = 1$, $lk(L_2', U) = 1$, and $lk(L_1', L_2') = n$. }
    \label{fig:changelinkingnumber}
\end{figure}

As a warm-up, observe that we can easily construct examples of $\mathbf{0}$-friends with distinct linking numbers as in Figure~\ref{fig:changelinkingnumber}.
Additionally, Figure~\ref{fig:changelinkingnumber} gives an example of $\mathbf{0}$-friends which do not have the same multivariable Alexander polynomial. Using the KnotTheory package for Wolfram Mathematica, we compute that the multivariable Alexander polynomials\footnote{Recall that the KnotTheory package normalizes these polynomials in order to be symmetric as in \cite[Theorem 8.6, pg 82]{lickorishBook}.} of Figures~\ref{fig:changelinkingnumber1} and~\ref{fig:changelinkingnumber2} when $n=1$, respectively, are \[\frac{t_1-t_2t_3}{\sqrt{t_1t_2t_3}} \hspace{1em} \text{ and } \hspace{1em} \frac{t_2(1-t_3)}{t_1\sqrt{t_3}}.\] Further, these links have equal Conway polynomials (and single variable Alexander polynomials). This cannot happen in the knot case; the Alexander module of a knot is isomorphic to the Alexander module of its $0$-surgery. For details in the link case, see \cite{seger}.

\subsubsection*{Milnor's $\ol\mu$-invariants} Milnor's $\ol\mu$-invariants \cite{Milnor57} are generalizations of linking number and are particularly useful for obstructing the sliceness of links whose components are all unknots. 
We give a quick overview of these invariants.
For each ordered, oriented, $m$-component link $L$ and multi-index $I = (i_1 i_2 i_3 \dots i_k)$ (a sequence of possibly repeating indices from $\{1, 2, \dots, m-1, m\}$)  the \emph{Milnor invariant} $\ol{\mu}_L(I)$ is an integer-valued topological concordance invariant of $L$ obtained in the following way:

Let $G := \pi_1(E_L)$ and define $q := |I| $. Denote the $n^{th}$ term of the lower central series of $G$ (the subgroup of $G$ generated by weight $n$ simple commutators) by $G_n$, and let $\lambda_i\in G$ denote the class of the $0$-framed based longitude of component $i$ of $L$. 

By \cite{Milnor54, Milnor57}, $G/G_n$ can be presented by 
\begin{equation}\label{eq:nilp_pres}
G/G_n = \langle \mu_1, \dots, \mu_{m} \mid [\mu_i, R_n(\lambda_i)] \text{ where }i \in \{1, 2, \dots, m-1, m \},  F_n \rangle 
\end{equation}
when viewed as a quotient of the free group $F$ generated by one meridian $\mu_i$ for each component of $L$. In this presentation, $R_n(\lambda_i)$ is a word representing $\lambda_i$ ``rewritten" modulo weight $n$ simple commutators in the generators $\mu_i$ as detailed in \cite[Section 4]{cochran1990derivatives}, and the remaining relations (denoted $F_n$) are the elements of the $n^{th}$ term of the lower central series of $F$. 

Since we are now working in a quotient of the free group, we can use the Magnus embedding $M$ to embed  $F$ in the power series ring $\mathbb{Z}\langle\langle X_1, ..., X_m\rangle\rangle$ in $m$ non-commuting variables as a subgroup of the group of power series with constant term equal to 1; see \cite[Theorem 5.6]{magnuskarrasssolitar}. This embedding is defined on generators by 
\begin{align*}
    &M(\mu_i) = 1+X_i \\
   & M(\mu_i^{-1}) = 1-X_i+X_i^2 - X_i^3 + \cdots
\end{align*} 
and $w \in F$ is in $F_n$ if and only if the only monomial terms of $M(w)$ with non-zero coefficients are of degree at least $n$ \cite[Theorem 5.7]{magnuskarrasssolitar}. The image $M(w)$ of $w \in F$ is called the \emph{Magnus expansion} of $w$, and Milnor invariants are defined using coefficients of the Magnus expansions $M(R_n(\lambda_i))$ of the (rewritten) longitudes of $L$ as detailed below.
There is also an equivalent perspective of $M: F \rightarrow \mathbb{Z}\langle\langle X_1, ..., X_m\rangle\rangle$ in terms of Fox derivatives as taking the ``Taylor series'' of $w \in F$ (see \cite[Remark 3.8]{gorsky2023triple}), and thus Milnor invariants can be thought of as taking the Taylor series (in a sense) of these $0$-framed longitudes $R_n(\lambda_i)$ and picking out coefficients of specified terms.

We refer to the coefficient of $X_{i_1}X_{i_2}\dots X_{i_{k-2}}X_{i_{k-1}}$ in $M(R_n(\lambda_{i_k}))$ by $\mu_L(i_1 i_2 i_3 \dots i_k)$, and observe that the choice of $n$ must be dealt with and does not show up in the notation.  
When $M(R_n(\lambda_i))$ has no terms of degree less than $r-1$ where $r \leq n$, define \[\ol{\mu}_L(i_1 i_2 i_3 \dots i_k):=\mu_L(i_1 i_2 i_3 \dots i_k)\] when $|i_1 i_2 i_3 \dots i_k| =r $. Otherwise, we reduce $\mu_L(i_1 i_2 i_3 \dots i_k)$ in order to get a well-defined invariant and define 
\[\ol{\mu}_L(i_1 i_2 i_3 \dots i_k) := \mu_L(i_1 i_2 i_3 \dots i_k) \mod \text{gcd}(K) \]
where $K$ is the set of all $\mu_L(J)$ such that $J$ is obtained from $I$ by removing at least one index and permuting the remaining indices cyclically (and can be computed from $M(R_n(\lambda_i))$ as long as $|i_1 i_2 i_3 \dots i_k| \leq n$). For details regarding well-definedness, see \cite{Milnor54}.

We will focus on the lowest-weight non-vanishing $\ol\mu$-invariants of a link, i.e. when there is no indeterminacy. In the rest of this section, we will examine the effect of twisting on the Milnor invariants of a link.

\begin{figure}[t]
    \centering
    \begin{subfigure}{0.45\textwidth} 
       \labellist
\small\hair 2pt
\pinlabel {$U$} at 330 135
\endlabellist
    \centering
        \includegraphics[width=\linewidth]{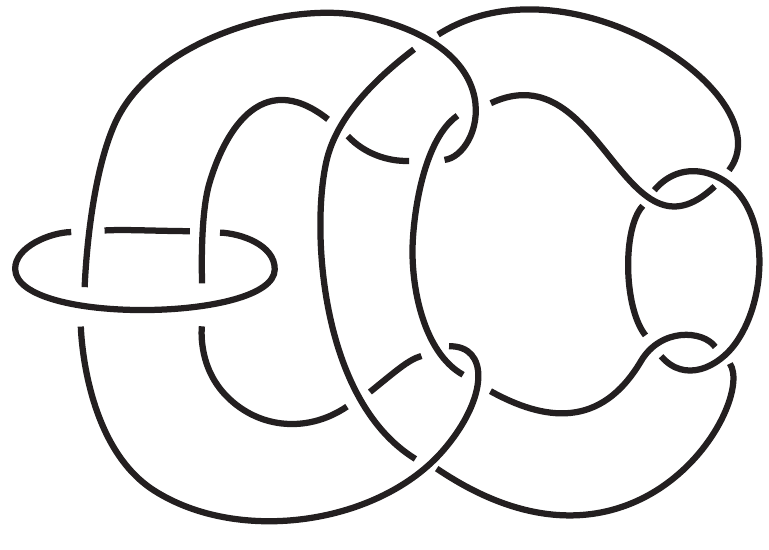}
               \caption{The link $L$.}
               \label{fig:changemilnorinvt1}
    \end{subfigure}
    \begin{subfigure}{0.45\textwidth}
       \centering
             \labellist
 \small\hair 2pt
\pinlabel {$U$} at 330 135
\pinlabel {$n$} at 270 135
 \endlabellist
        \includegraphics[width=\linewidth]{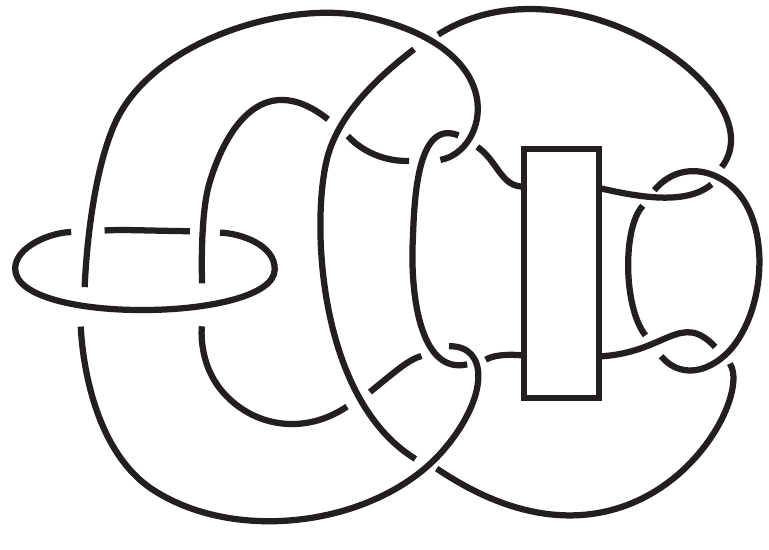}
        \caption{The link $L^n$.}
        \label{fig:changemilnorinvt2}
    \end{subfigure}      
    \caption{(A): A 4-component Brunnian link $L$ with $\overline{\mu}_L(1234)=1$; see \cite[Section 7.4]{cochran1990derivatives}. 
    (B): The link $\mathcal{T}_U^n(L)$ has a $3$-component sublink $(\mathcal{T}_U^n(L))'$ with $\overline{\mu}_{(\mathcal{T}_U^n(L))'}(123123)=-2n$ and $\overline{\mu}_{(\mathcal{T}_U^n(L))'}(121233)=n$ by \cite[Theorem 1.1]{meilhanyasuhara}.}
    \label{fig:changemilnorinvt} 
\end{figure}

\begin{ex} \label{ex:twistMilnor}
In Figure~\ref{fig:changemilnorinvt}, we observe an infinite family of links which differ only by twisting the same unknotted component, yet have sublinks with distinct higher-order Milnor invariants. 
The first non-vanishing Milnor invariant is preserved by any number of twists.
This holds generally, as we now prove. J. Levine proves a similar result for string links in the discussion after \cite[Proposition 6]{Levine}. 
\end{ex}

\begin{prop}\label{prop:milnorinvtpreserved}
Suppose $L'\subset S^3$ is obtained from $L\subset S^3$ via a twist along the unknotted component $U \subset L$, and suppose $L$ has vanishing $\ol{\mu}$-invariants of weight $n$ for each $2 \leq n \leq q$  for some fixed weight $q$ (in particular, $L$ must have vanishing linking numbers).
Then $L'$ also has vanishing $\ol{\mu}$-invariants of weight $\leq q$, and its $\ol{\mu}$-invariants of weight $q+1$ agree with those of $L$. 
\end{prop}

\begin{proof}
Denote $L=\sqcup_{i=1}^{m} L_i$ and $L'=\sqcup_{i=1}^{m} L'_i$, where $L_1$ is the unknotted component of $L$ such that $L'=\mathcal{T}_{L_1}(L)$, so that $L_i'=\mathcal{T}_{L_1}(L_i)$ for each $1\leq i\leq m$. Choose a basepoint $*$ on $\partial\nu L_1$ slightly below the $\lambda$ used to perform twist $\mathcal{T}_{L_1}$ as in Definition~\ref{def:twist}, and let $*'$ be its image under $\mathcal{T}_{L_1}$. Consider the link groups $G=\pi_1(E_L, *)$ and $G'=\pi_1(E_{L'},*')$, and choose based homotopy classes $m_1$, $l_1$ for the meridian and longitude of $L_1$ as in Figure~\ref{fig:generatorsPI1milnortwist} (where this longitude of $L_1$ is again chosen to be slightly below $\lambda$ on $\nu L_1$). Choose a based meridian $m_i$ for each component $L_i$ by taking a meridian of the closest arc of $L_i$ to the basepoint $*$ that intersects the disk bounded by $\lambda$ as in the local picture in Figure~\ref{fig:generatorsPI1milnortwist}, and use this basing to define a based $0$-framed longitude $l_i$. 
Denote the analogous meridian and longitude of $L'_1$ by $m_1'$ and $l_1'$, respectively, and for $2\leq i\leq m$ let $m_i'$ and $l_i'$ denote the images of $m_i$ and $l_i$, respectively, under the twist homeomorphism.
The $m_i'$ are meridians for $L'$.
Since all pairwise linking numbers of $L$ vanish, the $l'_i$ are still a $0$-framed longitudes. 

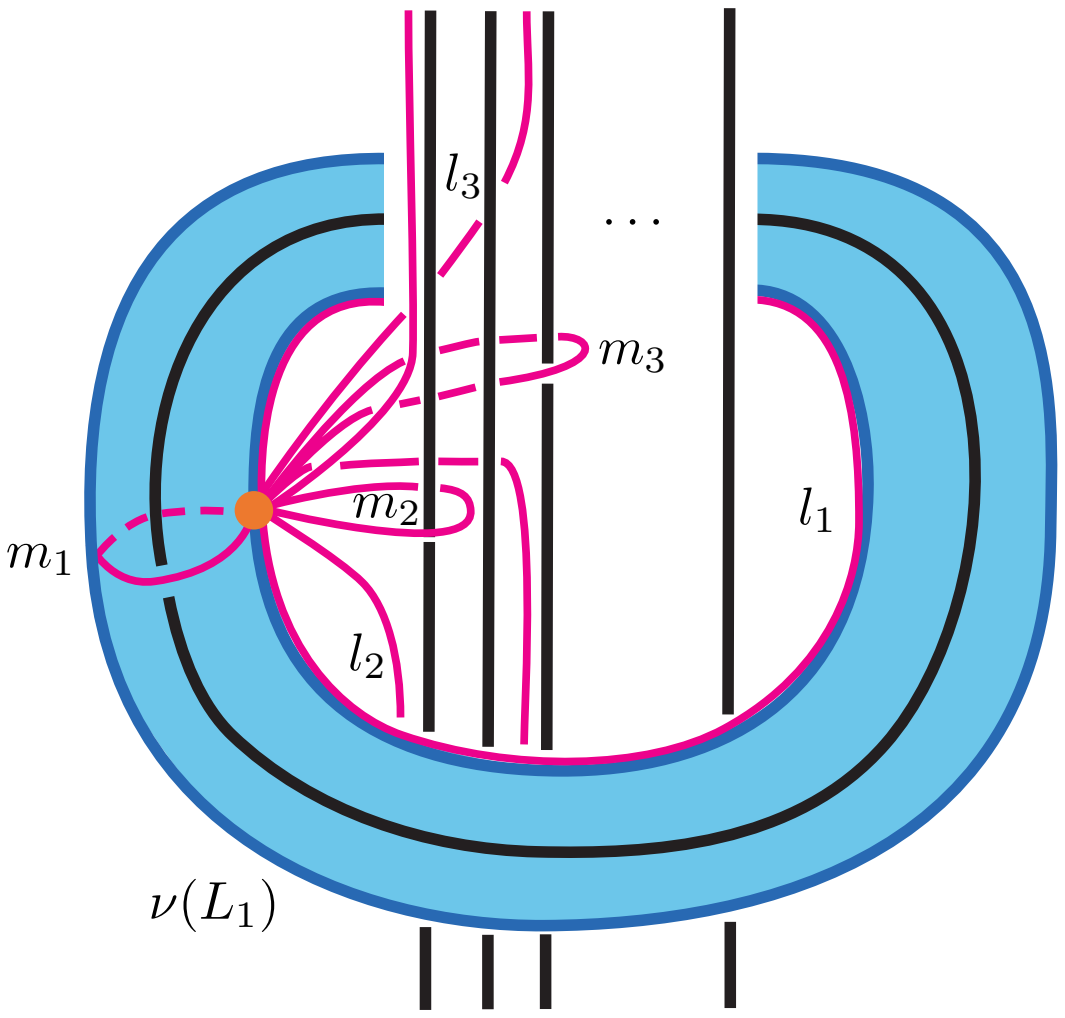
\begin{figure}[b]
        \labellist
\small\hair 2pt
\pinlabel {$\nu(L_1)$} at 40 35
\pinlabel {$m_1$} at -5 125
\pinlabel {$l_1$} at 197 138
\pinlabel {$l_2$} at 80 100
\pinlabel {$m_2$} at 85 138
\pinlabel {$m_3$} at 149 178
\pinlabel {$l_3$} at 105 225
\pinlabel {$\dots$} at 150 213
\endlabellist
    \centering
    \includegraphics[width=0.45\linewidth]{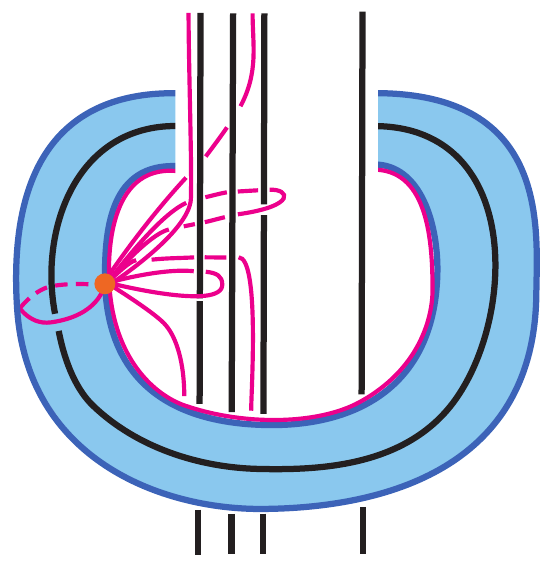}
    \caption{A local picture of the basepoint of $E_L$ on $\nu L_1$ together with based meridians and longitudes, one for each component of $L$, in the proof of Proposition~\ref{prop:milnorinvtpreserved}.}
    \label{fig:generatorsPI1milnortwist}
\end{figure}

The twist $\mathcal{T}_{L_1}$ induces an isomorphism $\phi:G\xrightarrow{\cong}G'$ satisfying the following conditions:

\begin{itemize}
\item $\phi(m_1)=l'_1m'_1$,
\item $\phi(m_i)=m'_i$ for each $2\leq i\leq m$, and
\item $\phi(l_i)=l'_i$ for each $1\leq i\leq m$.
\end{itemize}

Now assume $L$ has vanishing $\ol{\mu}$-invariants of weight $\leq q$. It is a classical result (that follows from the definition of Milnor invariants) that $l_i \in G_n$ for each $n\leq q$. We immediately see  $l'_i \in G'_n$ for each $n\leq q$ and therefore all $\ol{\mu}$-invariants of $L$ of weight $\leq q$ vanish. 

Now write each $l_i$ modulo $G_{q+1}$ as a word $l_i=w_i(m_1, \dots,m_{m})$ in the meridians of $L$. In the language of Equation~\ref{eq:nilp_pres} we should call this word $R_{q+1}(l_i)$, but we will suppress this from the notation. We immediately obtain the equivalence \[l_i' = \phi(l_i) \equiv w_i(l_1'm_1',m_2',\dots,m_m')\pmod{G'_{q+1}} .\] 
We will refer to $w_i(l_1'm_1',m_2',\dots,m_m')$ as $w'_i$. 

As $l_1'\in G'_q$, we have $l_1'm_i'\equiv m_i'l_1'\pmod{G'_{q+1}}$ for each $i$, and similarly for $(l_1')^{-1}$.
For each longitude $l'_i$ we may therefore collect all appearances of $l_1'$ at the end of the word $w'_i$ and obtain 
\[w'_i \equiv w_i(m_1',m_2',\dots,m_m')(l'_1)^k \pmod{G'_{q+1}}\]
where $k$ is the number of times $m_1$ appears in $w_i(m_1, \dots,m_{m})$ counted with sign.
Since $L_1$ has linking number 0 with its own longitude and with all other components of $L$, $m_1$ appears algebraically $0$ times in the word $w_i(m_1, \dots,m_{m})$. Therefore $k=0$, and we see $l_i'\equiv w_i(m'_1,\dots,m'_m)\pmod{G'_{q+1}}$.

Thus, the $\ol{\mu}$-invariants of weight $q+1$ of $L'$ agree with those of $L$, as the corresponding coefficients of the Magnus expansions of $l_i$ and $l_i'$ agree. \end{proof}

To conclude this section, we extend Example~\ref{ex:twistMilnor}. 
We provide examples of $\mathbf{0}$-friends $L^n$ and $J^n$ whose first non-vanishing $\ol{\mu}$-invariant is weight $n$, but where all sublinks of $L^n$ are trivial (and thus have vanishing $\ol{\mu}$-invariants), while a sublink of $J^n$ has nontrivial $\ol{\mu}$-invariants of weight $2n-2$.

\begin{prop}\label{prop:realizemilnortwist}
Given any $n > 2$, there is an $n$-component Brunnian link $L^n\subset S^3$ with first nonvanishing $\ol{\mu}$-invariants of weight $n$ and an unknotted component $L^n_1\subset L^n$ such that the link $J^n$ obtained from $L^n$ by twisting along $L^n_1$ has a proper sublink with a first non-vanishing $\ol{\mu}$-invariant of weight $>n$.\end{prop} 
\begin{proof}

By \cite[Section 7]{cochran1990derivatives}, we can construct $L^n$ by ``Bing doubling a Hopf link along a tree." For example, Figure~\ref{fig:changemilnorinvt1} is a Brunnian link with a nontrivial $\ol{\mu}$-invariant of weight 4 constructed by Bing doubling the Hopf link along the tree in Figure~\ref{fig:treebingdouble}.
Roughly speaking, this procedure builds a link with a longitude whose based homotopy class is the weight 4 commutator $[x_1, [x_2, [x_3, x_4]]]$ in the free group on meridians $x_1$, $x_2$, $x_3$, and $x_4$. 

    \begin{figure}
        \centering
   \begin{tikzpicture}[sibling distance=15mm]
  \node (root)  {$(x_1, (x_2, (x_3, x_4)))$} [grow'=up]
    child {node {$x_1$}}
    child  { 
      child {node {$x_2$}}
      child { child {node {$x_3$}}
      child {node {$x_4$}}}
    };
\end{tikzpicture}
        \caption{The Milnor invariant $\ol{\mu}(1234)$ can be realized by Bing doubling the Hopf link along this tree corresponding to bracketing $(x_1, (x_2, (x_3, x_4)))$ following the antiderivative procedure in \cite[Section 7]{cochran1990derivatives}. The resulting link is Figure~\ref{fig:changemilnorinvt1}.}
        \label{fig:treebingdouble}
    \end{figure}
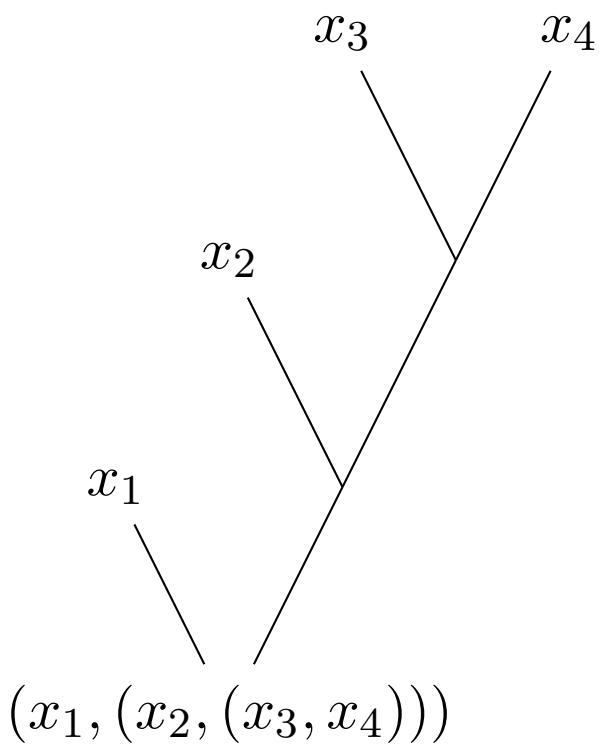

Observe that $L^3$ constructed analogously is the Borromean rings viewed as the Bing double of one component of the Hopf link (it corresponds to the bracketing $(x_1, (x_2, x_3))$ of meridians $x_1$, $x_2$, and $x_3$). In Figure~\ref{fig:changemilnorinvt}, let $L^4$ be Figure \ref{fig:changemilnorinvt1} and $J^4=\mathcal{T}_U^1(L)$ be Figure~\ref{fig:changemilnorinvt2}. We see  $(\mathcal{T}_U^1(L))'$ has the Whitehead link $W$ as a sublink, and $\ol{\mu}_W(1122)=1$ .

In general, for $n>2$, let $L^n$ be the ordered link corresponding to the bracketing \[(x_1, (x_2, (x_3, ... (x_{n-1}, x_n)))).\] 
Just as in Figure~\ref{fig:changemilnorinvt}, a twist along the $n^{th}$ component will yield a new link $J^n$ whose first $n-1$ components form $Wh^{-1}_{n-1}(L^{n-1})$ (i.e. the $(n-1)^{st}$ component of $L^{n-1}$ has been Whitehead doubled with a right-handed clasp). Again using \cite[Theorem 1.1]{meilhanyasuhara}, we observe that \[\ol{\mu}_{Wh_{-1}^{n-1}(L^{n-1})}(12\cdots(n-1)12\cdots(n-1))=-2 \text{ and}\] \[\ol{\mu}_{Wh^{-1}_{n-1}(L^{n-1})}(12\cdots(n-2)12\cdots(n-2)(n-1)(n-1))=1,\]
while the only non-vanishing Milnor's invariants of  $L^n$ are weight $n$ by construction.
\end{proof}


\section{ROYGBIV Links and Examples} \label{sec:roygbiv}

In \cite{manopicci}, Manolescu--Piccirillo show that any homeomorphism between the $0$-surgeries of two knots arises from an associated $3$-component link in the following way. 

\begin{dfn}[\protect{\cite[Definition 1.1]{manopicci}}] \label{def:RBG}
An \emph{$RBG$ link} $L=R \cup B \cup G \subset S^3$ is a $3$-component rationally framed link, with framings $r$, $b$, and $g$, respectively, such that $H_1(S_{(r,b,g)}^3(L); \mathbb{Z}) \cong \mathbb{Z}$, together with homeomorphisms \[\psi_B: S^3_{(r,g)}(R \cup G) \xrightarrow{\cong} S^3 \hspace{1em} \text{ and } \hspace{1em} \psi_G: S^3_{(r,b)}(R \cup B) \xrightarrow{\cong} S^3.\]
\end{dfn}

\begin{thm}[\protect{\cite[Theorem 1.2]{manopicci}}] \label{thm:RBG}
Any $RBG$ link has a pair of associated knots $K_B$ and $K_G$ and homeomorphism $\phi_L: S^3_0(K_B) \rightarrow S^3_0(K_G)$. Conversely, for any $0$-surgery homeomorphism $\phi: S_0^3(K) \rightarrow S_0^3(K') $, there is an associated RBG link $L_{\phi}$ with $K_B=K'$, $K_G=K$, and $\phi_L=\phi$.
\end{thm}

\noindent As indicated by the name, the components $R$, $B$, and $G$ are usually colored red, blue, and green, respectively. 

Definition~\ref{def:RBG} and Theorem~\ref{thm:RBG} provide a useful way of repackaging a $0$-surgery homeomorphism into a surgery diagram, and all of the known constructions of $0$-friends arise as special cases of $RBG$ links (such as annulus twisting, dualizable patterns, and Yasui's constructions) \cite{manopicci}. Moreover, this construction was crucial to the recent resolution of Gordon's 1978 conjecture on Dehn surgery \cite{haydenpicciwake}.

While twisting allows us to easily find links which are $\mathbf{0}$-friends and are not concordant to each other (see Section~\ref{sec:twist}), by Proposition~\ref{prop:twistssliceinsame4mfd} it is not useful in the attempt to find $\mathbf{0}$-friends that have different (strong) slice statuses. 
We define the following generalization of $RBG$ links in order to have another tool to find $\mathbf{0}$-friends.

\roygbivdef*

\noindent (In the special case $k=7$ and $n=1$, one can color the components of $S$ orange, yellow, indigo, and violet if desired.)

In Definition~\ref{def:roygbiv}, we can view the $R$, $B$, and $G$ sublinks as the mechanism by which a $\mathbf{0}$-surgery homeomorphism, and the sublink $S$ is along for the ride. 
Similarly to the knots $K_B$ and $K_G$ from Theorem~\ref{thm:RBG}, we can think about a ROYGBIV link as encoding a pair of links in $S^3$, where $(\mathbf{r},  \mathbf{g})$-surgery on the sublink $R \cup G$ yields the link $L_B \coloneqq \psi_B(B \cup S) \subset S^3$ and $(\mathbf{r},  \mathbf{b})$-surgery on the sublink $R \cup B$ yields the link $L_G \coloneqq\psi_G(G \cup S) \subset S^3$. While every $0$-surgery homeomorphism of knot $0$-friends arises from an RBG link, for links there are subtle framing issues which arise in a result analogous to Theorem~\ref{thm:RBG}.

\roygbivthm*

\begin{proof}
$\bm{(\implies)}$ Let $L=R\cup B\cup G\cup S $ be a $k$-component ROYGBIV link. 
Let $(L_B,\mathbf{f_B})$ be the framed link in $S^3$ which is the image of the framed link $(B \cup S,(\mathbf{b},\mathbf{s}))$ under the homeomorphism $\psi_B$. 
Similarly, let $(L_G,\mathbf{f_G})$ be the image of the framed link $(G \cup S,(\mathbf{g}, \mathbf{s}))$ under $\psi_G$. 
We thus have homeomorphisms 
\[\psi_B^*:S^3_{\mathbf{r},\mathbf{b},\mathbf{g}, \mathbf{s}}(R\cup B\cup  G \cup S)\xrightarrow{\cong}S^3_{\mathbf{f_B}}(L_B) \text{ and } \] \[\psi_G^*:S^3_{\mathbf{r},\mathbf{b},\mathbf{g}, \mathbf{s}}(R \cup B \cup G \cup S)\xrightarrow{\cong}S^3_{\mathbf{f_G}}(L_G). \]
Define $\phi=\psi_G^*\circ(\psi_B^*)^{-1}$. 
To show that $\phi$ is the desired $\mathbf 0$-surgery homeomorphism, it suffices to prove $\mathbf{f_B}=\mathbf{f_G}=\mathbf{0}$.

For any rationally framed $m$-component link $(L,\mathbf{f})$, the Mayer-Vietoris sequence arising from the decomposition $S^3_{\mathbf{f}}(L)=E_L\cup_{\partial E_L}(\sqcup_{i=1}^m (S^1\times D^2))$ yields a presentation of $H_1(S^3_{\mathbf{f}})$: \[H_1(\partial E_L)\to H_1(E_L)\oplus H_1(\sqcup_{i=1}^m (S^1\times D^2))\twoheadrightarrow H_1(S^3_{\mathbf{f}}(L))\to 0.\]
Let $\{\lambda,\mu\}$ be a symplectic basis of curves for $\partial (S^1\times D^2)$, where $\mu$ is the meridian. 
Denote the longitude and meridian of $L_i$, the $i\upth$ component of $L$, by $\lambda_i$ and $\mu_i$, respectively, and take the basis $\{\lambda_i,\mu_i\}$ for $H_1(\partial\nu L_i)$. 
Suppose $\mathbf{f}=(f_i)_i$ is given by $f_i=\frac{p_i}{q_i}\in\mathbb{Q}\cup\{\frac{\pm 1}{0}\}$, so that the gluing maps $\partial (S^1\times D^2)\xrightarrow{\cong}\partial\nu L_i$ are given by $\mu\mapsto q_i\lambda_i+p_i\mu_i$, $\lambda\mapsto s_i\lambda_i+r_i\mu_i$, where $s_ip_i-q_ir_i=-1$. 
Then the homomorphism $H_1(\partial\nu L_i)\to H_1(S^1\times D^2)$ appearing in the presentation above is given by $\lambda_i\mapsto -p_i\lambda$, $\mu_i\mapsto q_i\lambda$.
Thus, the presentation matrix for $H_1(S^3_{\mathbf{f}}(L))$ associated to the above presentation is 
\[A=\left( 
\begin{array}{c|c} 
  lk & I \\ 
  \hline 
  -\text{diag}(\mathbf{p}) & \text{diag}(\mathbf{q}) 
\end{array} 
\right), \]
where $lk$ denotes the linking matrix for $L$ with zeros on the diagonal and $I$ denotes the $m\times m$ identity matrix.

Now suppose $H_1(S^3_{\mathbf{f}}(L))\cong \mathbb{Z}^m$, so that the $2m\times 2m$ matrix $A$ has rank $m$.
Observe that the last $m$ columns of $A$ are linearly independent. 
This precludes the possibility that $q_i=0$ for some $i$, for $q_i=0$ implies $p_i=\pm 1$, which implies that the $i^\text{th}$ column of the presentation matrix is linearly independent from the last $m$ columns.
Since the lower-left and lower-right blocks are diagonal and $q_i\neq 0$ for each $i$, column $i$ is a (possibly zero) multiple of column $i+m$ for each $1\leq i\leq m$. 
For each $i$, this multiple is in fact zero, since $lk$ has zeros on the diagonal and $I$ does not. 
In other words, the first $m$ columns of $A$ consist only of zeros, so all linking numbers of components of $L$ vanish and $\mathbf f=\mathbf 0$.

Thus, as the $(n+s)$-component links $L_B$ and $L_G$ by assumption satisfy \[H_1(S^3_{\mathbf{f_B}}(L_B))\cong H_1(S^3_{\mathbf{f_G}}(L_G))\cong\Z^{n+s},\]
we conclude that both have vanishing pairwise linking numbers, and $\mathbf{f_B}=\mathbf{f_G}=\mathbf{0}$.
The homeomorphism $\phi$ is therefore the desired $\mathbf{0}$-surgery homeomorphism.

$\bm{(\impliedby)}$ Now suppose $L$ and $L'$ are $m$-component links with vanishing pairwise linking numbers which admit a $\mathbf{0}$-surgery homeomorphism $\phi:S^3_{\mathbf{0}}(L) \rightarrow S^3_{\mathbf{0}}(L^{\prime})$. 
Let $\mu_{L'}\subset S^3$ be the $m$-component link consisting of the meridians for $L'$.
Consider the framed link $\phi^{-1}((\mu_{L'},\mathbf{0}))\subset S^3_{\mathbf{0}}(L)$.
Let $(R,\mathbf{r})$ be the framed link in $S^3$ which becomes $\phi^{-1}((\mu_{L'},\mathbf{0}))$ after performing $\mathbf{0}$-surgery on $L$.

We claim $R\cup L\cup \mu_R$ with framings $(\mathbf{r},\mathbf{0},\mathbf{0})$ is a $(3m)$-component ROYGBIV link with $S=\emptyset$, where $\mu_R$ is the $n$-component link consisting of the meridians for $R$. Performing $n$ slam-dunks on $R\cup\mu_R$ deletes the link $\mu_R$ and changes the framings on the components of $R$ to $-\infty$. The link $R$ may then be deleted. 
The framed link $L$ remains unchanged, so we have a homeomorphism \[\psi_B:S^3_{\mathbf{r},\mathbf{0}}(R\cup\mu_R)\xrightarrow{\cong}S^3\] which preserves the framed link $(L,\mathbf{0})$, that is, $L_B=L$.

To obtain the homeomorphism \[\psi_G:S^3_{\mathbf{r},\mathbf{0}}(R\cup L)\xrightarrow{\cong} S^3,\] first note that $\phi$ induces a homeomorphism \[S^3_{\mathbf{r},\mathbf{0}}(R\cup L)\xrightarrow{\cong} S^3_{\mathbf{0},\mathbf{0}}(\mu_{L'}\cup L').\]
The link which $(\mu_R,\mathbf{0})$ becomes after performing $(\mathbf{r},\mathbf{0})$-surgery on $R\cup L$ is sent to the link $(\mu_{\mu_{L'}},\mathbf{0})$ becomes after performing $(\mathbf{0},\mathbf{0})$-surgery on $\mu_{L'}\cup L'$, where $\mu_{\mu_{L'}}$ is the $m$-component link in $S^3$ consisting of meridians for $\mu_{L'}$.
Consider the framed link $\mu_{L'}\cup L'\cup\mu_{\mu_{L'}}\subset S^3$ with framings $(\mathbf{0},\mathbf{0},\mathbf{0})$.
Slide each component of $\mu_{\mu_{L'}}$ over the corresponding component of $L'$. This turns $\mu_{\mu_{L'}}$ into a parallel copy of $L'$, which we denote $L'_\mu$ for now to avoid confusion with the link $L'$.
The framings on $L'_\mu$ remain $\mathbf{0}$, but $L'_\mu$ is now split from $\mu_{L'}$.
In other words $\mu_{L'}$ consists of meridians for $L'$ which do not link any other components.
Performing $m$ slam-dunks on $L'\cup\mu_{L'}$ again deletes the link $\mu_{L'}$ and changes the framings on the components of $L'$ to $-\infty$.
The link $L'$ may then be deleted, leaving the $m$-component framed link $(L'_\mu,\mathbf{0})$, which we now call $L'$ since it was a parallel copy of the original link $L'$.
This describes a homeomorphism \[S^3_{\mathbf{0},\mathbf{0}}(\mu_{L'},L')\xrightarrow{\cong} S^3\] which sends the image of the framed link $(\mu_{\mu_{L'}},\mathbf{0})$ to $(L',\mathbf{0})$.
The composite of this homeomorphism with the previous one induced by $\phi$ yields the desired homeomorphism \[\psi_G:S^3_{\mathbf{r},\mathbf{0}}(R\cup L)\xrightarrow{\cong} S^3\] with $L_G=L'$.
\end{proof}

\subsection{Special ROYGBIV links}\label{sec:specialROYGBIV}

In certain cases, RBG links can be interpreted as Kirby diagrams. The notation $\mu_K$ will denote the meridian of the knot $K$. Observe the following:
\begin{itemize}[leftmargin=*]
    \item If $R \cup B$ and $R \cup G$ are each isotopic to $R \cup \mu_R$, $r \in \mathbb{Z}$, and $(b,g)=(0,0)$, then we can instead interpret the framed link $(R \cup B \cup G, (r,0,0))$ as a Kirby diagram for $X_{(r,0,0)}(R \cup B \cup G)$. These are called \emph{special RBG links} in \cite[Section 4.1]{manopicci}. Then,  $\psi_B: S^3_{(r,g)}(R \cup G) \rightarrow S^3$ can be realized $4$-dimensionally by sliding $B$ over $R$ guided by the disk $\Delta_G$ bounded by $G$ until $B$ no longer intersects $\Delta_G$. We then can surger the $0$-framed $2$-handle attached to the unknot $G$ to a $1$-handle and see that $R$ and $G$ form a canceling 1-2 handle pair, leaving behind a Kirby diagram of $X_0(K_B)$. Similarly, we can obtain a Kirby diagram of the $0$-trace of $K_G$ by handlesliding $G$ over $R$ guided by the disk $\Delta_B$, surgering $B$ to a $1$-handle, and canceling $B$ and $R$ to leave behind a Kirby diagram of $X_0(K_G)$. Such an RBG link can sometimes yield a trace diffeomorphism, but does not always; see $J_1[k]$ in \cite[Section 6.2]{millerpicci}.
    \item If $R \cup B$ is isotopic to $\mu_B \cup B$ and $R \cup G$ is isotopic to $\mu_G \cup G$ where $r=0$ and $b+g = 2 \text{lk}(B,G)$ as in \cite{donatone2026conwayinfinite}, we can interpret the framed link $(R \cup B \cup G, (r,b,g))$ as a Kirby diagram for a $4$-manifold with one (red) $1$-handle and two $2$-handles attached along the sublink $B \cup G$ with framing $(b,g)$. Then, we can at times view the homeomorphisms $\psi_B: S^3_{(r,g)}(R \cup G) \rightarrow S^3$ and $\psi_G: S^3_{(r,b)}(R \cup B) \rightarrow S^3$ as realizing either (the effect in the boundary) of $(R \cup G, (r,g))$ as a canceling pair of 1 and 2 handles, or $(R \cup B, (r,g))$ as a canceling pair of 1 and 2 handles. By \cite[Proposition 16]{donatone2026conwayinfinite}, for such RBG links $K_B$ and $K_G$ have not only homeomorphic $0$-surgeries, but also diffeomorphic traces. \cite{manopicci} contains related results.
\end{itemize}

The restrictions above allow hands-on constructions of $0$-friends using surgery diagrams which have been useful in application. We can generalize them to ROYGBIV links in the following way.

\begin{dfn} \label{def:specialroygbiv} Let $\mu_R$ denote the set of meridians for $R$. A ROYGBIV link $L$ is \textit{special} if $\mathbf{b}=\mathbf{g}=\mathbf{s}=\mathbf{0}$, $\mathbf{r} \in \mathbb{Z}^n$ and,

\begin{itemize}
    \item  $R \ \cup \ B $ is isotopic to $R \ \cup \ \mu_R $, possibly after a sequence of handle slides of $L$,
    \item $R \ \cup \ G $ is isotopic to $R \ \cup \ \mu_R $, possibly after a sequence of handle slides of $L$.
\end{itemize}
\end{dfn}

Given a special ROYGBIV link, we can realize $L_B$ by handlesliding the components of $L$ until $G$ is an unlink, then handeslide $B \ \cup \ S$ off $G$ using the disjoint disks bounded by the components of $G$. Then, we can apply the slam dunk homeomorphisms as in \cite[Definition 4.1]{manopicci} to obtain a diagram for $L_B$. We obtain $L_G$ similarly. 

\begin{ex}\label{ref:roygbivfromRBG}
    For a given special RBG link $L$, such as in \cite[Figure 13]{manopicci}, we can insert an $n$-component link $S$ into $S^3 \setminus (L \ \cup \Delta_B \ \cup \Delta_G)$ to obtain a special ROYGBIV link as long as we are careful to preserve the framing conditions in the definition. 
    We can further take a special ROYGBIV link $L=R \ \cup \ B \ \cup \  G \ \cup \ S$ and add a new sublink $S'$ to $S$ in the complement of $S^3 \setminus L$.
     Moreover, since in this case $B$ can be slid off $G$ using $\Delta_G$ entirely in the complement of $S$ (and vice versa for $G$), we can treat any component of $S$ as a companion knot for any satellite operation and obtain even more (likely distinct) special ROYGBIV links with the same starting special RBG link. In even more generality, we can perform \emph{string link multi-infection} (see \cite{cochranfriedlteich}) on $S$ as long as the embedded, thickened $r$-multidisk $\mathbb{E}_\phi$ along which the infection is performed does not intersect the original RBG link $L$ nor the disks $\Delta_B$ and $\Delta_G$.
    \end{ex}

We conclude this paper with several examples of ROYGBIV links.

\begin{ex}\label{ex:ROYGBIVwhiteheadlink}
Consider the ROYGBIV link $L_n$ in Figure~\ref{fig:whiteheadlinkROYGBIV}, where $R$ is colored red, $B$ is colored blue, $G$ is colored green, and $S$ is colored black. The RBG link $R \ \cup B \cup G$ (without $S$) provides $L_B$ and $L_G$ that are isotopic (they are twist knots). 
Call the associated $2$-component links $L_{B,n}$ and $L_{G,n}$, pictured in Figure~\ref{fig:Lb_and_Lg_whiteheadlink}. Unlike in the RBG case, in order to eventually cancel the green and red components we must slide both $G$ and $S$ off $B$.
Observe that $L_{B,0}$ and $L_{G,0}$ are isotopic, $L_{B,-1}$ is the Whitehead link, and $L_{G,-1}$ is the mirror of the example from Figure~\ref{fig:whiteheadlinktwist2} (i.e. a left-handed twist along one of the components of $L_{B,-1}$.

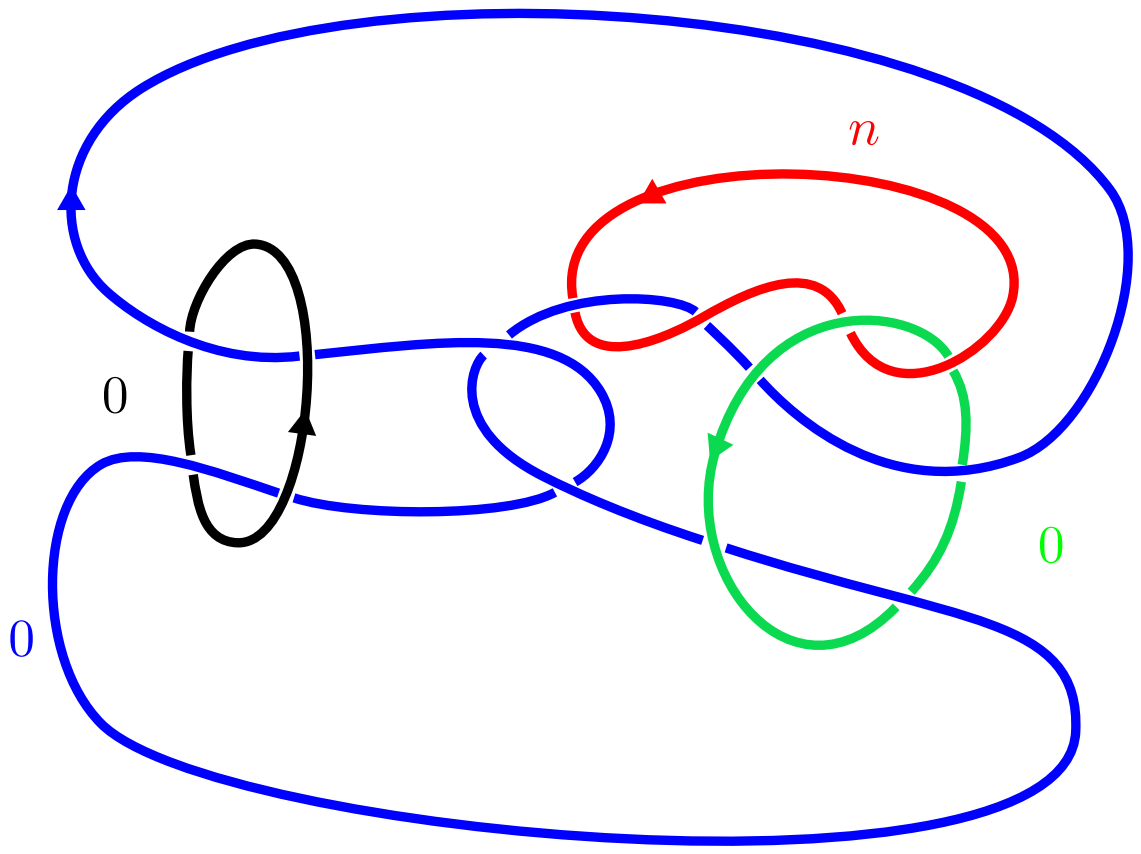
\begin{figure}[t]
    \centering
       \labellist
\small\hair 2pt
\pinlabel { $0$} at 50 250
\pinlabel {{\color{blue} $0$}} at 0 120
\pinlabel {{\color{red}$n$}} at 450 390
\pinlabel {{\color{green}$0$}} at 550 170
\endlabellist
    \centering
        \includegraphics[width=.5\linewidth]{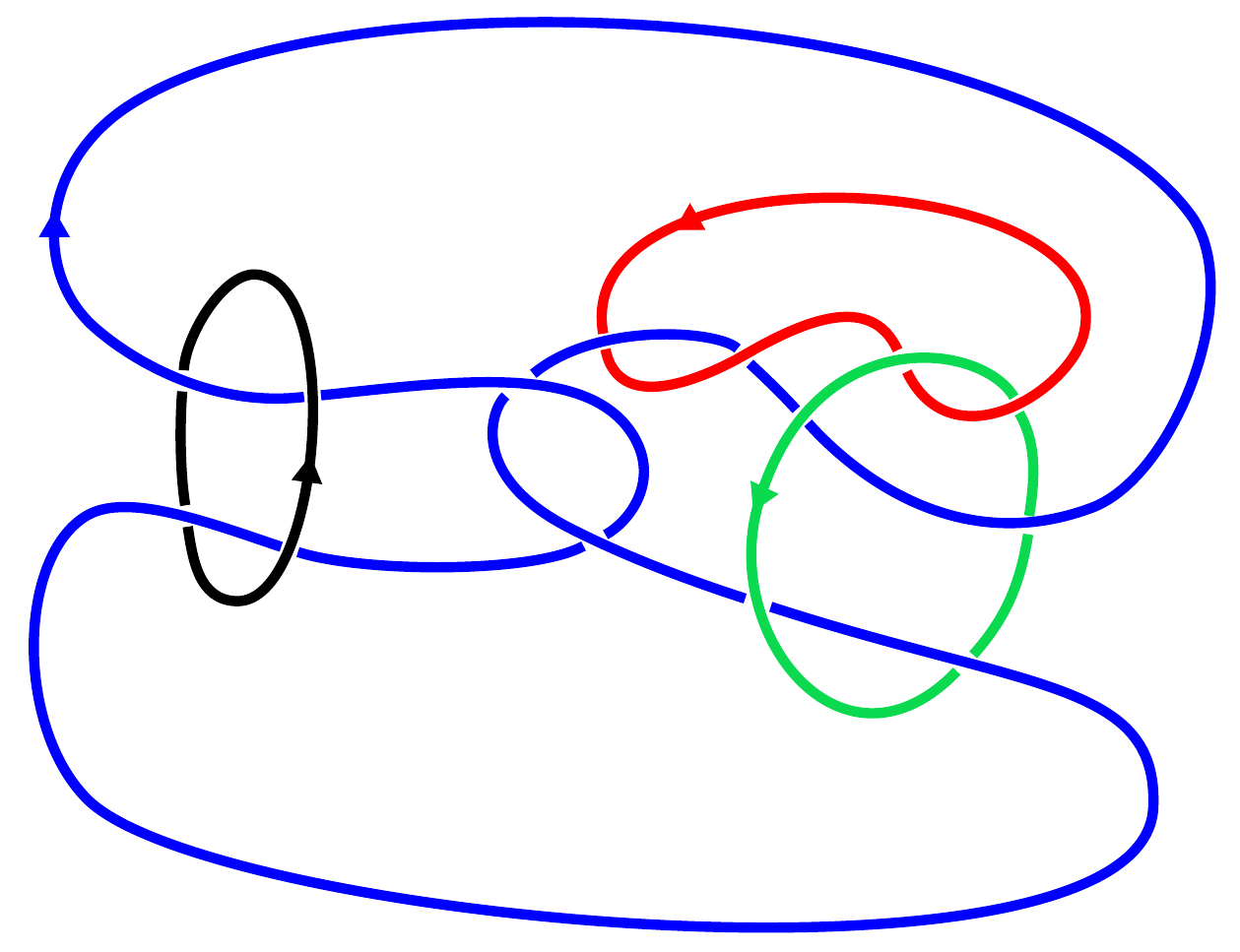}
                \caption{A ROYGBIV link $L_n$.}
                \label{fig:whiteheadlinkROYGBIV}
\end{figure}


\begin{figure}[t]
    \centering
    \begin{subfigure}{0.45\textwidth} 
       \labellist
\small\hair 2pt
\pinlabel {{\color{blue}$n$}} at 82 343
\endlabellist
    \centering
        \includegraphics[width=\linewidth]{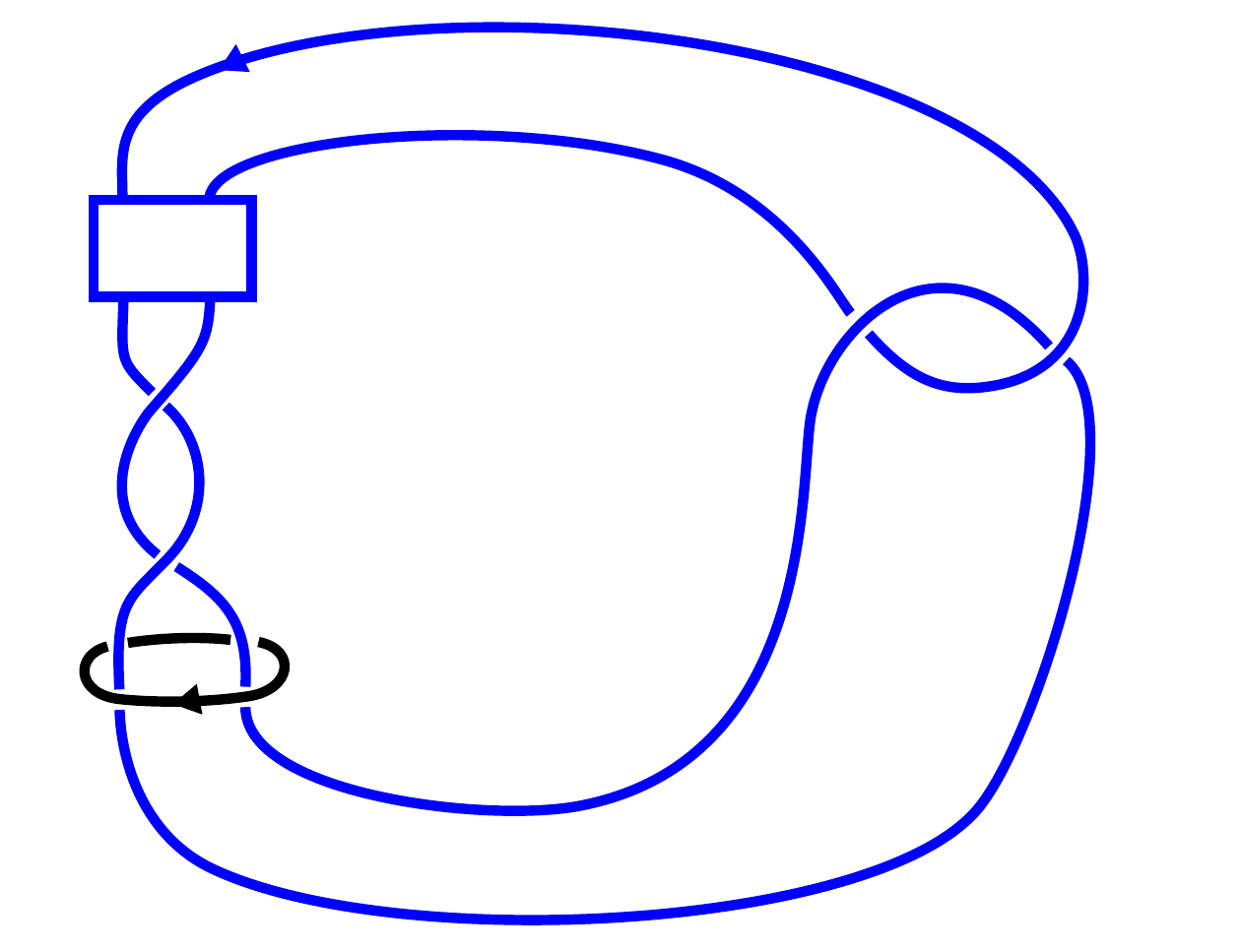}
                \caption{}
    \end{subfigure}
    \begin{subfigure}{0.45\textwidth}
       \centering
           \labellist
\small\hair 2pt
\pinlabel {$n$} at 107 207
\endlabellist
        \includegraphics[width=\linewidth]{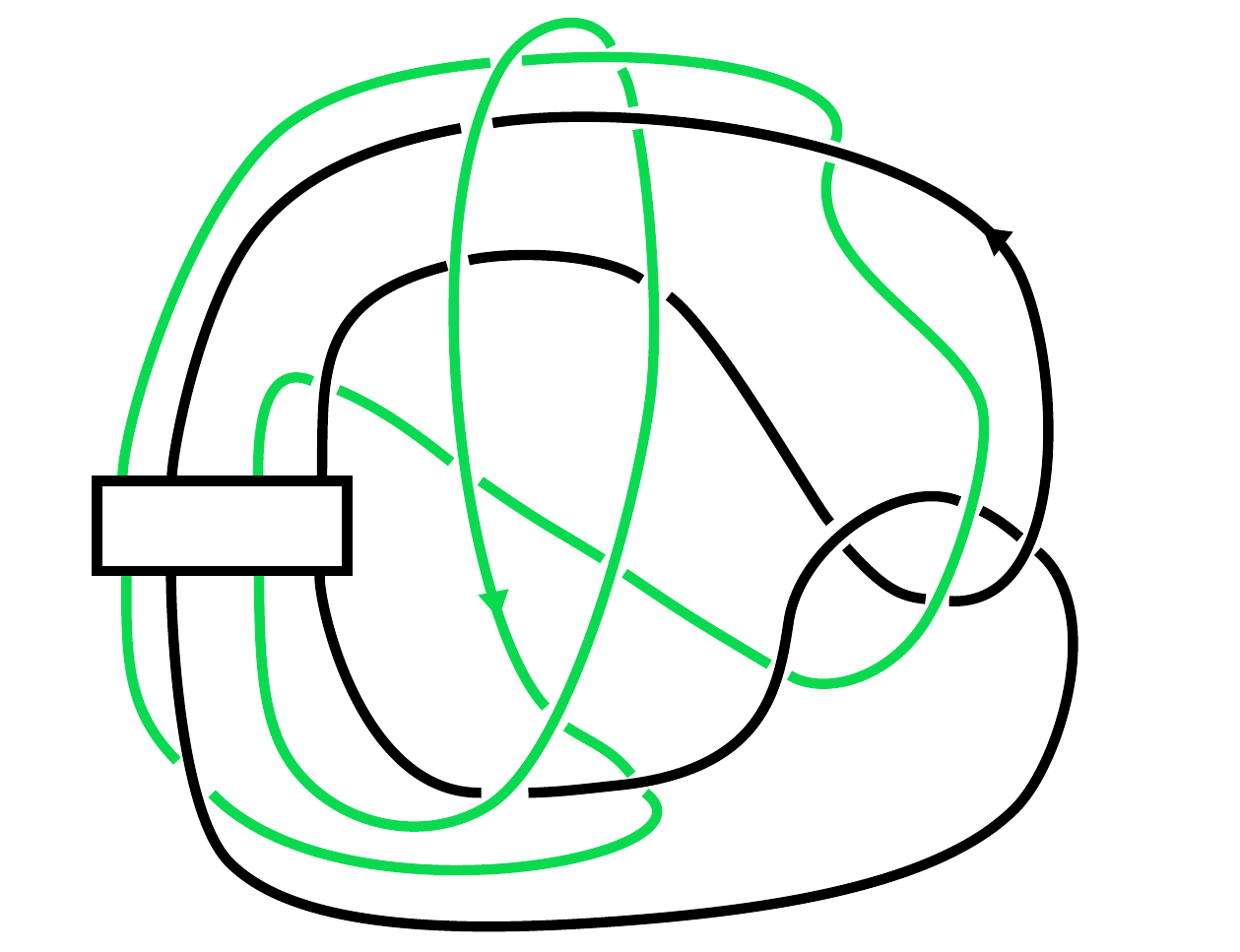}
         \caption{}
    \end{subfigure}      
     \caption{(A): The $n+1$-twisted Whitehead link $L_{B,n}$, obtained from the ROYGBIV link in Figure~\ref{fig:whiteheadlinkROYGBIV}. (B): The link $L_{G,n}$ obtained from the ROYGBIV link in Figure~\ref{fig:whiteheadlinkROYGBIV}.
    } 
    \label{fig:Lb_and_Lg_whiteheadlink}
\end{figure}

\begin{prop}\label{lem:whiteheadROYGBIVlem}
$L_{B,n}$ and $L_{G,n}$ are not concordant to each other when $n \neq 0, -1$.
    
\end{prop}
\begin{proof}
We see $L_{B,-1}$ is the Whitehead link (whose components are unknots) and the components of $L_{G,1}$ are $4_1$ and $6_1$, so these links cannot be concordant.

Denote the twist knot (with a positive clasp) and $m$ positive half twists by $K_m$\footnote{In all diagrams in this paper, twist boxes denote full twists. This $K_m$ is the only time we will refer to half twists.}. When $n \notin \{0, \pm1\}$, the black component of $L_{B,n}$ is an unknot, and the blue component of $L_{B,n}$ is $K_{2n+2}$ when $n>1$ and the mirror of $K_{2n+1}$ when $n<-1$ (these are again the examples from Example~\ref{fig:whiteheadlinktwist}). In $L_{G,n}$, the black component is $K_{2n}$ when $n>1$ and the mirror of $K_{2n-1}$ when $n<-1$, and the green component is $K_{2n+2}$ when $n>1$ and the mirror of $K_{2n+1}$ when $n<-1$. 

Thus, when $n>1$, the components of $L_{B,n}$ are the unknot and $K_{2n+2}$, and the components of $L_G$ are $K_{2n}$ and $K_{2n+2}$. In order to show $L_{B,n}$ and $L_{G,n}$ are not concordant to each other, it suffices to show that for $n>1$ at least one of the knots $K_{2n}$ and $K_{2n+2}$ is not slice. By \cite[Section 5]{casson1978slice}, $K_n$ can only be slice when $n=2$. The case when $n<-1$ is similar. 
\end{proof}

It is not clear for which $n$, if any, $L_{B,n}$ and $L_{G,n}$ have diffeomorphic traces, though all $L_{B,n}$ have diffeomorphic traces to each other by Proposition~\ref{prop:twisttracediffeo}. 
Moreover, $L_{B,n}$ and $L_{G,n}$ are slice in $\C\P^2$, since $L_{B,n}$ can be unknotted by changing a positive crossing to a negative crossing and $L_{G,n}$ can be unknotted by performing a (right handed) generalized crossing change \cite{cochrantweedy}. 
\end{ex}




\begin{ex}\label{ex:whBRroygbiv} Consider the ROYGBIV link $T$ in Figure~\ref{fig:brROYGBIV}, where $R \cup B \cup G$ is the same as in Example~\ref{ex:ROYGBIVwhiteheadlink}. Here $S$ is the Whitehead double of a $2$-component unlink.
The link $L_B$ is the untwisted Whitehead double of the Borromean rings $Wh^+(BR)$. A somewhat arduous sequence of isotopies and handle slides yields the $\mathbf 0$-friend $L_G$ in Figure~\ref{fig:whbr0friend}.

\begin{figure}[b]
    \centering
       \labellist
\small\hair 2pt
\pinlabel { $0$} at 0 250
\pinlabel { $0$} at 400 530
\pinlabel {{\color{blue} $0$}} at 600 580
\pinlabel {{\color{red}$-1$}} at 550 450
\pinlabel {{\color{green}$0$}} at 540 165
\endlabellist
    \centering
        \includegraphics[width=.5\linewidth]{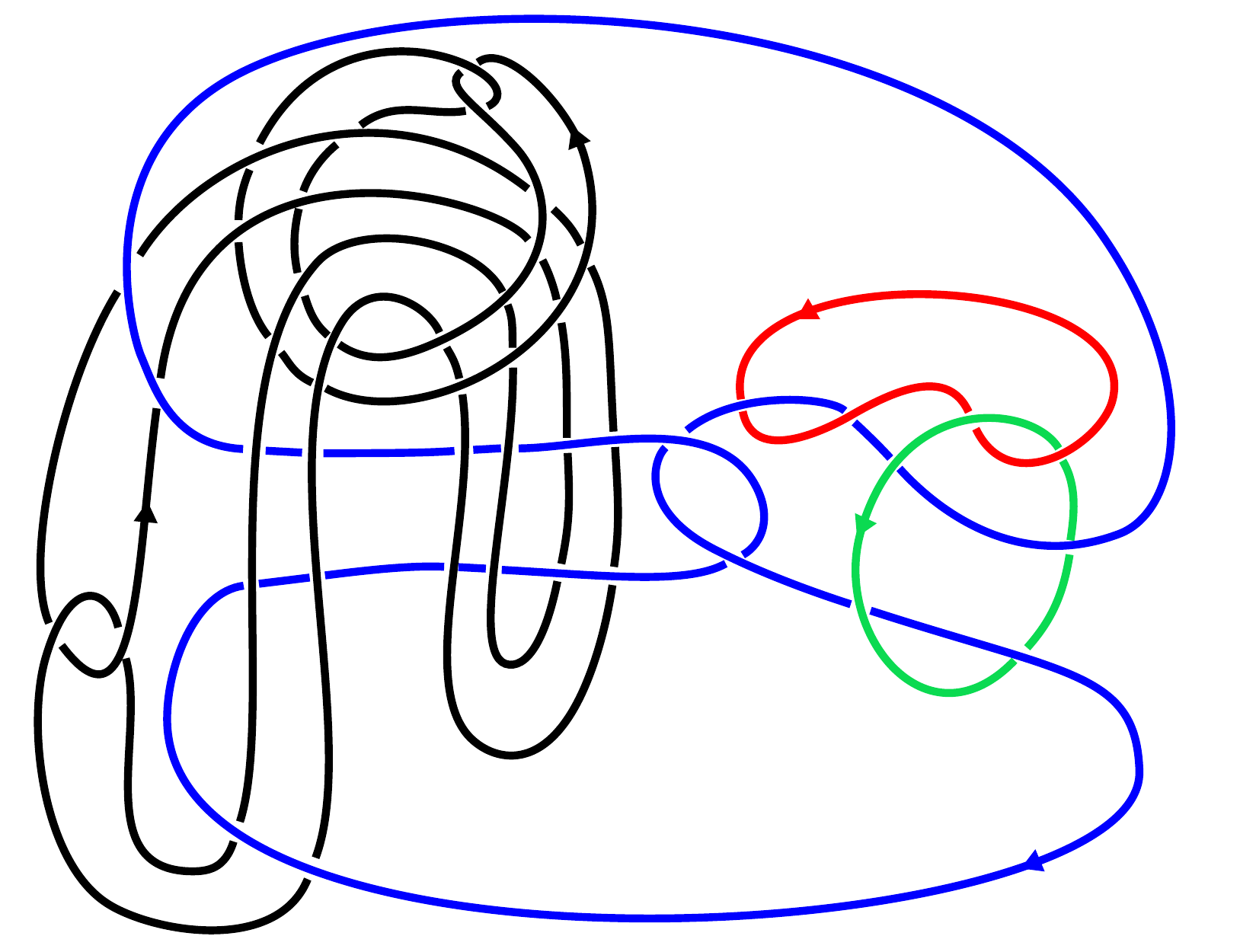}
                \caption{A ROYGBIV link where $L_B$ is the (untwisted) Whitehead double of the Borromean rings.}
                \label{fig:brROYGBIV}
\end{figure}

\begin{figure}[b]
    \centering
    \centering
        \includegraphics[width=.8\linewidth]{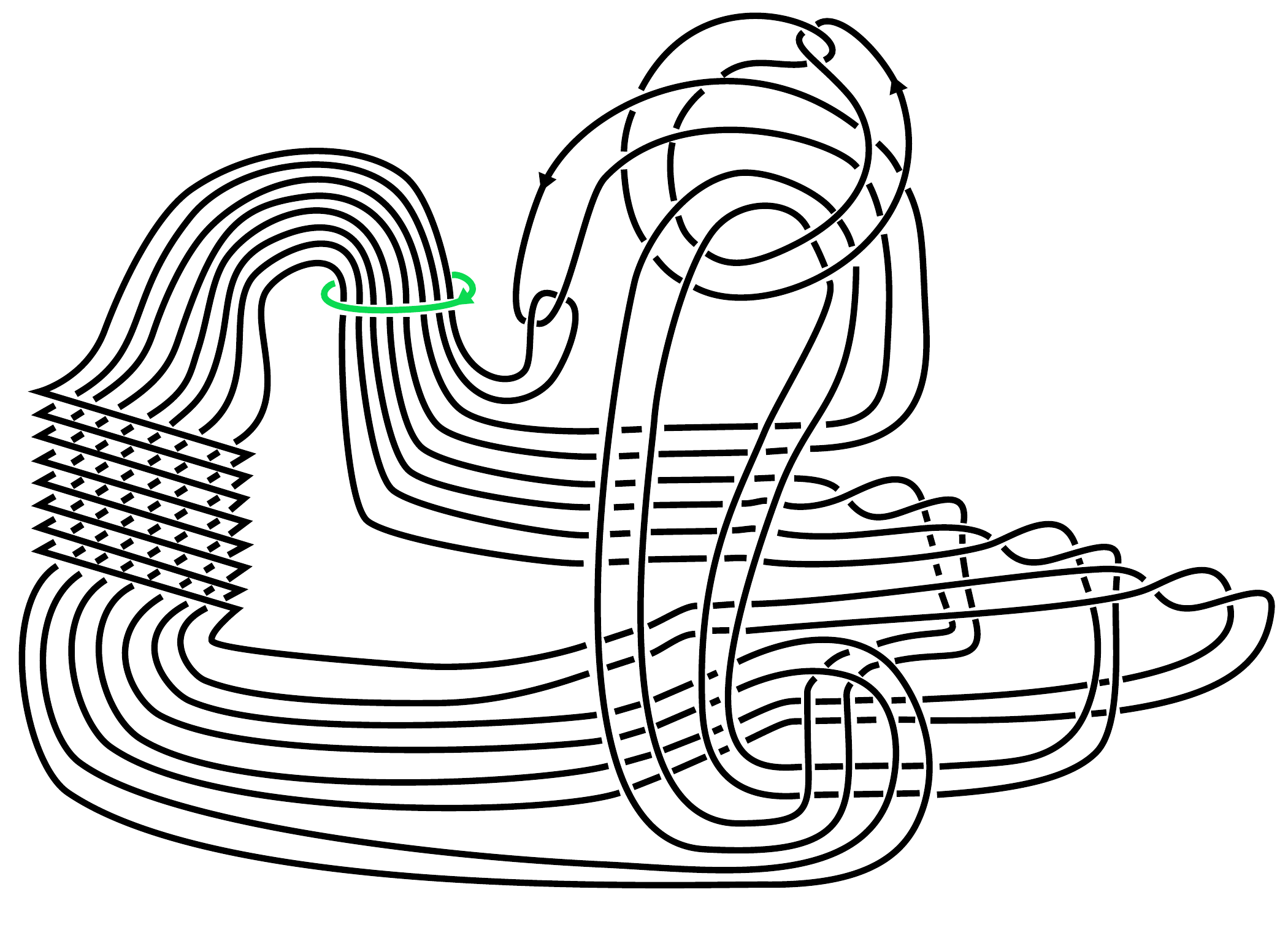}
                \caption{A $\mathbf{0}$-friend of the Whitehead double of the Borromean Rings.}
                \label{fig:whbr0friend}
\end{figure}

Observe that $L_G$ is not Brunnian, but each component is an unknot and every two component sublink is an unlink except for the image of $S$ (verified by KLO).
Unlike in $L_B=Wh^{+}(BR)$, the image of $S$ in $L_G$ is the Whitehead double of a non-trivial link with linking number $0$ (so the image of $S$ is non-trivial), and by \cite{freedmanwhitehead3} it is topologically slice. 


As pointed out in Section~\ref{sec:intro}, $Wh^+(BR)$ is topologically slice if and only if $L_G$ is topologically slice. Since $L_G$ is a boundary link, all of whose sublinks are topologically slice, it is not clear how to determine the slice status of $L_G$ or if it is easier determine than for $Wh^+(BR)$. 

\end{ex}


After studying many examples (most of which do not appear in this paper), we conjecture the following. 

\begin{conj}
For any $\mathbf{0}$-friends $L$ and $L'$, $L$ is a boundary link if and only if $L'$ is. 
\end{conj}

\bibliography{zerosurg.bib}

@article{cavallostipsicz,
  title={Traces of links and simply connected 4-manifolds},
  author={Cavallo, Alberto and Stipsicz, Andr{\'a}s I},
  journal={Bulletin of the London Mathematical Society},
  volume={55},
  number={1},
  pages={321--337},
  year={2023},
  publisher={Wiley Online Library}
}

@article {ChaPowell,
    AUTHOR = {Cha, Jae Choon and Powell, Mark},
     TITLE = {Nonconcordant links with homology cobordant zero-framed
              surgery manifolds},
   JOURNAL = {Pacific J. Math.},
  FJOURNAL = {Pacific Journal of Mathematics},
    VOLUME = {272},
      YEAR = {2014},
    NUMBER = {1},
     PAGES = {1--33},
      ISSN = {0030-8730,1945-5844},
   MRCLASS = {57M25 (57N70)},
  MRNUMBER = {3270170},
MRREVIEWER = {Ana\ G.\ Lecuona},
       DOI = {10.2140/pjm.2014.272.1},
       URL = {https://doi-org.ezproxy.lib.utexas.edu/10.2140/pjm.2014.272.1},
}

@article {Cochran85,
    AUTHOR = {Cochran, Tim D.},
     TITLE = {Geometric invariants of link cobordism},
   JOURNAL = {Comment. Math. Helv.},
  FJOURNAL = {Commentarii Mathematici Helvetici},
    VOLUME = {60},
      YEAR = {1985},
    NUMBER = {2},
     PAGES = {291--311},
      ISSN = {0010-2571,1420-8946},
   MRCLASS = {57Q45},
  MRNUMBER = {800009},
MRREVIEWER = {Michel\ Boileau},
       DOI = {10.1007/BF02567416},
       URL = {https://doi-org.ezproxy.lib.utexas.edu/10.1007/BF02567416},
}

@article {CFHH,
    AUTHOR = {Cochran, Tim D. and Franklin, Bridget D. and Hedden, Matthew
              and Horn, Peter D.},
     TITLE = {Knot concordance and homology cobordism},
   JOURNAL = {Proc. Amer. Math. Soc.},
  FJOURNAL = {Proceedings of the American Mathematical Society},
    VOLUME = {141},
      YEAR = {2013},
    NUMBER = {6},
     PAGES = {2193--2208},
      ISSN = {0002-9939,1088-6826},
   MRCLASS = {57M25 (57N70)},
  MRNUMBER = {3034445},
MRREVIEWER = {Mark\ A. C. Powell},
       DOI = {10.1090/S0002-9939-2013-11471-1},
       URL = {https://doi-org.ezproxy.lib.utexas.edu/10.1090/S0002-9939-2013-11471-1},
}

@article {CochranOrr,
    AUTHOR = {Cochran, Tim D. and Orr, Kent E.},
     TITLE = {Not all links are concordant to boundary links},
   JOURNAL = {Ann. of Math. (2)},
  FJOURNAL = {Annals of Mathematics. Second Series},
    VOLUME = {138},
      YEAR = {1993},
    NUMBER = {3},
     PAGES = {519--554},
      ISSN = {0003-486X,1939-8980},
   MRCLASS = {57Q45 (57M25)},
  MRNUMBER = {1247992},
MRREVIEWER = {J.\ P.\ Levine},
       DOI = {10.2307/2946555},
       URL = {https://doi-org.ezproxy.lib.utexas.edu/10.2307/2946555},
}

@article {FoxMilnor,
    AUTHOR = {Fox, Ralph H. and Milnor, John W.},
     TITLE = {Singularities of {$2$}-spheres in {$4$}-space and cobordism of
              knots},
   JOURNAL = {Osaka Math. J.},
  FJOURNAL = {Osaka Mathematical Journal},
    VOLUME = {3},
      YEAR = {1966},
     PAGES = {257--267},
      ISSN = {0388-0699},
   MRCLASS = {55.20 (57.00)},
  MRNUMBER = {211392},
MRREVIEWER = {C.\ H.\ Giffen},
       URL = {http://projecteuclid.org/euclid.ojm/1200691730},
}

@incollection {FreedmanABslice,
    AUTHOR = {Freedman, Michael H.},
     TITLE = {A geometric reformulation of {$4$}-dimensional surgery},
      NOTE = {Special volume in honor of R. H. Bing (1914--1986)},
   JOURNAL = {Topology Appl.},
  FJOURNAL = {Topology and its Applications},
    VOLUME = {24},
      YEAR = {1986},
    NUMBER = {1-3},
     PAGES = {133--141},
      ISSN = {0166-8641,1879-3207},
   MRCLASS = {57N13 (57N70 57S25)},
  MRNUMBER = {872483},
MRREVIEWER = {Frank\ Quinn},
       DOI = {10.1016/0166-8641(86)90054-4},
       URL = {https://doi-org.ezproxy.lib.utexas.edu/10.1016/0166-8641(86)90054-4},
}

@incollection {FreedmanABslice2,
    AUTHOR = {Freedman, Michael H.},
     TITLE = {Are the {B}orromean rings {$A$}-{$B$}-slice?},
      NOTE = {Special volume in honor of R. H. Bing (1914--1986)},
   JOURNAL = {Topology Appl.},
  FJOURNAL = {Topology and its Applications},
    VOLUME = {24},
      YEAR = {1986},
    NUMBER = {1-3},
     PAGES = {143--145},
      ISSN = {0166-8641,1879-3207},
   MRCLASS = {57N13 (57M25 57R65)},
  MRNUMBER = {872484},
MRREVIEWER = {Frank\ Quinn},
       DOI = {10.1016/0166-8641(86)90055-6},
       URL = {https://doi-org.ezproxy.lib.utexas.edu/10.1016/0166-8641(86)90055-6},
}

@article {FreedmanLin,
    AUTHOR = {Freedman, Michael H. and Lin, Xiao-Song},
     TITLE = {On the {$(A,B)$}-slice problem},
   JOURNAL = {Topology},
  FJOURNAL = {Topology. An International Journal of Mathematics},
    VOLUME = {28},
      YEAR = {1989},
    NUMBER = {1},
     PAGES = {91--110},
      ISSN = {0040-9383},
   MRCLASS = {57M25 (57N13)},
  MRNUMBER = {991101},
MRREVIEWER = {Bruno\ P.\ Zimmermann},
       DOI = {10.1016/0040-9383(89)90034-7},
       URL = {https://doi-org.ezproxy.lib.utexas.edu/10.1016/0040-9383(89)90034-7},
}

@article{gabai,
  title={Foliations and the topology of 3-manifolds. II},
  author={Gabai, David},
  journal={Journal of Differential Geometry},
  volume={26},
  number={3},
  pages={461--478},
  year={1987},
  publisher={Lehigh University}
}

@article{GST,
  title={Fibered knots and potential counterexamples to the property 2{R} and slice-ribbon conjectures},
  author={Gompf, Robert E and Scharlemann, Martin and Thompson, Abigail},
  journal={Geometry \& Topology},
  volume={14},
  number={4},
  pages={2305--2347},
  year={2010},
  publisher={Mathematical Sciences Publishers}
}

@book{gompfstipsicz,
  title={4-manifolds and {K}irby calculus},
  author={Gompf, Robert E and Stipsicz, Andr{\'a}s I},
  volume={20},
  year={2023},
  publisher={American Mathematical Society}
}

@article {Ince,
    AUTHOR = {Ince, Kenan},
     TITLE = {The untwisting number of a knot},
   JOURNAL = {Pacific J. Math.},
  FJOURNAL = {Pacific Journal of Mathematics},
    VOLUME = {283},
      YEAR = {2016},
    NUMBER = {1},
     PAGES = {139--156},
      ISSN = {0030-8730,1945-5844},
   MRCLASS = {57M25 (57M27)},
  MRNUMBER = {3513844},
MRREVIEWER = {Jonathan\ A.\ Hillman},
       DOI = {10.2140/pjm.2016.283.139},
       URL = {https://doi-org.proxy1.library.virginia.edu/10.2140/pjm.2016.283.139},
}

@book {K3,
     TITLE = {K3---a new problem list in low-dimensional topology},
    SERIES = {Mathematical Surveys and Monographs},
    VOLUME = {295},
    EDITOR = {Baykur, R. \.Inan{\c c} and Kirby, Robion C. and Ruberman,
              Daniel},
 PUBLISHER = {American Mathematical Society, Providence, RI},
      YEAR = {2026},
     PAGES = {xi+430},
      ISBN = {978-1-4704-8433-0},
   MRCLASS = {57-02 (57Kxx 57Mxx)},
  MRNUMBER = {5077826},
       DOI = {10.1090/surv/295},
       URL = {https://doi.org/10.1090/surv/295},
}

@article{kaplan,
  title={Constructing framed 4-manifolds with given almost framed boundaries},
  author={Kaplan, Steve J},
  journal={Transactions of the American Mathematical Society},
  volume={254},
  pages={237--263},
  year={1979}
}

@incollection {KOPR,
    AUTHOR = {Kim, Min Hoon and Orson, Patrick and Park, JungHwan and Ray,
              Arunima},
     TITLE = {Good groups},
 BOOKTITLE = {The disc embedding theorem},
     PAGES = {273--282},
 PUBLISHER = {Oxford Univ. Press, Oxford},
      YEAR = {2021},
      ISBN = {978-0-19-884131-9},
   MRCLASS = {57M05},
  MRNUMBER = {4519517},
       DOI = {10.1093/oso/9780198841319.003.0019},
       URL = {https://doi-org.ezproxy.lib.utexas.edu/10.1093/oso/9780198841319.003.0019},
}

@incollection {Levine,
    AUTHOR = {Levine, J. P.},
     TITLE = {The {$\overline\mu$}-invariants of based links},
 BOOKTITLE = {Differential topology ({S}iegen, 1987)},
    SERIES = {Lecture Notes in Math.},
    VOLUME = {1350},
     PAGES = {87--103},
 PUBLISHER = {Springer, Berlin},
      YEAR = {1988},
      ISBN = {3-540-50369-2},
   MRCLASS = {57M25},
  MRNUMBER = {979334},
MRREVIEWER = {Lorenzo\ Traldi},
       DOI = {10.1007/BFb0081469},
       URL = {https://doi-org.ezproxy.lib.utexas.edu/10.1007/BFb0081469},
}

@article{lickorish,
  title={A representation of orientable combinatorial 3-manifolds},
  author={Lickorish, WB Raymond},
  journal={Annals of Mathematics},
  pages={531--540},
  year={1962},
  publisher={JSTOR}
}

@article {Livingston02,
    AUTHOR = {Livingston, Charles},
     TITLE = {The slicing number of a knot},
   JOURNAL = {Algebr. Geom. Topol.},
  FJOURNAL = {Algebraic \& Geometric Topology},
    VOLUME = {2},
      YEAR = {2002},
     PAGES = {1051--1060},
      ISSN = {1472-2747,1472-2739},
   MRCLASS = {57M25 (57N70)},
  MRNUMBER = {1936979},
MRREVIEWER = {Laurence\ R.\ Taylor},
       DOI = {10.2140/agt.2002.2.1051},
       URL = {https://doi-org.proxy1.library.virginia.edu/10.2140/agt.2002.2.1051},
}

@article{manopicci,
  title={From zero surgeries to candidates for exotic definite 4-manifolds},
  author={Manolescu, Ciprian and Piccirillo, Lisa},
  journal={Journal of the London Mathematical Society},
  volume={108},
  number={5},
  pages={2001--2036},
  year={2023},
  publisher={Wiley Online Library}
}

@article{millerpicci,
  title={Knot traces and concordance},
  author={Miller, Allison N and Piccirillo, Lisa},
  journal={Journal of Topology},
  volume={11},
  number={1},
  pages={201--220},
  year={2018},
  publisher={Wiley Online Library}
}

@article {Milnor54,
    AUTHOR = {Milnor, John},
     TITLE = {Link groups},
   JOURNAL = {Ann. of Math. (2)},
  FJOURNAL = {Annals of Mathematics. Second Series},
    VOLUME = {59},
      YEAR = {1954},
     PAGES = {177--195},
      ISSN = {0003-486X},
   MRCLASS = {55.0X},
  MRNUMBER = {71020},
MRREVIEWER = {R.\ H.\ Fox},
       DOI = {10.2307/1969685},
       URL = {https://doi-org.ezproxy.lib.utexas.edu/10.2307/1969685},
}

@incollection {Milnor57,
    AUTHOR = {Milnor, John},
     TITLE = {Isotopy of links},
 BOOKTITLE = {Algebraic geometry and topology. {A} symposium in honor of
              {S}. {L}efschetz},
     PAGES = {280--306},
 PUBLISHER = {Princeton Univ. Press, Princeton, NJ},
      YEAR = {1957},
   MRCLASS = {55.0X},
  MRNUMBER = {92150},
MRREVIEWER = {W.\ S.\ Massey},
}

@article{wallace,
  title={Modifications and cobounding manifolds},
  author={Wallace, Andrew H},
  journal={Canadian Journal of Mathematics},
  volume={12},
  pages={503--528},
  year={1960},
  publisher={Cambridge University Press}
}

@article{nakamura,
  title={Trace embeddings from zero surgery homeomorphisms},
  author={Nakamura, Kai},
  journal={Journal of Topology},
  volume={16},
  number={4},
  pages={1641--1664},
  year={2023},
  publisher={Wiley Online Library}
}

@article{qin,
  title={An {RBG} construction of integral surgery homeomorphisms},
  author={Qin, Qianhe},
  journal={Algebraic \& Geometric Topology},
  volume={25},
  number={6},
  pages={3755--3774},
  year={2025},
  publisher={Mathematical Sciences Publishers}
}

@article{dunfieldgongII,
  title={Ribbon concordances and slice obstructions: experiments and examples},
  author={Dunfield, Nathan M and Gong, Sherry},
  journal={arXiv preprint arXiv:2512.21825},
  year={2025}
}

@article{abe,
  title={Complexity of equal 0-surgeries},
  author={Abe, Tetsuya and Kegel, Marc and Weiss, Nicolas},
  journal={arXiv preprint arXiv:2401.06015},
  year={2024}
}

@inproceedings{mansurvey,
  title={From knots to four-manifolds},
  author={Manolescu, Ciprian},
  booktitle={International Congress of Mathematicians 2026},
  pages={154--179},
  year={2026},
  organization={SIAM}
}

@article{freedman_manandmachine,
  title={Man and machine thinking about the smooth 4-dimensional {P}oincar{\'e} conjecture},
  author={Freedman, Michael H and Gompf, Robert E and Morrison, Scott and Walker, Kevin},
  journal={Quantum Topology},
  volume={1},
  number={2},
  pages={171--208},
  year={2010}
}

@article{yasui,
  title={Corks, exotic 4-manifolds and knot concordance},
  author={Yasui, Kouichi},
  journal={Journal of Differential Geometry},
  volume={132},
  number={3},
  pages={547--576},
  year={2026},
  publisher={Lehigh University}
}

@article{cochranmelvin,
  title={The {M}ilnor degree of a 3-manifold},
  author={Cochran, Tim and Melvin, Paul},
  journal={Journal of Topology},
  volume={3},
  number={2},
  pages={405--423},
  year={2010},
  publisher={Wiley Online Library}
}

@article{chaorr,
  title={Transfinite {M}ilnor invariants for 3-manifolds},
  author={Cha, Jae Choon and Orr, Kent E},
  journal={Journal of the European Mathematical Society},
  volume={26},
  number={8},
  pages={2971--3046},
  year={2023}
}

@phdthesis{seger,
  title={Lower order solvability, {S}eifert forms, and {B}lanchfield forms of links},
  author={Seger, Sarah},
  year={2019},
  school={Rice University}
}

@article{freedman_PC,
  title={The topology of four-dimensional manifolds},
  author={Freedman, Michael Hartley},
  journal={Journal of Differential Geometry},
  volume={17},
  number={3},
  pages={357--453},
  year={1982},
  publisher={Lehigh University}
}

@article{kirbymelvin,
  title={Slice knots and property {R}},
  author={Kirby, Robion and Melvin, Paul},
  journal={Inventiones mathematicae},
  volume={45},
  number={1},
  pages={57--59},
  year={1978}
}

@article{haydenpicci,
  title={The trace embedding lemma and spinelessness},
  author={Hayden, Kyle and Piccirillo, Lisa},
  journal={Journal of Differential Geometry},
  volume={131},
  number={1},
  pages={133--163},
  year={2025},
  publisher={Lehigh University}
}

@article{piccirillo_conwayknot,
  title={The {C}onway knot is not slice},
  author={Piccirillo, Lisa},
  journal={Annals of Mathematics},
  volume={191},
  number={2},
  pages={581--591},
  year={2020},
  publisher={Department of Mathematics, Princeton University Princeton, New Jersey, USA}
}

@article{krushkalABslice,
  title={A counterexample to the strong version of {F}reedman's conjecture},
  author={Krushkal, Vyacheslav S},
  journal={Annals of mathematics},
  pages={675--693},
  year={2008},
  publisher={JSTOR}
}

@article{levine2012slicing,
  title={Slicing mixed {B}ing--{W}hitehead doubles},
  author={Levine, Adam Simon},
  journal={Journal of Topology},
  volume={5},
  number={3},
  pages={713--726},
  year={2012},
  publisher={Oxford University Press}
}

@article{oliveira2026dunfield,
  title={A {D}unfield--{G}ong 4-Sphere is Standard},
  author={Oliveira-Smith, Trevor},
  journal={arXiv preprint arXiv:2603.23717},
  year={2026}
}

@article{fox1962some,
  title={Some problems in knot theory},
  author={Fox, Ralph H},
  journal={Topology of 3-manifolds and related topics},
  year={1962},
  publisher={Prentice-Hall}
}

@article{lidman2026homological,
  title={A homological generalized Property {R} conjecture is false},
  author={Lidman, Tye and Oliveira-Smith, Trevor and Zupan, Alexander},
  journal={arXiv preprint arXiv:2603.05664},
  year={2026}
}

@article{kegel2026search,
  title={The search for exotic knot traces},
  author={Kegel, Marc and Spreer, Jonathan},
  journal={arXiv preprint arXiv:2603.22438},
  year={2026}
}

@article{chakimpowell,
  title={A family of freely slice good boundary links},
  author={Cha, Jae Choon and Kim, Min Hoon and Powell, Mark},
  journal={Mathematische Annalen},
  volume={376},
  number={3},
  pages={1009--1030},
  year={2020},
  publisher={Springer}
}

@article{freedmanwhitehead3,
  title={Whitehead3 is a “slice” link},
  author={Freedman, Michael H},
  journal={Inventiones mathematicae},
  volume={94},
  number={1},
  pages={175--182},
  year={1988},
  publisher={Springer-Verlag Berlin/Heidelberg}
}

@article{freedman1985newlinkslice,
  title={A new technique for the link slice problem},
  author={Freedman, Michael H},
  journal={Inventiones mathematicae},
  volume={80},
  number={3},
  pages={453--465},
  year={1985},
  publisher={Springer}
}

@article{baldwinsivek,
  title={L-spaces and knot traces},
  author={Baldwin, John A and Sivek, Steven},
  journal={arXiv preprint arXiv:2501.00914},
  year={2025}
}

@article{baldwinsivek0surg,
  title={Zero-surgery characterizes infinitely many knots},
    author={Baldwin, John A and Sivek, Steven},
  journal={Mathematical Research Letters},
  volume={31},
  number={6},
  pages={1639--1653},
  year={2024},
  publisher={International Press}
}

@inproceedings{abe2013annulus,
  title={Annulus twist and diffeomorphic 4-manifolds},
  author={Abe, Tetsuya and Jong, In Dae and Omae, Yuka and Takeuchi, Masanori},
  booktitle={Mathematical Proceedings of the Cambridge Philosophical Society},
  volume={155},
  number={2},
  pages={219--235},
  year={2013},
  organization={Cambridge University Press}
}

@article{abetange,
  title={A construction of slice knots via annulus twists},
  author={Abe, Tetsuya and Tange, Motoo},
  journal={Michigan Mathematical Journal},
  volume={65},
  number={3},
  pages={573--597},
  year={2016},
  publisher={University of Michigan, Department of Mathematics}
}

@article{donatone2026conwayinfinite,
  title={The {C}onway knot has infinite concordance order},
  author={Donatone, Chiara and Kegel, Marc and Lewark, Lukas and Tru{\"o}l, Paula},
  journal={arXiv preprint arXiv:2606.30422},
  year={2026}
}

@article{haydenpicciwake,
  title={Dehn surgery functions are never injective},
  author={Hayden, Kyle and Piccirillo, Lisa and Wakelin, Laura},
  journal={arXiv preprint arXiv:2508.13369},
  year={2025}
}

@book{milnorhcobord,
  title={Lectures on the h-cobordism theorem},
  author={John Milnor},
  year={1965},
    pages={116},
  publisher={Princeton University Press, Princeton, NJ}
}

@article{whitehead1937doubled,
  title={On doubled knots},
  author={Whitehead, JHC},
  journal={Journal of the London Mathematical Society},
  volume={1},
  number={1},
  pages={63--71},
  year={1937},
  publisher={Oxford University Press}
}

@article{cochranorrteichner,
  title={Knot concordance, {W}hitney towers and L2-signatures},
  author={Cochran, Tim D and Orr, Kent E and Teichner, Peter},
  journal={Annals of Mathematics},
  pages={433--519},
  year={2003},
  publisher={JSTOR}
}

@article{cochranharveyhorn,
  title={Filtering smooth concordance classes of topologically slice knots},
  author={Cochran, Tim D and Harvey, Shelly and Horn, Peter},
  journal={Geometry \& Topology},
  volume={17},
  number={4},
  pages={2103--2162},
  year={2013},
  publisher={Mathematical Sciences Publishers}
}

@article{akbulut_cappellshaneson,
  title={Cappell-{S}haneson homotopy spheres are standard},
  author={Akbulut, Selman},
  journal={Annals of mathematics},
  volume={171},
  number={3},
  pages={2171--2175},
  year={2010},
  publisher={Department of Mathematics, Princeton University Princeton, New Jersey, USA}
}

@incollection{gordon_linksandtheircomplements,
	address = {Providence, Rhode Island},
	title = {Links and their complements},
	volume = {314},
	isbn = {978-0-8218-2820-5 978-0-8218-5650-5 978-0-8218-7904-7},
	url = {https://www.ams.org/conm/314/5423/},
	doi = {10.1090/conm/314/05423},
	language = {en},
	urldate = {2026-08-06},
	booktitle = {Contemporary {Mathematics}},
	publisher = {American Mathematical Society},
	author = {Gordon, C. McA.},
	editor = {Berrick, A. J. and Leung, Man Chun and Xu, Xingwang},
	year = {2002},
	pages = {71--82},

}

@article{meilhanyasuhara,
  title={Whitehead double and {M}ilnor invariants},
  author={Meilhan, Jean-Baptiste and Yasuhara, Akira},
   journal={Osaka Journal of Mathematics},
  volume={48},
  number={2},
  pages={371-381},
  year={2011},
  publisher={The University of Osaka and Osaka Metropolitan University}
}

@article{cimasoni,
  title={Slicing {B}ing doubles},
  author={Cimasoni, David},
  journal={Algebraic \& Geometric Topology},
  volume={6},
  number={5},
  pages={2395--2415},
  year={2006},
  publisher={Mathematical Sciences Publishers}
}

@book{cochran1990derivatives,
  title={Derivatives of links: {M}ilnor's concordance invariants and Massey's products},
  author={Cochran, Tim D},
  volume={84},
  year={1990},
  publisher={American Mathematical Society Providence, RI}
}

@book{magnuskarrasssolitar,
  title={Combinatorial group theory: {P}resentations of groups in terms of generators and relations},
  author={Magnus, Wilhelm and Karrass, Abraham and Solitar, Donald},
  year={2004},
  publisher={Courier Corporation}
}

@unpublished{openaimathpreprint2026,
  author       = {{OpenAI}},
  title        = {A boundary-only obstruction to four-dimensional disk embedding},
  note         = {OpenAI Math
Release preprint},
  year         = {2026},
  url          = {https://github.com/openai/math/tree/main/preprints/A-boundary-only-obstruction-to-four-dimensional-disk-embedding-September-24-2026}
}

@misc{knotinfo,
Author = {Livingston, Charles and Moore, Allison H.},
URL = {knotinfo.org},
Month = {November},
Title = {KnotInfo: Table of Knot Invariants},
Year = {2026},
}

@article{cochranfriedlteich,
  title={New constructions of slice links},
  author={Cochran, Tim D and Friedl, Stefan and Teichner, Peter},
  journal={Commentarii Mathematici Helvetici},
  volume={84},
  number={3},
  pages={617--638},
  year={2009}
}

@article{cochrantweedy,
  title={Positive links},
  author={Cochran, Tim D and Tweedy, Eamonn},
  journal={Algebraic \& Geometric Topology},
  volume={14},
  number={4},
  pages={2259--2298},
  year={2014},
  publisher={Mathematical Sciences Publishers}
}

@article{beliakovawehrli,
  title={Categorification of the colored {J}ones polynomial and {R}asmussen invariant of links},
  author={Beliakova, Anna and Wehrli, Stephan},
  journal={Canadian Journal of Mathematics},
  volume={60},
  number={6},
  pages={1240--1266},
  year={2008},
  publisher={Cambridge University Press}
}

@article{schuetz2025efficient,
  title={Efficient calculations of $ S $-invariants for links},
  author={Schuetz, Dirk},
  journal={arXiv preprint arXiv:2508.11373},
  year={2025}
}

@article{ren2024lee,
  title={Lee filtration structure of torus links},
  author={Ren, Qiuyu},
  journal={Geometry \& Topology},
  volume={28},
  number={8},
  pages={3935--3960},
  year={2024},
  publisher={Mathematical Sciences Publishers}
}

@inproceedings{murakami,
  title={The {A}rf invariant and the {C}onway polynomial of a link},
  author={Murakami, Hitoshi},
  booktitle={Mathematics Seminar Notes},
  volume={11},
  number={2 (2)},
  pages={335--344},
  year={1983}
  }

@article{gorsky2023triple,
  title={Triple linking numbers and {H}eegaard {F}loer homology},
  author={Gorsky, Eugene and Lidman, Tye and Liu, Beibei and Moore, Allison H},
  journal={International Mathematics Research Notices},
  volume={2023},
  number={6},
  pages={4501--4554},
  year={2023},
  publisher={Oxford University Press}
}

@book{lickorishBook,
  author = {Lickorish, W. B. Raymond},
  year = {1997},
  title = {An Introduction to Knot Theory},
  publisher = {Springer New York, NY}
}

@inproceedings{casson1978slice,
  title={On slice knots in dimension three},
  author={Casson, Andrew and Gordon, Cameron},
  booktitle={Algebraic and geometric topology (Proc. Sympos. Pure Math., Stanford Univ., Stanford, Calif., 1976), Part},
  volume={2},
  pages={39--53},
  year={1978}
}

@article{bosman2022obstructions,
  title={Obstructions to shake sliceness for links},
  author={Bosman, Anthony},
  journal={Topology and its Applications},
  volume={310},
  pages={108027},
  year={2022},
  publisher={Elsevier}
}

@article{akbulut1991exotic,
  title={An exotic 4-manifold},
  author={Akbulut, Selman},
  journal={Journal of Differential Geometry},
  volume={33},
  number={2},
  pages={357--361},
  year={1991},
  publisher={Lehigh University}
}

@article{rasmussen2010khovanov,
  title={Khovanov homology and the slice genus},
  author={Rasmussen, Jacob},
  journal={Inventiones mathematicae},
  volume={182},
  number={2},
  pages={419--447},
  year={2010},
  publisher={Springer}
}

@book{hillman2002algebraic,
  title={Algebraic invariants of links},
  author={Hillman, Jonathan Arthur},
  volume={32},
  year={2002},
  publisher={World Scientific, Singapore}
}

@article{sturm1990arf,
  title={The {A}rf and {S}ato link concordance invariants},
  author={Sturm Beiss, Rachel},
  journal={Transactions of the American Mathematical Society},
  volume={322},
  number={2},
  pages={479--491},
  year={1990}
}

@article{kawauchi,
  title={On the {A}lexander polynomials of cobordant links},
  author={Kawauchi, Akio },
  journal={Osaka Journal of Mathematics},
  volume={15},
  number={2},
  pages={151-159},
  year={1978}
}
\bibliographystyle{alpha}

\clearpage
\appendix
\section{Surgery Diagrams from Example~\ref{ex:Kaplan}} \label{app:kaplanex}

\begin{figure}[ht]
    \centering
    \begin{subfigure}{0.45\textwidth} 
       \labellist
\small\hair 2pt
\pinlabel {$0$} at 140 220
\pinlabel {{\color{orange}$1$}} at 275 460
\endlabellist
    \centering
        \includegraphics[width=\linewidth]{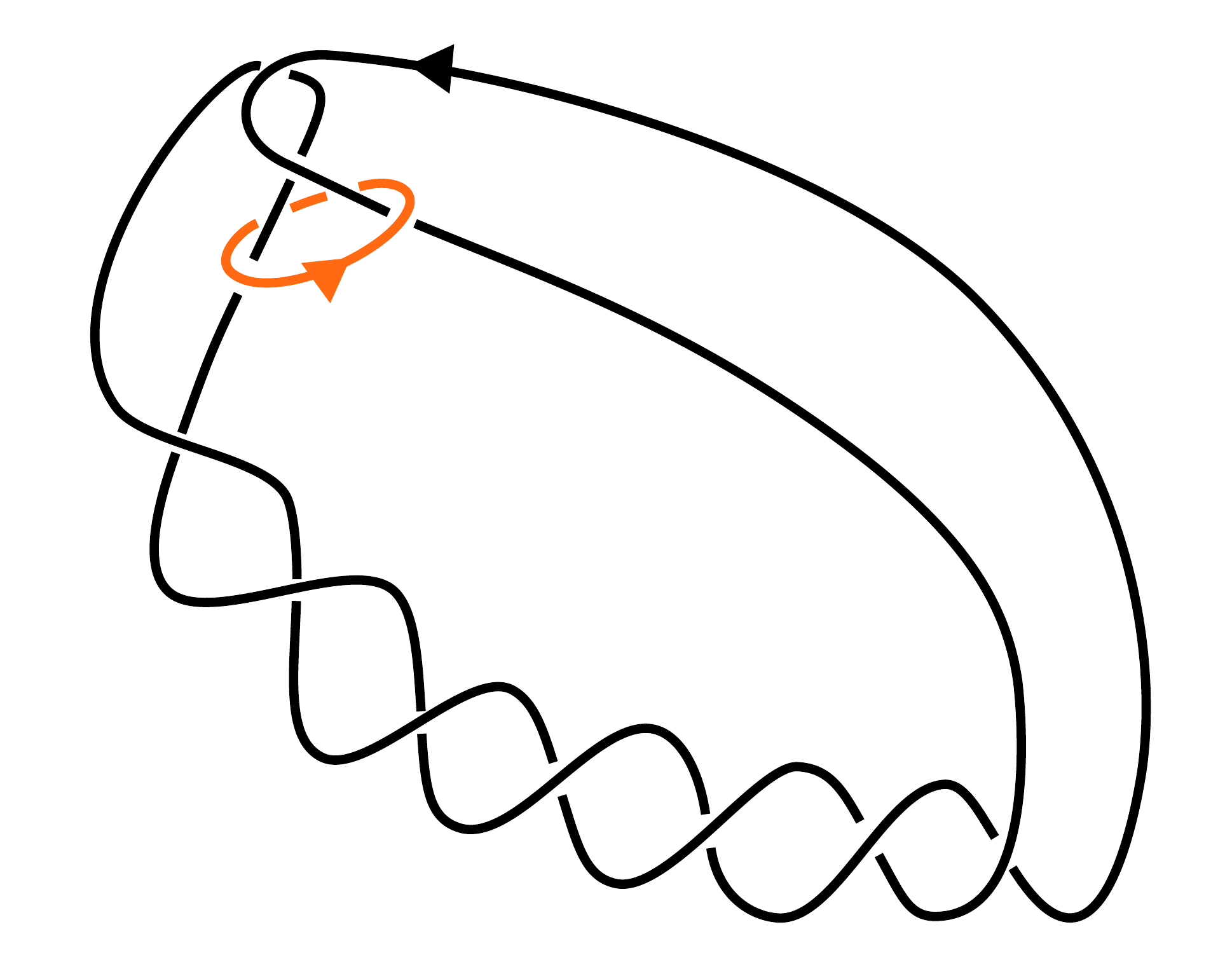}
    \end{subfigure}
    \begin{subfigure}{0.45\textwidth}
       \centering
           \labellist
\small\hair 2pt
\pinlabel {$0$} at 140 220
\pinlabel {{\color{orange}$1$}} at 450 650
\endlabellist
        \includegraphics[width=\linewidth]{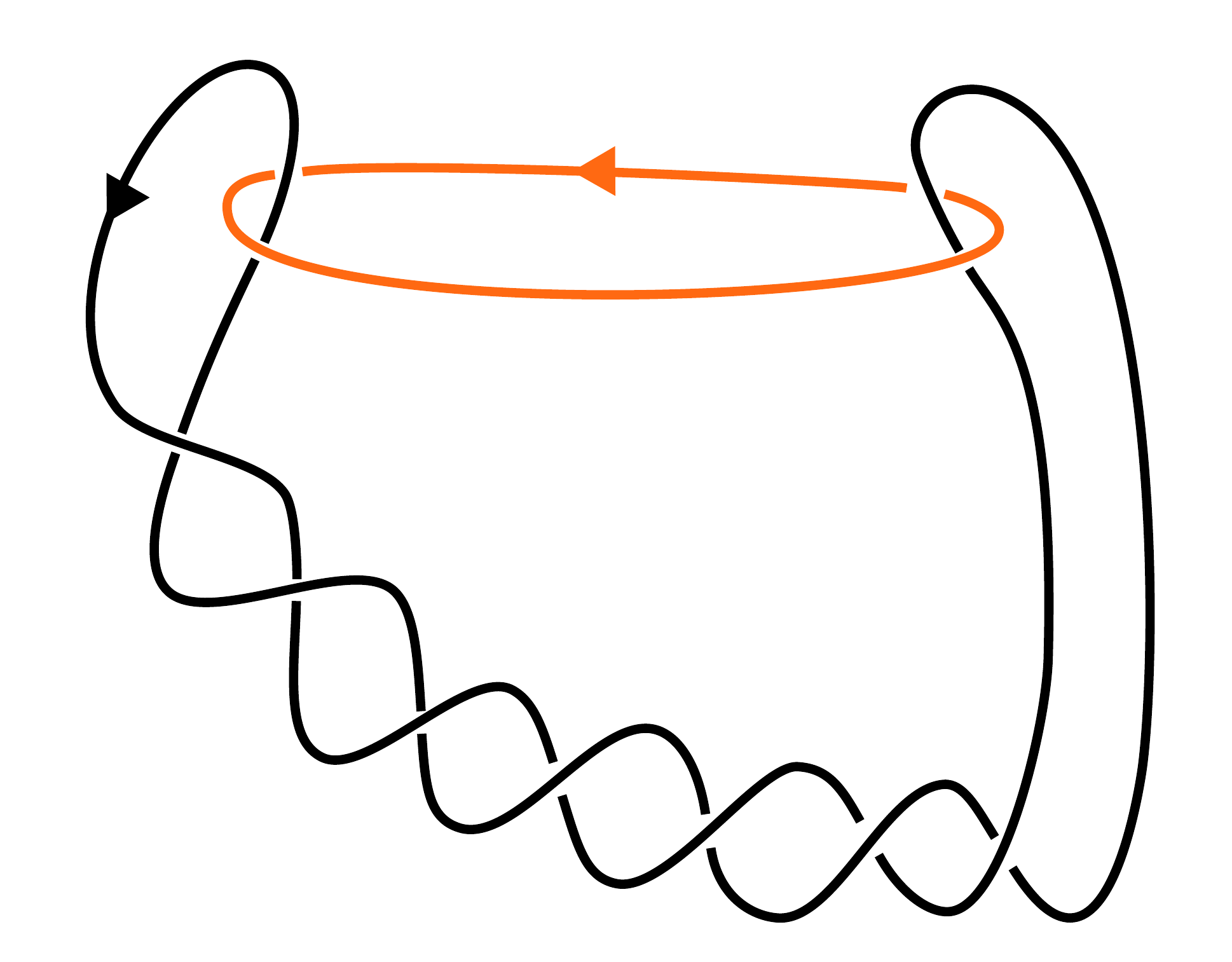}
    \end{subfigure}      
\end{figure}

\begin{figure}[ht]
    \centering
    \begin{subfigure}{0.45\textwidth} 
       \labellist
\small\hair 2pt
\pinlabel {$0$} at 140 100
\pinlabel {{\color{orange}$1$}} at 450 620
\endlabellist
    \centering
        \includegraphics[width=\linewidth]{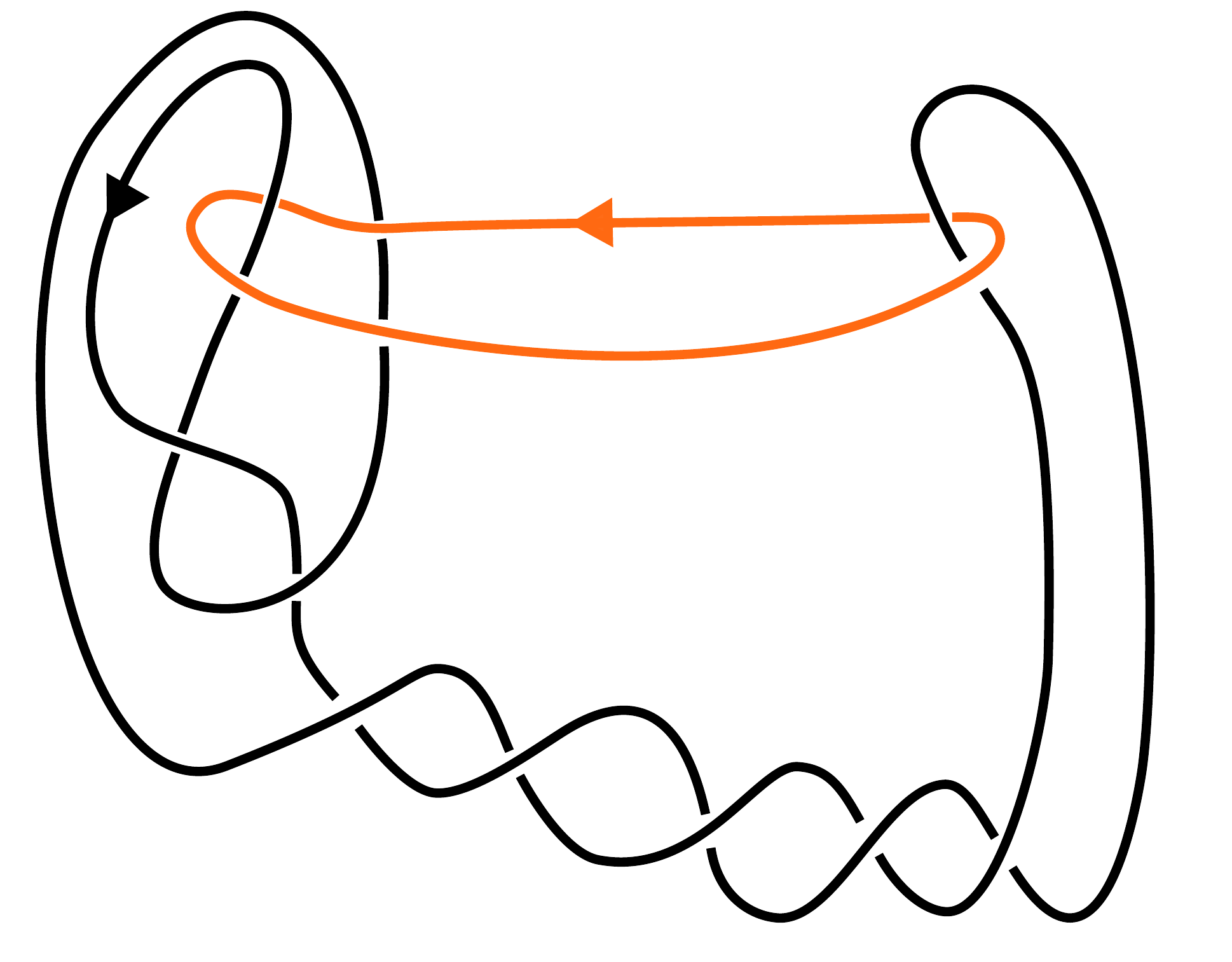}
    \end{subfigure}
    \begin{subfigure}{0.45\textwidth}
       \centering
           \labellist
\small\hair 2pt
\pinlabel {$0$} at 140 100
\pinlabel {{\color{orange}$1$}} at 450 620
\endlabellist
        \includegraphics[width=\linewidth]{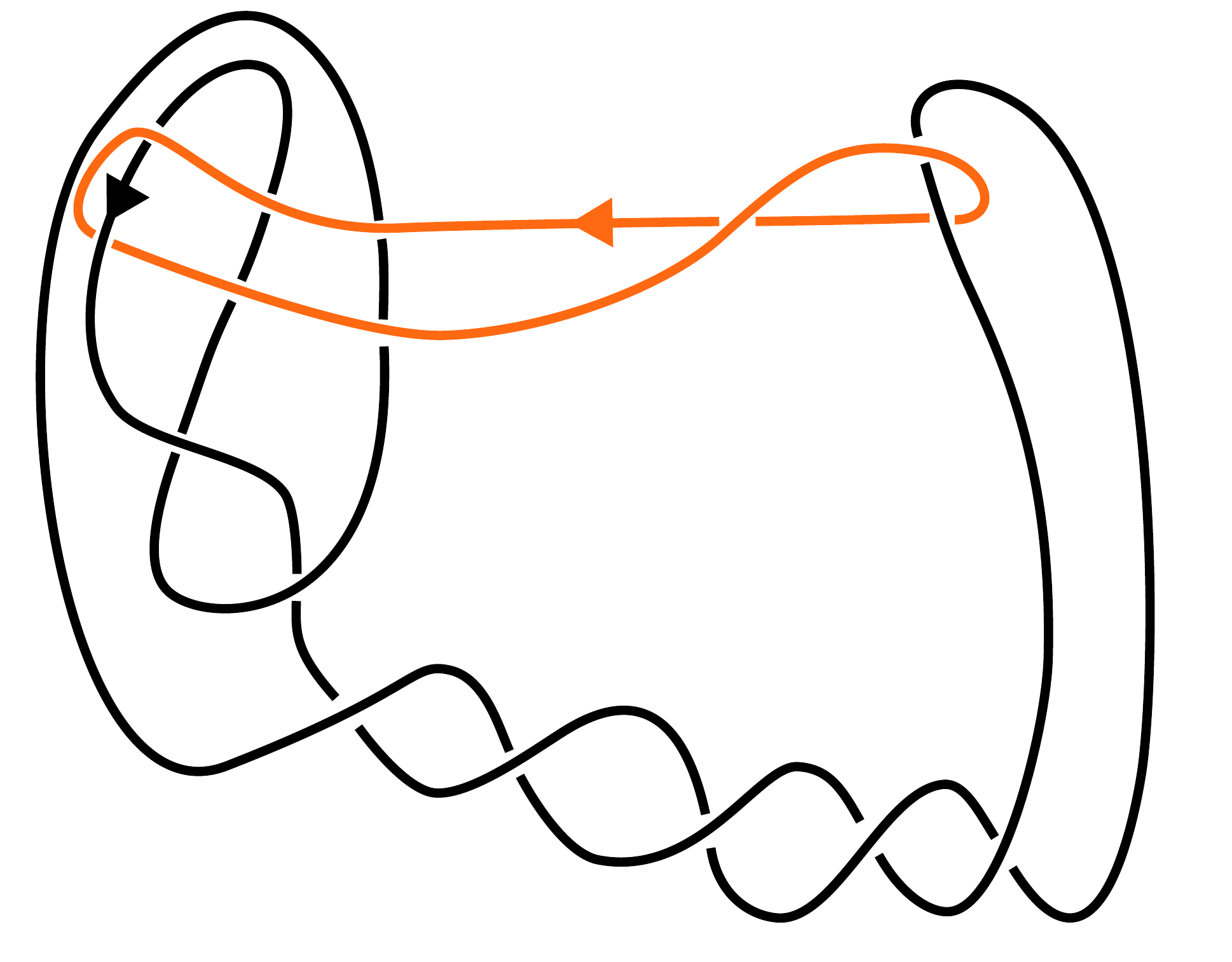}
    \end{subfigure}      
\end{figure}

\begin{figure}[ht]
    \centering
    \begin{subfigure}{0.45\textwidth} 
       \labellist
\small\hair 2pt
\pinlabel {$0$} at 140 100
\pinlabel {{\color{orange}$1$}} at 550 620
\endlabellist
    \centering
        \includegraphics[width=\linewidth]{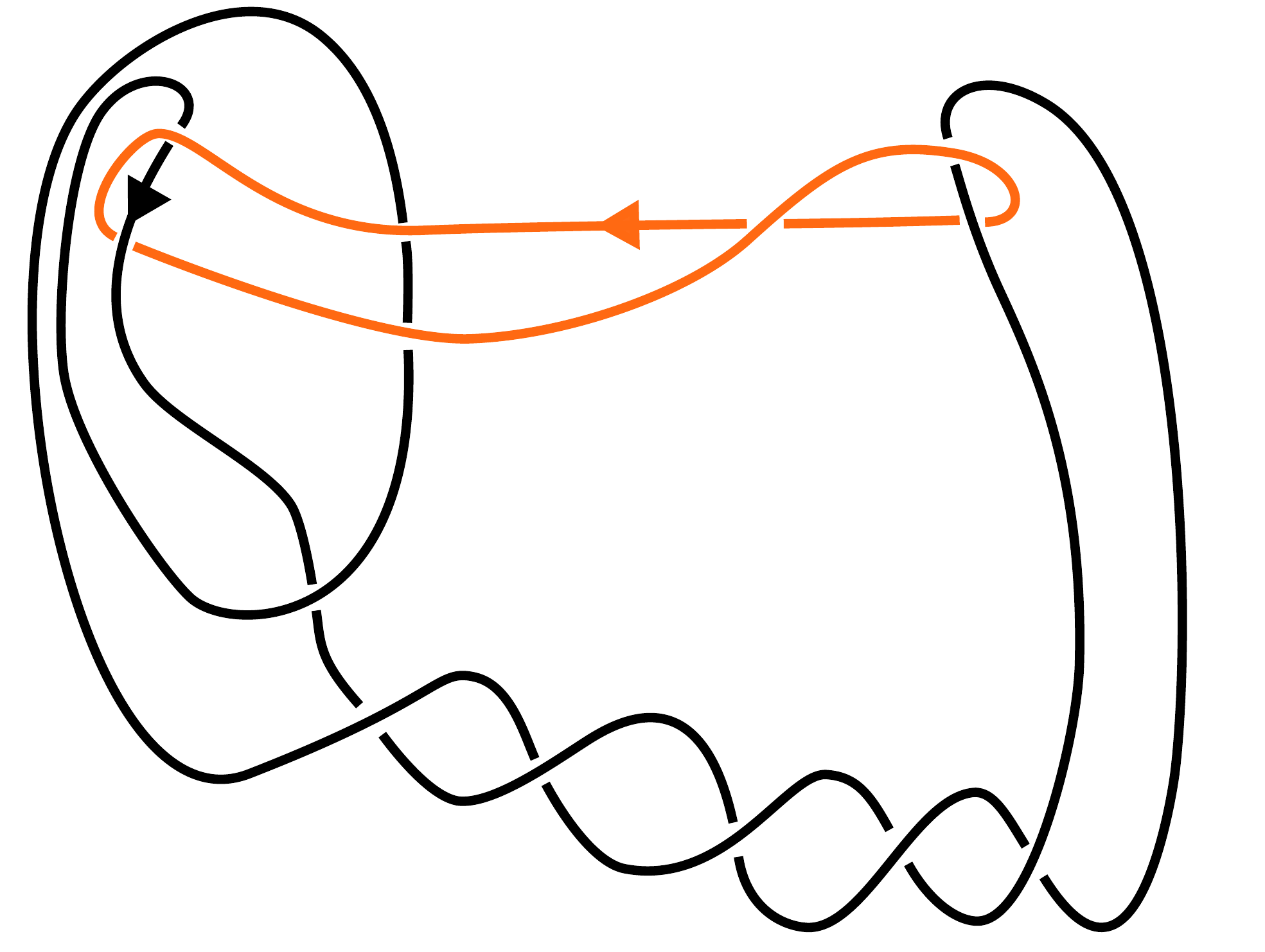}
    \end{subfigure}
    \begin{subfigure}{0.45\textwidth}
       \centering
           \labellist
\small\hair 2pt
\pinlabel {$0$} at 140 150
\pinlabel {{\color{orange}$1$}} at 510 580
\endlabellist
        \includegraphics[width=\linewidth]{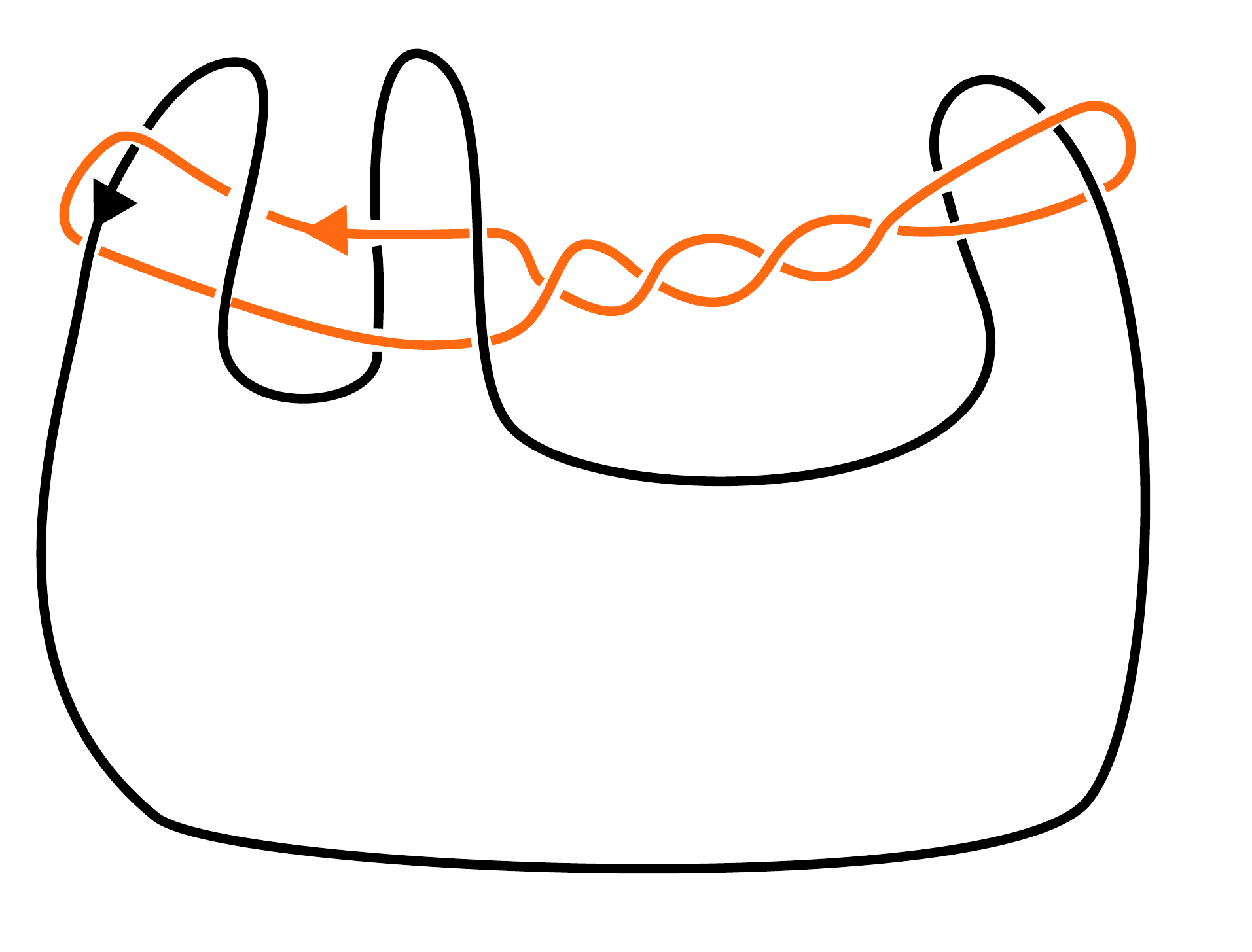}
    \end{subfigure}      
\end{figure}

\begin{figure}[ht]
    \centering
    \begin{subfigure}{0.48\textwidth} 
       \labellist
\small\hair 2pt
\pinlabel {$2$} at 140 120
\pinlabel {{\color{orange}$1$}} at 520 420
\pinlabel {{\color{blue}$1$}} at 300 350
\pinlabel {{\color{violet}$1$}} at 560 600
\endlabellist
    \centering
        \includegraphics[width=\linewidth]{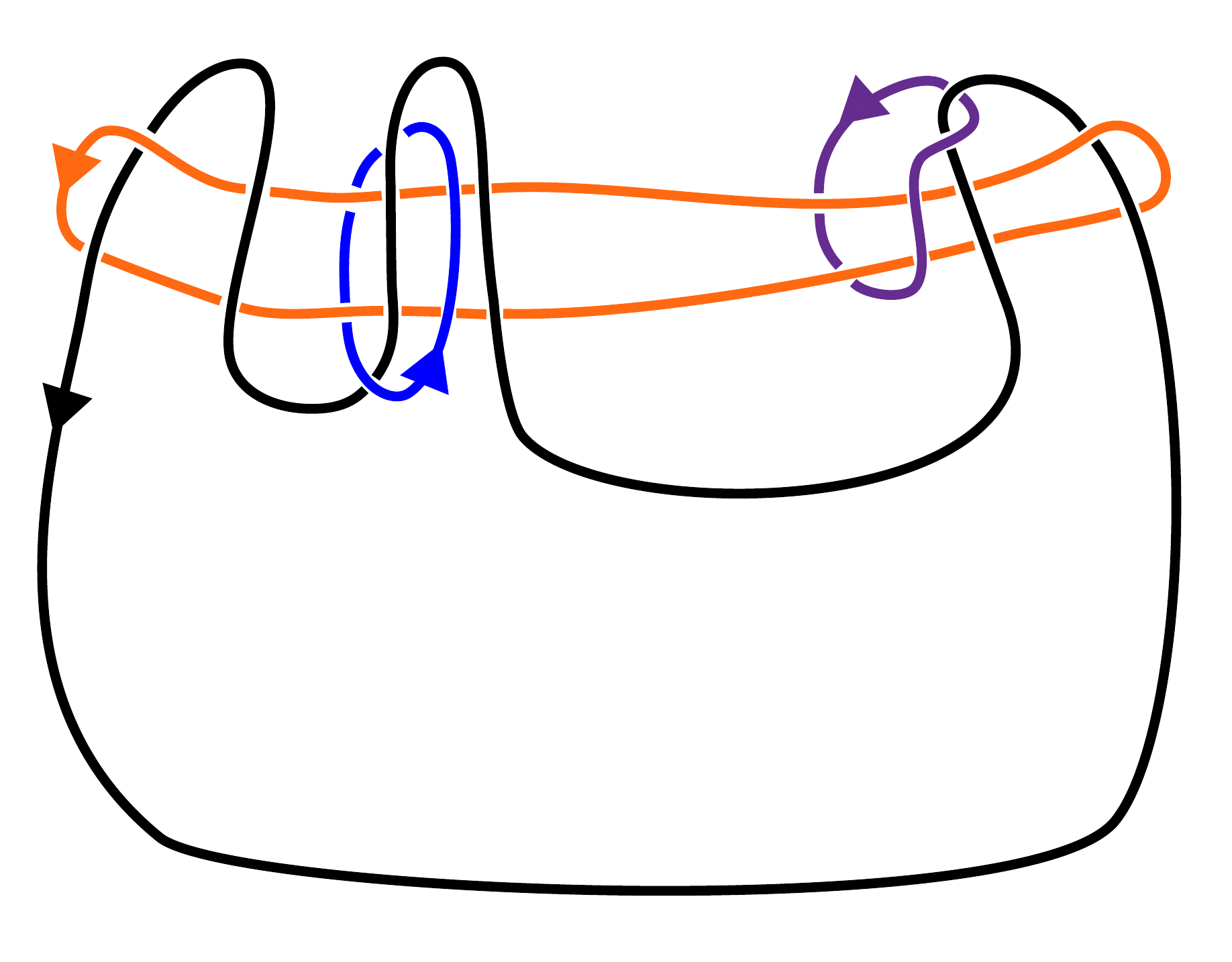}
    \end{subfigure}
    \begin{subfigure}{0.48\textwidth}
       \centering
             \labellist
\small\hair 2pt
\pinlabel {$2$} at 380 480
\pinlabel {{\color{orange}$1$}} at 410 100
\pinlabel {{\color{blue}$1$}} at 300 550
\pinlabel {{\color{violet}$1$}} at 690 550
\endlabellist
        \includegraphics[width=\linewidth]{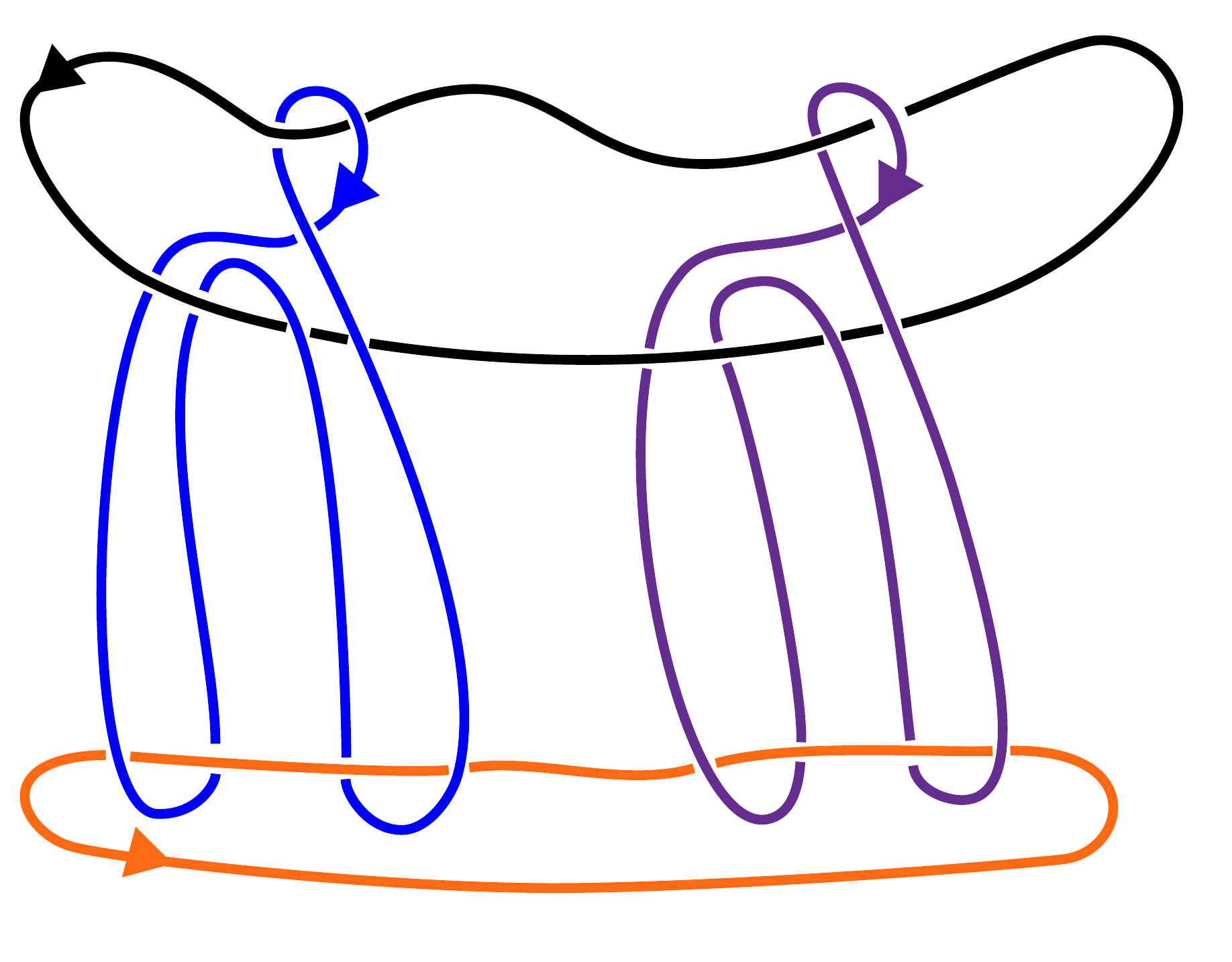}
    \end{subfigure}      
\end{figure}
\newpage


\end{document}